\documentclass[11pt]{amsart}

\usepackage[letterpaper,hmargin=0.90in,vmargin=0.78in,nohead,includefoot]{geometry}
\usepackage{amssymb,amsmath,mathrsfs}
\usepackage[numbers,sort&compress]{natbib}
\usepackage{enumerate}
\usepackage{color,xcolor}
\usepackage{url}
\usepackage[colorlinks, linkcolor=blue, citecolor=blue]{hyperref}

\allowdisplaybreaks
\numberwithin{equation}{section}

\newtheorem{theorem}{Theorem}[section]
\newtheorem{proposition}[theorem]{Proposition}
\newtheorem{corollary}[theorem]{Corollary}
\newtheorem{lemma}[theorem]{Lemma}

\theoremstyle{definition}
\newtheorem{definition}[theorem]{Definition}
\newtheorem{remark}[theorem]{Remark}

\newcommand{\ep}{\varepsilon}
\newcommand{\la}{\lambda}
\newcommand{\cE}{\mathcal{E}}
\newcommand{\kk}{\mathfrak{k}}
\newcommand{\rad}{\mathrm{rad}}
\newcommand{\spn}{\operatorname{span}}
\newcommand{\sign}{\operatorname{sign}}
\newcommand{\cC}{\mathcal{C}}

\newcommand{\Er}{\mathcal{E}^{\mathrm r}}
\newcommand{\er}{e^{\mathrm r}}
\newcommand{\Ncr}{N^{\mathrm r}_c}

\begin{document}

\title[The Yukawa--Hartree problem at fixed mass]{The Yukawa--Hartree problem at fixed mass: sharp binding threshold, uniqueness of ground states, and screened boson stars}

\author{Zongyan Lv}
\address{School of Mathematics and Physics, University of Science and Technology Beijing, Beijing 100083, P. R. China}
\email{zongyanlv0535@163.com}

\author{Yimin Zhang}
\address{Center for Mathematical Sciences, Wuhan University of Technology, Wuhan 430070, P. R. China}
\email{zhangym802@126.com}


\date{}

\begin{abstract}
	For \(\mu>0\) we study the Hartree energy
	\[
	\cE_\mu(u)
	=
	\frac12\int_{\mathbb R^3}|\nabla u|^2
	-
	\frac14\iint_{\mathbb R^3\times\mathbb R^3}
	\frac{e^{-\mu|x-y|}}{|x-y|}\,|u(x)|^2|u(y)|^2
	\]
	of bosons with Yukawa attraction at fixed mass \(\|u\|_2^2=N\), and its
	pseudo-relativistic counterpart with kinetic energy \(\sqrt{-\Delta+1}-1\). In the
	nonrelativistic case we prove a sharp inequality with threshold
	\(N_c=\mu\|R\|_2^2/(4\pi)\), where \(-\Delta R+R=R^2\): ground states exist if and only
	if \(N\ge N_c\), and for every \(N\ge N_c\) the ground state is unique, nondegenerate
	and orbitally stable, also at \(N=N_c\). Uniqueness fails for positive bound
	states, since the mass along the frequency branch is not monotone, and there are
	orbitally stable bound states with positive energy. For screened boson stars,
	ground states exist exactly in a window \(N^{\mathrm r}_c(\nu)\le N<N_*\), where \(N_*\)
	is the Chandrasekhar mass and \(N^{\mathrm r}_c(\nu)\sim\|R\|_2^2\nu/(8\pi)\) as
	\(\nu\to0\). For weak screening the ground state is unique and nondegenerate for
	every mass in this window, and near the minimal mass it converges, after
	rescaling, to the nonrelativistic threshold ground state.
\end{abstract}

\maketitle

\section{Introduction}\label{sec:introduction}

\subsection{The problem}

Let \(c:=\sqrt{4\pi}\), and for \(\mu\ge0\) let
\begin{equation}\label{eq:Yukawa-kernel}
	Y_\mu(x):=\frac{e^{-\mu|x|}}{|x|},
	\qquad
	(-\Delta+\mu^2)Y_\mu=c^2\delta_0
	\quad\text{in }\mathbb R^3.
\end{equation}
For \(u\in H^1(\mathbb R^3)\) we set
\begin{equation}\label{eq:functional}
	D_\mu(u)
	:=
	\iint_{\mathbb R^3\times\mathbb R^3}
	|u(x)|^2Y_\mu(x-y)|u(y)|^2\,dx\,dy,
	\qquad
	\cE_\mu(u)
	:=
	\frac12\|\nabla u\|_2^2
	-
	\frac14D_\mu(u),
\end{equation}
and
\begin{equation}\label{eq:eN}
	e_\mu(N)
	:=
	\inf\big\{\cE_\mu(u):u\in H^1(\mathbb R^3),\ \|u\|_2^2=N\big\}.
\end{equation}
A minimizer solves, for some \(\omega\in\mathbb R\),
\begin{equation}\label{eq:EL}
	-\Delta Q+\omega Q
	=
	(Y_\mu*|Q|^2)Q
	\qquad\text{in }\mathbb R^3,
\end{equation}
which is equivalent to the stationary Schr\"odinger--Yukawa system
\begin{equation}\label{eq:system}
	-\Delta Q+\omega Q=VQ,
	\qquad
	(-\Delta+\mu^2)V=c^2|Q|^2 .
\end{equation}

The functional \(\cE_\mu\) is the Hartree energy of a Bose gas whose particles
attract each other through the Yukawa potential \(-e^{-\mu|x|}/|x|\), that is,
through the exchange of a scalar field of mass \(\mu\); see \cite{MPS-1989} for
the self-Yukawian boson sphere. The system \eqref{eq:system} is the static limit
of the Klein--Gordon--Schr\"odinger system, and, after the substitution
\(v=\sqrt2\,c\,\omega^{-1}Q(\cdot/\sqrt\omega)\),
\(w=\omega^{-1}V(\cdot/\sqrt\omega)\), it becomes the second-harmonic
generation system
\begin{equation}\label{eq:SHG}
	-\Delta v+v=vw,
	\qquad
	-\Delta w+\alpha w=\frac12v^2,
	\qquad
	\alpha=\frac{\mu^2}{\omega},
\end{equation}
of nonlinear optics \cite{ZZS-2015}. For \(\mu=0\), \eqref{eq:eN} is the
Choquard--Pekar problem. Lieb \cite{L-1977} proved that its minimizer is unique
up to symmetries, and Lenzmann \cite{L-2009} and Wei--Winter \cite{WW-2009}
proved its nondegeneracy; see \cite{MVS-2017} for a survey.

Lieb's argument uses the invariance of \eqref{eq:EL} with \(\mu=0\) under
\(Q\mapsto\la^2Q(\la\,\cdot)\), \(\omega\mapsto\la^2\omega\). For \(\mu>0\)
this dilation maps \(Y_\mu\) to \(Y_{\la\mu}\), and
\begin{equation}\label{eq:kappa}
	\kappa:=\frac{\mu}{\sqrt\omega}=\sqrt\alpha
\end{equation}
becomes a genuine parameter. Two questions then separate. The \emph{frequency
problem} asks for the positive solutions of \eqref{eq:EL} at fixed \(\omega\).
The \emph{mass problem} asks for the minimizers of \eqref{eq:eN}, and more
generally for the positive solutions with prescribed \(\|Q\|_2^2=N\). For
\(\mu=0\) the two are equivalent by scaling. For \(\mu>0\) they are not.

From the physical point of view the mass problem is the primary one. For \(N\)
bosons of mass \(m\) interacting through the pair potential
\(-g^2e^{-\mu|x|}/|x|\), the many-body ground-state energy is described, in the
mean-field limit, by the minimization of the Hartree functional
\[
\frac{\hbar^2}{2m}\int_{\mathbb R^3}|\nabla u|^2\,dx
-
\frac{g^2}{2}\iint_{\mathbb R^3\times\mathbb R^3}|u(x)|^2Y_\mu(x-y)|u(y)|^2\,dx\,dy,
\qquad
\|u\|_2^2=N,
\]
see \cite{LY-1987,LNR-2014}, which reduces to \eqref{eq:eN} after rescaling.
Thus \(N\) is the particle number, which is conserved and prescribed, whereas
\(\omega\) is the chemical potential, which enters only as a Lagrange multiplier
and is determined by \(N\). The frequency problem corresponds to a
grand-canonical situation, in which the system exchanges particles with a
reservoir; this is not the natural setting for an isolated self-bound system
such as a boson star or a drop of condensate. The same holds for the dynamics:
the Hartree flow \eqref{eq:Hartree-flow} conserves \(\|u\|_2^2\) and \(\cE_\mu\),
and orbital stability of standing waves is a statement at fixed mass
\cite{CL-1982,W-1986,GSS-1987}. In nonlinear optics, where \eqref{eq:SHG}
describes solitary waves in quadratic media, the conserved quantity is the
optical power, and the basic object is the power curve \(\omega\mapsto N(\omega)\)
\cite{VK-1973}. In physical units, Theorem \ref{thm:sharp} below states that a
bound ground state exists if and only if
\[
N
\ge
\frac{\|R\|_2^2}{8\pi}\,\frac{\hbar^2\mu}{mg^2}
=
\frac{\|R\|_2^2}{8\pi}\,\frac{a}{\ell},
\qquad
a=\frac{\hbar^2}{mg^2},
\qquad
\ell=\frac1\mu,
\]
that is, the particle number must be at least a fixed multiple of the ratio of
the Bohr radius \(a\) to the range \(\ell\) of the interaction. Theorem
\ref{thm:structure} below shows that self-bound stationary states exist already
for a smaller number of particles, and Theorem \ref{thm:branch-stability} shows
that some of them are dynamically stable although they are not ground states.

The frequency problem has a long history in the language of \eqref{eq:SHG}.
Zhao, Zhao and Shi \cite{ZZS-2015} proved the existence of positive ground
states for every \(\alpha>0\), uniqueness of positive solutions at \(\alpha=1\),
and the limits \(\alpha\to0\) and \(\alpha\to\infty\). Kikuchi and Ohta
\cite{KO-2008,KO-2010} and Kikuchi \cite{K-2010,K-2011} studied the stability of
the corresponding standing waves of the Klein--Gordon--Schr\"odinger system.
Uniqueness for general \(\alpha\) was recorded as a conjecture by Wang and Shi
\cite{WS-2023}. Very recently, Chen and Wang \cite{CW-2026} proved that for
every \(\alpha>0\) and every dimension \(1\le d\le5\), \eqref{eq:SHG} has
exactly one positive solution up to translations, and that it is nondegenerate.
In our notation, \eqref{eq:EL} has exactly one positive solution \(Q_\omega\) for
every \(\omega>0\). In the regime \(\omega\ge\mu^2\), which is the one relevant for
minimizers, we had obtained uniqueness and nondegeneracy independently, by a
different method; we include this proof in Appendix \ref{app:independent}.

The first part of this paper is concerned with the mass problem. The existence of a binding
threshold for general short-range kernels, the attainment of the infimum at the
threshold, and the order of the binding transition were studied by Ikoma and
My\'sliwy \cite{IM-2025}. For the four-dimensional Klein--Gordon--Schr\"odinger
system, Hamano, Kikuchi and Tomioka \cite{HKT-2026} proved that minimizers near
the critical mass are unique at a fixed frequency, and left open whether the
mass determines the frequency. We are not aware of any uniqueness result for
\eqref{eq:eN} with \(\mu>0\) at every mass \(N\ge N_c\).

The same loss of scaling occurs in the Lieb--Yau problem for pseudo-relativistic
boson stars \cite{LY-1987}, with the particle mass \(m\) in place of \(\mu\), but
at the opposite end of the length scales. For \(u_\la=\la^{3/2}u(\la\,\cdot)\),
\begin{align*}
	\big\langle u_\la,\big(\sqrt{-\Delta+m^2}-m\big)u_\la\big\rangle
	&\sim
	\la\,\big\||\nabla|^{1/2}u\big\|_2^2
	&&(\la\to\infty),
	\\
	D_\mu(u_\la)
	=
	\la\,D_{\mu/\la}(u)
	&\sim
	\frac{4\pi\la^3}{\mu^2}\|u\|_4^4
	&&(\la\to0),
\end{align*}
while \(D_0(u_\la)=\la D_0(u)\) and \(\|\nabla u_\la\|_2^2=\la^2\|\nabla u\|_2^2\).
The Lieb--Yau functional is critical at small scales, its minimizers exist
exactly below the Chandrasekhar mass, and the Lieb--Yau conjecture asserts their
uniqueness for every such mass. The functional \(\cE_\mu\) is dispersive at large
scales, its minimizers exist exactly from the threshold \(N_c\) on, and Theorem
\ref{thm:main} below is the corresponding uniqueness statement for every
\(N\ge N_c\). We refer to \cite{GZ-2020,CGWY-2026,CGZ-2026} for recent work on
the Lieb--Yau problem, and to \cite{LT-2026} for the massive pseudo-relativistic
nonlinear Schr\"odinger equation.

In the second part of the paper we combine the two effects and study
pseudo-relativistic boson stars with Yukawa interaction (Section
\ref{sec:intro-rel}). Ground states then exist exactly in a window between a
minimal mass and the Chandrasekhar mass. The first part enters in an essential
way: near the minimal mass, ground states are spread out on the scale of the
screening length and converge, after rescaling, to the threshold ground state
\(P_\mu\) of Theorem \ref{thm:sharp}, and the localization \(\omega\ge\mu^2N/N_c\) of
Theorem \ref{thm:main} has an exact relativistic counterpart.

\subsection{Main results for the nonrelativistic problem}

Let \(R\) be the unique positive solution of
\begin{equation}\label{eq:R}
	-\Delta R+R=R^2\qquad\text{in }\mathbb R^3,
	\qquad
	R(x)\to0\ \ (|x|\to\infty),
\end{equation}
see \cite{GNN-1981,K-1989}. We set
\begin{equation}\label{eq:P}
	P_\mu(x)
	:=
	\frac{\mu^2}{c}\,R(\mu x),
	\qquad
	N_c=N_c(\mu)
	:=
	\|P_\mu\|_2^2
	=
	\frac{\mu\,\|R\|_2^2}{4\pi}.
\end{equation}

\begin{theorem}[Sharp inequality and binding threshold]\label{thm:sharp}
	Let \(\mu>0\). For every \(u\in H^1(\mathbb R^3)\),
	\begin{equation}\label{eq:sharp}
		D_\mu(u)
		\le
		\frac{2}{N_c}\,
		\|u\|_2^2\,
		\|\nabla u\|_2^2,
	\end{equation}
	with equality if and only if \(u=0\) or \(u=aP_\mu(\cdot-y)\) for some
	\(a\in\mathbb C\setminus\{0\}\) and \(y\in\mathbb R^3\). Consequently:
	\begin{enumerate}[(a)]
	\item \(e_\mu(N)=0\) for \(0<N\le N_c\). For \(N<N_c\) it is not attained, and for
	\(N=N_c\) the minimizers are exactly \(e^{i\theta}P_\mu(\cdot-y)\).
	\item For \(N>N_c\),
	\[
	-\infty
	<
	e_\mu(N)
	\le
	-\frac{\mu^2N}{2N_c}(N-N_c)
	<
	0,
	\]
	and \(e_\mu(N)\) is attained.
	\end{enumerate}
\end{theorem}

\begin{theorem}[Uniqueness and nondegeneracy at fixed mass]\label{thm:main}
	Let \(\mu>0\) and \(N\ge N_c(\mu)\). Then, up to translations and multiplication
	by a constant phase, \(e_\mu(N)\) has exactly one minimizer \(Q_N\). It is
	positive, radial and strictly decreasing, and it solves \eqref{eq:EL} with
	\(\omega=\omega(N)\), where
	\begin{equation}\label{eq:loc}
		\omega(N)
		\ge
		\mu^2\,\frac{N}{N_c}.
	\end{equation}
	The map \(N\mapsto\omega(N)\) is real analytic and strictly increasing on
	\([N_c,\infty)\), with \(\omega(N_c)=\mu^2\). The function \(e_\mu\) is real
	analytic on \((N_c,\infty)\), and
	\begin{equation}\label{eq:eprime}
		e_\mu'(N)
		=
		-\frac{\omega(N)}{2}.
	\end{equation}
	The minimizer is nondegenerate:
	\[
	\ker L_+
	=
	\spn\{\partial_1Q_N,\partial_2Q_N,\partial_3Q_N\},
	\qquad
	\ker L_-
	=
	\spn\{Q_N\},
	\]
	where
	\[
	L_+
	=
	-\Delta+\omega-V-2Q_N\,Y_\mu*(Q_N\,\cdot),
	\qquad
	L_-
	=
	-\Delta+\omega-V,
	\qquad
	V=Y_\mu*Q_N^2 .
	\]
	Moreover there is \(\gamma>0\) such that
	\(\langle L_+v,v\rangle\ge\gamma\|v\|_{H^1}^2\) for every real \(v\in H^1\)
	orthogonal to \(Q_N,\partial_1Q_N,\partial_2Q_N,\partial_3Q_N\).
\end{theorem}

The proof of Theorem \ref{thm:main} uses the uniqueness and nondegeneracy
theorem of Chen and Wang \cite[Theorem 1.1]{CW-2026}, in the form of Theorem
\ref{thm:CW} below, for frequencies \(\omega\ge\mu^2\). We also give our own
proof of the part of that result which is needed here, namely Theorem
\ref{thm:freq} in Appendix \ref{app:independent}, which was obtained
independently by a different method. The new ingredients of Theorem
\ref{thm:main} are the localization \eqref{eq:loc} and the strict monotonicity
of the mass on \([\mu^2,\infty)\).

The next theorem describes all positive solutions of \eqref{eq:EL} with
prescribed mass. Part (a) is the theorem of Chen and Wang \cite{CW-2026},
translated to \eqref{eq:EL}.

\begin{theorem}[The positive branch]\label{thm:structure}
	Let \(\mu>0\).
	\begin{enumerate}[(a)]
	\item For every \(\omega>0\), \eqref{eq:EL} has, up to translations, exactly one
	positive solution \(Q_\omega\). It is radial, \(L_+\) has exactly one negative
	eigenvalue, \(\ker L_+=\spn\{\partial_jQ_\omega\}\), and
	\(\omega\mapsto Q_\omega\in H^2(\mathbb R^3)\) is real analytic on \((0,\infty)\).
	\item The mass \(N(\omega):=\|Q_\omega\|_2^2\) is real analytic on \((0,\infty)\),
	\(N(\mu^2)=N_c\), and
	\[
	N'(\omega)>0\quad(\omega\ge\mu^2),
	\qquad
	\cE_\mu(Q_\omega)<0\quad(\omega>\mu^2),
	\qquad
	N(\omega)
	\ge
	C^{-1}\max\Big\{\sqrt\omega,\frac{\mu^2}{\sqrt\omega}\Big\}
	\quad(\omega>0),
	\]
	with a universal constant \(C\).
	\item Every nontrivial solution \(Q\in H^1(\mathbb R^3)\) of \eqref{eq:EL} with
	\(\omega>0\) satisfies \(\|Q\|_2^2>N_c/2\). If moreover \(\|Q\|_2^2<N_c\), then
	\(\cE_\mu(Q)\ge\frac12\big(1-\|Q\|_2^2/N_c\big)\|\nabla Q\|_2^2>0\).
	\item The minimum \(N_b:=\min_{\omega>0}N(\omega)\) is attained, every
	minimum point lies in \((0,\mu^2)\), and
	\[
	\frac{N_c}{2}
	<
	N_b
	<
	N_c .
	\]
	\item For \(N>0\), let \(\mathcal P_N\) be the set of positive solutions of
	\eqref{eq:EL}, for some \(\omega>0\), with \(\|Q\|_2^2=N\), modulo
	translations. Then
	\[
	\mathcal P_N=\emptyset\quad(N<N_b),
	\qquad
	\mathcal P_{N_b}\ne\emptyset,
	\qquad
	\#\mathcal P_N\ge2\quad(N>N_b).
	\]
	If \(N\ge N_c\), exactly one element of \(\mathcal P_N\) has frequency
	\(\omega\ge\mu^2\), namely the minimizer \(Q_N\) of Theorem \ref{thm:main}. All
	other elements have frequency \(\omega<\mu^2\) and are not minimizers.
	\end{enumerate}
\end{theorem}

Theorem \ref{thm:structure}(e) shows that uniqueness at fixed mass holds for
minimizers, but not for positive normalized solutions. This is a screening
effect. For \(\mu=0\) the mass of the positive solution is proportional to
\(\sqrt\omega\), and \(\mathcal P_N\) is a single point for every \(N>0\). In
particular, Theorem \ref{thm:main} does not follow from the frequency result
\cite{CW-2026}: one needs to know which branch carries the minimizers, and that
the mass is injective on it. This is provided by \eqref{eq:loc} and by
\(N'>0\) on \([\mu^2,\infty)\).

\begin{theorem}[Orbital stability]\label{thm:stability}
	Let \(\mu>0\) and \(N\ge N_c(\mu)\), and let
	\(\mathcal O_N=\{e^{i\theta}Q_N(\cdot-y):\theta\in\mathbb R,\ y\in\mathbb R^3\}\).
	For every \(\ep>0\) there exists \(\eta>0\) such that, if \(u_0\in H^1(\mathbb R^3)\)
	satisfies \(\operatorname{dist}_{H^1}(u_0,\mathcal O_N)<\eta\), then the solution
	of
	\begin{equation}\label{eq:Hartree-flow}
		i\partial_tu
		=
		-\Delta u
		-
		\big(Y_\mu*|u|^2\big)u,
		\qquad
		u(0)=u_0,
	\end{equation}
	is global and satisfies
	\(\sup_{t\in\mathbb R}\operatorname{dist}_{H^1}(u(t),\mathcal O_N)<\ep\).
\end{theorem}

At \(N=N_c\) the concentration-compactness argument of Cazenave and Lions is
not available (Remark \ref{rem:stability}); the proof uses the coercivity in
Theorem \ref{thm:main}.

Along the whole branch, stability is decided by the sign of \(N'\). In
particular, there are orbitally stable bound states which are not ground states.

\begin{theorem}[Stability along the branch]\label{thm:branch-stability}
	Let \(\mu>0\), \(\omega>0\), and
	\(\mathcal O(Q_\omega)=\{e^{i\theta}Q_\omega(\cdot-y):\theta\in\mathbb R,\ y\in\mathbb R^3\}\).
	\begin{enumerate}[(a)]
	\item If \(N'(\omega)>0\), then \(\mathcal O(Q_\omega)\) is orbitally stable in
	\(H^1\) under \eqref{eq:Hartree-flow}.
	\item If \(N'(\omega)<0\), then \(\mathcal O(Q_\omega)\) is orbitally unstable in
	\(H^1\), already under radial perturbations.
	\item The set \(\{\omega>0:N'(\omega)<0\}\) is contained in \((0,\mu^2)\), and it
	meets \((0,\omega_b)\) for every minimum point \(\omega_b\) of \(N\).
	\item There is \(\delta>0\) such that for every \(\omega\in(\mu^2-\delta,\mu^2)\)
	the orbit \(\mathcal O(Q_\omega)\) is orbitally stable, while
	\[
	N(\omega)<N_c,
	\qquad
	\cE_\mu(Q_\omega)>0=e_\mu\big(N(\omega)\big),
	\]
	and \(e_\mu(N(\omega))\) is not attained.
	\end{enumerate}
\end{theorem}

Part (d) describes metastable self-bound states. Their energy lies above the
infimum \(e_\mu(N)=0\), which is approached only by spreading, and yet small
perturbations remain close to them for all times. For \(\mu=0\) the mass
\(N(\omega)\) is strictly increasing, every positive solution is a ground state,
and no such states exist.

The following structural fact holds for every \(\omega>0\) and drives the
proofs.

\begin{proposition}[Comparison principle]\label{prop:structure}
	Let \(Q>0\) solve \eqref{eq:EL}, and let \(V=Y_\mu*Q^2\). Then
	\begin{equation}\label{eq:comparison}
		(-\Delta+\mu^2+cQ)(V-cQ)
		=
		c(\omega-\mu^2)Q,
	\end{equation}
	and hence \(\sign(V-cQ)=\sign(\omega-\mu^2)\) pointwise. If \(\omega=\mu^2\), then
	\(V=cQ\), \(Q=P_\mu(\cdot-y)\) for some \(y\in\mathbb R^3\), and
	\begin{equation}\label{eq:factor}
		L_+
		=
		(A+cQ)\,A^{-1}\,(A-2cQ),
		\qquad
		A=-\Delta+\mu^2 .
	\end{equation}
\end{proposition}

In the variables \eqref{eq:SHG}, identity \eqref{eq:comparison} is the
comparison used in \cite[Lemma 6.1]{CW-2026}, and the case \(\omega=\mu^2\) is
the uniqueness at \(\alpha=1\) in \cite{ZZS-2015}.

\begin{remark}\label{rem:kink}
	By Theorems \ref{thm:sharp} and \ref{thm:main},
	\[
	e_\mu'(N_c-)=0,
	\qquad
	e_\mu'(N_c+)=-\frac{\mu^2}{2}.
	\]
	Thus the binding transition is of first order, in accordance with
	\cite{IM-2025}, and the upper bound in
	Theorem \ref{thm:sharp}(b) is tangent to \(e_\mu\) at \(N_c\).
\end{remark}

\begin{remark}\label{rem:fold}
	We expect that \(N\) has exactly one critical point, so that
	\(\#\mathcal P_N=2\) for every \(N>N_b\), but we do not prove this. Physically, \(N_b\) is the smallest particle
	number of a self-bound stationary state, whereas \(N_c\) is the smallest
	particle number of a ground state.
\end{remark}

\subsection{Screened pseudo-relativistic boson stars}\label{sec:intro-rel}

In the second part of the paper we replace the kinetic energy
\(\frac12|\xi|^2\) by its relativistic counterpart. For \(m>0\), \(\mu\ge0\) and
\(u\in H^{1/2}(\mathbb R^3)\) let
\begin{equation}\label{r-eq:energy-m}
	\Er_{m,\mu}(u)
	:=
	\frac12\big\langle u,T_mu\big\rangle
	-
	\frac14D_\mu(u),
	\qquad
	T_m:=\sqrt{-\Delta+m^2}-m,
\end{equation}
with \(D_\mu\) as in \eqref{eq:functional}. This is the Hartree energy of bosons of
mass \(m\) with relativistic kinetic energy, which attract each other through the
exchange of a scalar field of mass \(\mu\), in units \(\hbar=c=1\) and with the
coupling absorbed into \(\|u\|_2^2\). For \(\mu=0\) it is the energy of the
pseudo-relativistic boson star of Lieb and Yau \cite{LY-1987}; see also
\cite{LT-1984,ES-2007,FJL-2007,L-2009,GZ-2017,GZ-2020}. Self-gravitating Bose
systems with a screened interaction appear in models of scalar dark matter with a
massive mediator \cite{MPS-1989,C-2026}. Fermionic systems with an attractive
Yukawa potential were studied in \cite{CGNO-2026}.

For \(u_m(x):=m^{3/2}u(mx)\) we have \(\|u_m\|_2=\|u\|_2\),
\(\langle u_m,T_mu_m\rangle=m\langle u,T_1u\rangle\) and
\(D_\mu(u_m)=mD_{\mu/m}(u)\), so that
\begin{equation}\label{r-eq:scaling-m}
	\Er_{m,\mu}(u_m)
	=
	m\,\Er_{1,\mu/m}(u).
\end{equation}
We may therefore take \(m=1\). We write \(T:=T_1\),
\[
\nu:=\frac\mu m,
\qquad
\Er_\nu:=\Er_{1,\nu},
\qquad
\er_\nu(N)
:=
\inf\big\{\Er_\nu(u):u\in H^{1/2}(\mathbb R^3),\ \|u\|_2^2=N\big\}.
\]
Thus \(\nu\) is the ratio of the mass of the exchanged particle to the mass of the
bosons. A minimizer solves, for some \(\omega\in\mathbb R\),
\begin{equation}\label{r-eq:EL}
	\big(T+\omega\big)Q
	=
	\big(Y_\nu*|Q|^2\big)Q
	\qquad\text{in }\mathbb R^3 .
\end{equation}
An action ground state of \eqref{r-eq:EL} at frequency \(\omega\) is a minimizer of
\(\Er_\nu(u)+\frac\omega2\|u\|_2^2\) on the Nehari manifold of this functional.

Two constants govern the problem. The first is the Chandrasekhar mass \(N_*\),
the sharp constant in the inequality
\begin{equation}\label{r-eq:LY}
	D_0(u)
	\le
	\frac2{N_*}\,\|u\|_2^2\,\big\langle u,|p|u\big\rangle,
	\qquad
	|p|=\sqrt{-\Delta},
\end{equation}
for which an optimizer \(Q_*\) exists \cite{LY-1987}. The second is the threshold
\(N_c(\mu)=\mu\|R\|_2^2/(4\pi)\) of Theorem \ref{thm:sharp}, with its optimizer
\(P_\mu\), for which \(\|\nabla P_\mu\|_2^2=\mu^2N_c(\mu)\) and
\(D_\mu(P_\mu)=2\mu^2N_c(\mu)\) (Proposition \ref{prop:anchor}).

For \(\nu=0\) minimizers exist exactly for \(0<N<N_*\) \cite{LY-1987,L-2009}. Their
uniqueness, conjectured by Lieb and Yau, was proved for small \(N\) in
\cite{L-2009,GZ-2020}, for \(N\) close to \(N_*\) in \cite{CGWY-2026}, and for
every \(N<N_*\) by Chen, Guo and Zeng \cite{CGZ-2026}. Their proof has two parts:
uniqueness and nondegeneracy of action ground states at fixed frequency, and
strict monotonicity of the mass along the frequency branch. For the
nonrelativistic Yukawa problem the corresponding facts are Theorems
\ref{thm:main} and \ref{thm:structure}: the mass is not monotone along the branch,
and uniqueness at fixed mass holds for ground states but fails for general
positive solutions.

The first result describes the binding window.

\begin{theorem}[The binding window]\label{r-thm:A}
	Let \(\nu>0\).
	\begin{enumerate}[(a)]
	\item For \(0<N\le N_*\), \(-\frac N2\le \er_\nu(N)\le0\). For \(N>N_*\),
	\(\er_\nu(N)=-\infty\).
	\item The function \(\er_\nu\) is concave and nonincreasing on \((0,N_*]\). Let
	\[
	\Ncr(\nu)
	:=
	\sup\big\{N\in(0,N_*]:\er_\nu(N)=0\big\}.
	\]
	Then \(\er_\nu=0\) on \((0,\Ncr(\nu)]\) and \(\er_\nu<0\) on \((\Ncr(\nu),N_*]\).
	\item For \(0<N<\Ncr(\nu)\), \(\er_\nu(N)\) is not attained. For
	\(\Ncr(\nu)\le N<N_*\), \(\er_\nu(N)\) is attained, and every minimizer is of the form
	\(e^{i\theta}Q(\cdot-y)\), where \(Q\) is positive, radial and nonincreasing and
	solves \eqref{r-eq:EL} with some \(\omega>0\). If \(N>\Ncr(\nu)\), then
	\begin{equation}\label{r-eq:loc}
		\frac{2|\er_\nu(N)|}{N-\Ncr(\nu)}
		\le
		\omega
		\le
		\frac{N_*-2|\er_\nu(N)|}{N_*-N}.
	\end{equation}
	\item The map \(\nu\mapsto \Ncr(\nu)\) is nondecreasing,
	\begin{equation}\label{r-eq:Nc-bounds}
		\min\Big\{\frac{\nu\|R\|_2^2}{32\pi(1+\sqrt2)},\ \frac{N_*}{8(1+\sqrt2)}\Big\}
		\le
		\Ncr(\nu)
		\le
		\frac{\nu\|R\|_2^2}{8\pi},
	\end{equation}
	and
	\begin{equation}\label{r-eq:Nc-asymp}
		\lim_{\nu\to0}\frac{\Ncr(\nu)}{\nu}
		=
		\frac{\|R\|_2^2}{8\pi}.
	\end{equation}
	\item If \(\nu<2/N_*\), then \(\Ncr(\nu)<N_*\).
	\item Let \(\Ncr(\nu)<N_*\), and let \(P\) be a minimizer of \(\er_\nu(\Ncr(\nu))\), with
	multiplier \(\omega_P\). Then \(\omega_P=\langle P,TP\rangle/\Ncr(\nu)\), and for
	\(\Ncr(\nu)<N<N_*\),
	\begin{equation}\label{r-eq:trial-threshold}
		\er_\nu(N)
		\le
		-\frac{\omega_PN}{2\Ncr(\nu)}\big(N-\Ncr(\nu)\big),
	\end{equation}
	and every minimizer of \(\er_\nu(N)\) has multiplier \(\omega\ge\omega_PN/\Ncr(\nu)\).
	\end{enumerate}
\end{theorem}

Thus the screened boson star has both a minimal and a maximal mass, and the
minimal mass is attained. The lower threshold is asymptotically the
nonrelativistic one: near it, ground states are spread out on the scale
\(\nu^{-1}\gg1\), where the kinetic energy is \(\frac12|\xi|^2\) to leading order.
Part (f) is the counterpart of Theorems \ref{thm:sharp}(b) and \ref{thm:main}, where the
minimizer at the threshold is explicit, \(P=P_\mu\), and \(\omega_P=\mu^2\), so that
\(\omega\ge\mu^2N/N_c\). Here \(P\) is not explicit, and the size of \(\omega_P\) is
determined in Theorem \ref{r-thm:B}(d) for weak screening.

\begin{remark}\label{r-rem:nuc}
	Let \(\nu_c:=\sup\{\nu>0:\Ncr(\nu)<N_*\}\in[2/N_*,\infty]\). By Theorem
	\ref{r-thm:A}(d),(e), the window \([\Ncr(\nu),N_*)\) is nonempty for \(\nu<\nu_c\) and
	empty for \(\nu>\nu_c\). Since \(D_0-D_\nu\to\nu N^2\) for concentrating functions and
	\(\er_0(N)\to-N_*/2\) as \(N\to N_*\), we expect \(\nu_c=2/N_*\).
\end{remark}

The second result is uniqueness for weak screening, in the whole window.

\begin{theorem}[Uniqueness under weak screening]\label{r-thm:B}
	There is \(\nu_0>0\) such that, for every \(\nu\in(0,\nu_0)\), the following
	assertions hold.
	\begin{enumerate}[(a)]
	\item For every \(N\in[\Ncr(\nu),N_*)\), up to translations and multiplication by a
	constant phase, \(\er_\nu(N)\) has exactly one minimizer \(Q_{\nu,N}\). It is
	positive, radial and nonincreasing.
	\item The minimizer is nondegenerate:
	\[
	\ker L_+
	=
	\spn\{\partial_1Q_{\nu,N},\partial_2Q_{\nu,N},\partial_3Q_{\nu,N}\},
	\qquad
	\ker L_-
	=
	\spn\{Q_{\nu,N}\},
	\]
	where \(L_-=T+\omega-Y_\nu*Q^2\) and \(L_+=L_--2Q\,Y_\nu*(Q\,\cdot)\).
	\item Let \(\omega_\nu(N)\) be the multiplier of \(Q_{\nu,N}\). Then \(Q_{\nu,N}\) is, up to
	translations and phase, the unique action ground state of \eqref{r-eq:EL} at
	\(\omega=\omega_\nu(N)\). The map \(N\mapsto\omega_\nu(N)\) is a strictly increasing
	homeomorphism of \([\Ncr(\nu),N_*)\) onto \([\omega_c(\nu),\infty)\), where
	\(\omega_c(\nu):=\omega_\nu(\Ncr(\nu))\). The function \(\er_\nu\) is continuously
	differentiable on \((\Ncr(\nu),N_*)\), with \((\er_\nu)'=-\omega_\nu/2\), and
	\((\er_\nu)'(\Ncr(\nu)+)=-\omega_c(\nu)/2\).
	\item \(\omega_\nu(N)\ge\omega_c(\nu)N/\Ncr(\nu)\) for \(N\ge \Ncr(\nu)\). As \(\nu\to0\),
	\[
	\frac{\omega_c(\nu)}{\nu^2}\to\frac12,
	\qquad
	\nu^{-2}Q_{\nu,\Ncr(\nu)}\big(\nu^{-1}\,\cdot\big)\to(8\pi)^{-1/2}R
	\quad\text{in }H^1(\mathbb R^3).
	\]
	\end{enumerate}
\end{theorem}

By (c), for \(\nu<\nu_0\) the action ground states \(Q_\omega\) with \(\omega\ge\omega_c(\nu)\)
are exactly the minimizers at fixed mass, and \(N(\omega):=\|Q_\omega\|_2^2\) is strictly
increasing on \([\omega_c(\nu),\infty)\). By Theorem \ref{r-thm:A}(c) and (f), no action
ground state with \(\omega<\omega_c(\nu)\) is a minimizer. This is the structure of the
nonrelativistic problem in Theorems \ref{thm:main} and \ref{thm:structure}, where \(\omega_c=\mu^2\);
in our normalization \(\mu^2\) corresponds to \(\nu^2/2\).

\subsection{Strategy of the proof}\label{sec:strategy}

We write \(A=-\Delta+\omega\), \(B=-\Delta+\mu^2\), \(\delta=\omega-\mu^2\),
\(\rho=Q^2\), \(V=Y_\mu*\rho\) and \(E=e^{-\mu|\cdot|}*\rho\).

\emph{Step 1: threshold and localization.} Inequality \eqref{eq:sharp} follows by
duality from two sharp Gagliardo--Nirenberg inequalities with the common
optimizer \(P_\mu\). For a minimizer at mass \(N\) with multiplier \(\omega\),
the concavity of \(t\mapsto\cE_\mu(\sqrt t\,u)\) gives
\[
e_\mu(M)
\le
e_\mu(N)
-
\frac\omega2(M-N),
\qquad M>0 .
\]
Taking \(M=N_c\) yields \eqref{eq:loc}, so \(\delta>0\).

\emph{Step 2: monotonicity for \(\delta\ge0\).} By \eqref{eq:comparison},
\[
\frac{V}{Q}
=
c+c\delta\,\frac{(B+cQ)^{-1}Q}{Q}.
\]
The functions \((B+cQ)^{-1}Q/Q\) and \(\psi:=B^{-1}V/V\) satisfy equations of the
form \(-Z^{-2}\operatorname{div}(Z^2\nabla\eta)+k\eta=1\). Their radial
derivatives obey a maximum principle in the \(\ell=1\) sector, with supersolution
\((1/Z)'\). Hence \(V/Q\) is increasing, \(c^2Q^2/V\) is decreasing, and
\(\psi\) is increasing. Consequently \(g_2:=V-\mu E\) satisfies
\(g_2/V=1-2\mu^2\psi\), which is strictly decreasing.

\emph{Step 3: the exchange term.} With
\(\kk(f,g)=\iint f\rho\,Y_\mu\,\rho g\) and
\(\mathcal G(s,t)=\kk(1_{B_s},1_{B_t})\), the total positivity of the radial
Yukawa kernel gives
\[
\mathcal G(s,t)\,\mathcal G(\infty,\infty)
\ge
\mathcal G(s,\infty)\,\mathcal G(t,\infty).
\]
Writing a radial function \(w\) as a superposition of the indicators
\(1_{B_s}\), we replace \(w\) by a monotone function with the same weighted
Dirichlet energy and a larger exchange energy.

\emph{Step 4: monotone mass.} We have \(N'(\omega)=-2\langle L_+^{-1}Q,Q\rangle\).
At a first degeneracy on \([\mu^2,\infty)\), \(w=L_+^{-1}Q/Q\) must be monotone
and satisfies
\[
\int w\rho=0,
\qquad
\int Vw\rho=-\frac N2,
\qquad
\int g_2w\rho=0 .
\]
This is impossible, because \(\int g_2\rho=-8\cE_\mu(Q)\ge0\) and \(g_2/V\) is
decreasing. The frequency uniqueness is used only to identify the positive
solution at each \(\omega\) and to know that \(L_+\) is nondegenerate along the
branch. For \(\omega\ge\mu^2\) this is provided either by \cite{CW-2026} or by our
independent Theorem \ref{thm:freq} in Appendix \ref{app:independent}, which
combines the rearrangement of Step 3, maximum principles in the sectors
\(\ell\ge1\), a priori bounds from the Allegretto--Piepenbrink principle and a
Pohozaev identity, and continuation from \(\omega=\mu^2\).

\emph{Step 5: the global branch.} Lower bounds for the action of ground states
give \(N(\omega)\to\infty\) as \(\omega\to0\), and \(N'(\mu^2)>0\) gives
\(N<N_c\) slightly below \(\mu^2\). The intermediate value theorem then yields
Theorem \ref{thm:structure}(d),(e).

\emph{Step 6: screened boson stars.} Theorem \ref{r-thm:A} follows from
\eqref{r-eq:LY}, Theorem \ref{thm:sharp} and a splitting in frequency space; at
the threshold a nonvanishing lemma replaces the strict negativity of the energy.
In the lower part of the window, Theorem \ref{r-thm:B} is proved by a uniform
implicit function argument (Proposition \ref{r-prop:lower}) around three limiting
problems: the problem of Theorems \ref{thm:sharp}--\ref{thm:structure} for
\(N\sim\nu\), including its threshold, where \(P_\mu\) is explicit and nondegenerate
and \(N'(\mu^2)>0\); the Choquard problem for \(\nu\ll N\ll1\); and the Newtonian
boson star of \cite{CGZ-2026} for \(N\sim1\). In the upper part, the frequencies of
minimizers are bounded from below, and we use Theorem \ref{r-thm:C}(a) and a version
of Theorem \ref{r-thm:E} which is uniform in \(\nu\). Part (c) uses Corollary
\ref{r-cor:small-nu} at the frequencies of all minimizers, which is possible by (d).

\subsection{Notation}\label{sec:notation}

We write \(\langle f,g\rangle=\int fg\) for real functions, \(L^2_\rad\) and
\(H^1_\rad\) for the radial subspaces, and \(B_s=\{x\in\mathbb R^3:|x|<s\}\). For
a radial function we write \(f(r)\) and \(f'=\partial_rf\). For a positive
solution \(Q\) of \eqref{eq:EL} we use
\[
\rho=Q^2,
\quad
N=\|Q\|_2^2,
\quad
T=\|\nabla Q\|_2^2,
\quad
V=Y_\mu*\rho,
\quad
E=e^{-\mu|\cdot|}*\rho,
\quad
\varphi=B^{-1}V,
\quad
\psi=\frac{\varphi}{V},
\quad
\theta=\frac{c^2\rho}{V},
\]
\[
D=\int V\rho,
\quad
D_1=\int E\rho,
\quad
G=\|\nabla V\|_2^2,
\quad
W=\|V\|_2^2,
\quad
g_2=V-\mu E,
\quad
\beta=\frac{2\omega+\mu E}{V}.
\]
The operator \(\mathcal K\) is defined by
\[
\mathcal Ku
:=
Q\,\big(Y_\mu*(Qu)\big)
=
c^2Q\,B^{-1}(Qu),
\]
so that \(L_+=L_--2\mathcal K\).

This notation is used in Sections \ref{sec:preliminaries}--\ref{sec:stability} and
in the appendices.

\subsection{Organization}

Sections \ref{sec:preliminaries}--\ref{sec:stability} prove Theorems
\ref{thm:sharp}--\ref{thm:branch-stability}. Section \ref{r-sec:results} states
the results on the frequency and mass problems for screened boson stars, and
Sections \ref{r-sec:prelim}--\ref{r-sec:proofB} contain the proofs of the results
on screened boson stars. Appendix \ref{app:independent} gives an independent proof
of uniqueness at fixed frequency for \(\omega\ge\mu^2\).

\section{Preliminaries}\label{sec:preliminaries}

Throughout this section \(\mu>0\) and \(\omega>0\) are fixed, and
\(Q\in H^1(\mathbb R^3)\) is a nonnegative, nontrivial weak solution of
\eqref{eq:EL}. We use the notation of Section \ref{sec:introduction}.

\subsection{Regularity, positivity and decay}

\begin{lemma}[Regularity, positivity and decay]\label{lem:basic}
	The following assertions hold.
	\begin{enumerate}[(a)]
	\item \(V\in L^\infty(\mathbb R^3)\), \(V>0\), and \(V(x)\to0\) as
	\(|x|\to\infty\).
	\item \(Q,V\in C^\infty(\mathbb R^3)\cap H^k(\mathbb R^3)\) for every
	\(k\in\mathbb N\), and \(Q>0\).
	\item For every \(0<a<\sqrt\omega\) there exists \(C_a>0\) such that
	\[
	Q(x)+|\nabla Q(x)|+|D^2Q(x)|
	\le
	C_ae^{-a|x|},
	\qquad
	x\in\mathbb R^3 .
	\]
	\item If \(\mu<2\sqrt\omega\), then there exists \(C\ge1\) such that, for
	\(|x|\ge1\),
	\[
	V+|\nabla V|+E+|\nabla E|
	\le
	Ce^{-\mu|x|},
	\qquad
	V(x)\ge\frac{e^{-\mu|x|}}{C|x|},
	\qquad
	E(x)\ge\frac{e^{-\mu|x|}}{C}.
	\]
	\end{enumerate}
\end{lemma}

\begin{proof}
	(a) Let \(f=Q^2\). Since \(H^1(\mathbb R^3)\subset L^6(\mathbb R^3)\), we have
	\(f\in L^1\cap L^3\). For every \(x\in\mathbb R^3\) and \(r>0\), since
	\(0<Y_\mu(z)\le|z|^{-1}\), H\"older's inequality gives
	\begin{equation}\label{eq:V-Linfty}
		V(x)
		\le
		\int_{|x-y|<r}\frac{f(y)}{|x-y|}\,dy
		+
		\int_{|x-y|\ge r}\frac{f(y)}{|x-y|}\,dy
		\le
		\Big(\frac{8\pi}{3}\Big)^{2/3}r\,\|f\|_3
		+
		\frac{\|f\|_1}{r}.
	\end{equation}
	Hence \(V\in L^\infty\). Let \(\ep>0\), and choose \(R_0>0\) such that
	\(f_2:=f1_{\{|y|>R_0\}}\) satisfies \(\|f_2\|_1+\|f_2\|_3<\ep\). For
	\(|x|>2R_0\) we have \(|x-y|\ge|x|/2\) when \(|y|\le R_0\), and applying
	\eqref{eq:V-Linfty} with \(r=1\) to \(f_2\), we obtain
	\[
	V(x)
	\le
	\frac{2\|f\|_1}{|x|}
	+
	\Big(\Big(\frac{8\pi}{3}\Big)^{2/3}+1\Big)\ep .
	\]
	Thus \(\limsup_{|x|\to\infty}V(x)\le C\ep\) for every \(\ep>0\). Finally \(V>0\),
	since \(Y_\mu>0\) and \(f\ge0\), \(f\not\equiv0\).

	(b) Since \(V\in L^\infty\), we have \(VQ\in L^2\), and hence
	\(Q=(-\Delta+\omega)^{-1}(VQ)\in H^2\). The space \(H^2(\mathbb R^3)\) is an
	algebra, so \(Q^2\in H^2\). Since \(c^2B^{-1}\) has the kernel \(Y_\mu\), we
	have \(V=c^2B^{-1}Q^2\in H^4\). Repeating the argument, we see that
	\(Q\in H^{2k}\) and \(V\in H^{2k+2}\) for every \(k\). By the Sobolev embedding,
	\(Q,V\in C^\infty\). Moreover
	\[
	-\Delta Q+\omega Q
	=
	VQ
	\ge
	0,
	\qquad
	Q\ge0,
	\qquad
	Q\not\equiv0,
	\]
	and the strong maximum principle \cite[Theorem 3.5]{GT-2001} gives \(Q>0\).

	(c) Let \(0<a<\sqrt\omega\). By (a), there exists \(R_a\ge1\) such that
	\(V\le\omega-a^2\) on \(\{|x|\ge R_a\}\). Let
	\(\phi_a(x)=M e^{-a|x|}\) with \(M=e^{aR_a}\max Q\). Since
	\(-\Delta e^{-a|x|}=(2a|x|^{-1}-a^2)e^{-a|x|}\), we obtain
	\[
	-\Delta\phi_a+(\omega-V)\phi_a
	=
	\Big(\frac{2a}{|x|}-a^2+\omega-V\Big)\phi_a
	\ge
	0
	\qquad\text{in }\Omega:=\{|x|>R_a\}.
	\]
	The function \(w=\phi_a-Q\) satisfies \(-\Delta w+(\omega-V)w\ge0\) in \(\Omega\),
	\(w\ge0\) on \(\partial\Omega\), and \(w(x)\to0\) as \(|x|\to\infty\). If
	\(\inf_\Omega w<0\), the infimum is attained at some \(x_0\in\Omega\), where
	\(-\Delta w(x_0)\le0\) and \((\omega-V(x_0))w(x_0)<0\), a contradiction. Hence
	\(Q\le\phi_a\) on \(\Omega\). For \(|x|\ge1\), the interior estimates
	\cite[Theorems 6.2 and 8.32]{GT-2001} applied to \(-\Delta Q=(V-\omega)Q\) in
	\(B_2(x)\), where \(V\) is bounded in \(C^1\), give
	\[
	|\nabla Q(x)|+|D^2Q(x)|
	\le
	C\sup_{B_2(x)}Q
	\le
	Ce^{2a}C_ae^{-a|x|}.
	\]
	On \(\{|x|\le1\}\) the bound holds since \(Q\in C^\infty\).

	(d) Fix \(a\in(\mu/2,\sqrt\omega)\), so that \(\rho\le C_a^2e^{-2a|y|}\) by (c).
	Since \(e^{-\mu|x-y|}\le e^{-\mu|x|+\mu|y|}\), we get
	\[
	E(x)
	\le
	e^{-\mu|x|}\int_{\mathbb R^3}e^{\mu|y|}\rho(y)\,dy,
	\qquad
	|\nabla E|\le\mu E .
	\]
	For \(V\) we split the integral at \(|y|=|x|/2\). If \(|y|<|x|/2\), then
	\(|x-y|\ge|x|/2\). If \(|y|\ge|x|/2\), we use the bound on \(\rho\). Thus
	\[
	V(x)
	\le
	\frac{2}{|x|}E(x)
	+
	C_a^2e^{-\mu|x|}
	\int_{\mathbb R^3}\frac{e^{-(2a-\mu)|y|}}{|x-y|}\,dy
	\le
	Ce^{-\mu|x|}.
	\]
	Since \(|\nabla Y_\mu(z)|=(\mu+|z|^{-1})Y_\mu(z)\) and \(|z|^{-2}\) is locally
	integrable, the same splitting gives \(|\nabla V(x)|\le Ce^{-\mu|x|}\). For the
	lower bounds we restrict the integrals to \(|y|\le1\). Since
	\(|x-y|\le|x|+1\le2|x|\),
	\[
	V(x)
	\ge
	\frac{e^{-\mu(|x|+1)}}{2|x|}\int_{B_1}\rho,
	\qquad
	E(x)
	\ge
	e^{-\mu(|x|+1)}\int_{B_1}\rho .
	\]
	This proves the lemma.
\end{proof}

\begin{proposition}[Radial monotonicity]\label{prop:radial}
	Let \(Q>0\) be a radial solution of \eqref{eq:EL}. Then
	\[
	Q'(r)<0,
	\qquad
	V'(r)<0
	\qquad
	\text{for every }r>0,
	\]
	and
	\begin{equation}\label{eq:V0}
		V(0)>\omega,
		\qquad
		Q''(0)<0,
		\qquad
		V''(0)\le0 .
	\end{equation}
\end{proposition}

\begin{proof}
	By Proposition \ref{prop:moving-plane} in Appendix \ref{app:moving-plane},
	\(Q\) and \(V\) are radially nonincreasing. In radial coordinates,
	\[
	Q''+\frac2rQ'
	=
	(\omega-V)Q,
	\qquad
	V''+\frac2rV'
	=
	\mu^2V-c^2Q^2 .
	\]
	Differentiating, we see that \(u:=-Q'\ge0\) and \(U:=-V'\ge0\) satisfy
	\begin{equation}\label{eq:l1-derivatives}
		-u''-\frac2ru'+\Big(\frac2{r^2}+\omega-V\Big)u
		=
		-V'Q
		\ge
		0,
		\qquad
		-U''-\frac2rU'+\Big(\frac2{r^2}+\mu^2\Big)U
		=
		-2c^2QQ'
		\ge
		0 .
	\end{equation}
	Suppose that \(u(r_0)=0\) for some \(r_0>0\). Write the first inequality as
	\(u''+\frac2ru'-c_1(r)u\le0\) with \(c_1=\frac2{r^2}+\omega-V\). Since
	\(u\ge0\), we also have \(u''+\frac2ru'-c_1^+u\le0\). The strong maximum
	principle \cite[Theorem 3.5]{GT-2001} in one dimension then gives \(u\equiv0\)
	on \((0,\infty)\). Hence \(Q\) is constant, which is absurd. Therefore
	\(Q'<0\) on \((0,\infty)\), and in the same way \(V'<0\) on \((0,\infty)\).

	If \(V(0)\le\omega\), then \(V<\omega\) on \((0,\infty)\), and
	\[
	r^2Q'(r)
	=
	\int_0^rs^2\big(\omega-V(s)\big)Q(s)\,ds
	>
	0,
	\]
	which contradicts \(Q'<0\). Thus \(V(0)>\omega\). Since \(Q\) is smooth and
	radial, \(3Q''(0)=\Delta Q(0)=(\omega-V(0))Q(0)<0\). Finally,
	\(V'(r)=V''(0)r+O(r^3)\) and \(V'<0\) give \(V''(0)\le0\).
\end{proof}

\begin{lemma}[Asymptotics at infinity]\label{lem:asymptotics}
	Let \(Q>0\) be a radial solution of \eqref{eq:EL}. Then there exists
	\(C_Q>0\) such that
	\begin{equation}\label{eq:asymptotics}
		\lim_{r\to\infty}r\,e^{\sqrt\omega r}Q(r)
		=
		C_Q,
		\qquad
		\lim_{r\to\infty}\frac{Q'(r)}{Q(r)}
		=
		-\sqrt\omega .
	\end{equation}
	In particular, there exists \(C>0\) such that \(|Q'|\le CQ\) on
	\([1,\infty)\), and \(Q(y)\le CQ(x)\) whenever \(|x|\ge2\) and \(|y-x|\le2\).
\end{lemma}

\begin{proof}
	We first show that \(V\) decays exponentially. For \(0\le f\in L^1\cap L^\infty\)
	and \(r>0\),
	\begin{equation}\label{eq:Newton-interpolation}
		\int_{\mathbb R^3}\frac{f(y)}{|x-y|}\,dy
		\le
		2\pi r^2\|f\|_\infty+\frac{\|f\|_1}{r},
		\qquad\text{hence}\qquad
		\int_{\mathbb R^3}\frac{f(y)}{|x-y|}\,dy
		\le
		C_0\|f\|_\infty^{1/3}\|f\|_1^{2/3}.
	\end{equation}
	Let \(a\in(3\sqrt\omega/4,\sqrt\omega)\) with \(a>\sqrt\omega-\mu/2\). By
	Lemma \ref{lem:basic}(c), \(f_x:=\rho1_{\{|y|\ge|x|/2\}}\le C_a^2e^{-a|x|}\).
	Since \(Y_\mu(x-y)\le\frac{2}{|x|}e^{-\mu|x|/2}\) for \(|y|<|x|/2\), we obtain
	from \eqref{eq:Newton-interpolation}
	\[
	V(x)
	\le
	\frac{2N}{|x|}e^{-\mu|x|/2}
	+
	C_0\|f_x\|_\infty^{1/3}N^{2/3}
	\le
	Ce^{-\beta|x|},
	\qquad
	\beta:=\min\Big\{\frac\mu2,\frac{a}{3}\Big\},
	\]
	and \(a+\beta>\sqrt\omega\) by the choice of \(a\).

	Let \(f(r)=rQ(r)\) and \(g(r)=rV(r)Q(r)\ge0\). Then \(-f''+\omega f=g\) on
	\((0,\infty)\), \(f(0)=0\), \(f\) is bounded, and \(0\le g(r)\le Ce^{-(a+\beta)r}\).
	Hence
	\[
	f(r)
	=
	\frac1{\sqrt\omega}
	\Big(
	e^{-\sqrt\omega r}\int_0^r\sinh(\sqrt\omega s)g(s)\,ds
	+
	\sinh(\sqrt\omega r)\int_r^\infty e^{-\sqrt\omega s}g(s)\,ds
	\Big),
	\]
	since the right-hand side solves the same problem and the homogeneous problem has
	only the trivial bounded solution vanishing at \(0\). We obtain
	\[
	e^{\sqrt\omega r}f(r)
	=
	\frac1{\sqrt\omega}\int_0^r\sinh(\sqrt\omega s)g(s)\,ds
	+
	O\big(e^{(\sqrt\omega-a-\beta)r}\big)
	\to
	C_Q
	:=
	\frac1{\sqrt\omega}\int_0^\infty\sinh(\sqrt\omega s)g(s)\,ds
	\in(0,\infty).
	\]
	Differentiating the formula for \(f\), we get
	\[
	f'(r)
	=
	-e^{-\sqrt\omega r}\int_0^r\sinh(\sqrt\omega s)g(s)\,ds
	+
	\cosh(\sqrt\omega r)\int_r^\infty e^{-\sqrt\omega s}g(s)\,ds,
	\]
	and therefore \(e^{\sqrt\omega r}f'(r)\to-\sqrt\omega C_Q\). Consequently
	\(f'/f\to-\sqrt\omega\), and \(Q'/Q=f'/f-1/r\to-\sqrt\omega\). The last
	assertions follow from \eqref{eq:asymptotics}, since \(Q>0\) is continuous.
\end{proof}

\subsection{Integral identities}

\begin{lemma}[Integral identities]\label{lem:identities}
	Let \(Q>0\) solve \eqref{eq:EL}. Then \(E=2\mu\varphi\), and
	\begin{align}
		&c^2N
		=
		\mu^2\int_{\mathbb R^3}V\,dx,
		\qquad
		c^2D
		=
		G+\mu^2W,
		\qquad
		c^2D_1
		=
		2\mu W,
		\label{eq:id1}\\
		&T+\omega N
		=
		D,
		\qquad
		4T
		=
		D+\mu D_1,
		\qquad
		4\omega N
		=
		3D-\mu D_1,
		\label{eq:id2}\\
		&\cE_\mu(Q)
		=
		\frac{\mu D_1-D}{8}
		=
		\frac{\mu^2W-G}{8c^2}
		=
		-\frac18\int_{\mathbb R^3}g_2\rho\,dx,
		\label{eq:id3}\\
		&3G
		=
		\mu^2\int_{\mathbb R^3}V(4\omega-V)\,dx .
		\label{eq:id4}
	\end{align}
\end{lemma}

\begin{proof}
	In Fourier variables,
	\[
	\widehat{e^{-\mu|\cdot|}}(k)
	=
	\frac{8\pi\mu}{(|k|^2+\mu^2)^2},
	\qquad
	\widehat{Y_\mu}(k)
	=
	\frac{4\pi}{|k|^2+\mu^2},
	\]
	so that \(E=2\mu B^{-1}V=2\mu\varphi\). By Fubini's theorem,
	\(\int V=\|Y_\mu\|_1N=c^2\mu^{-2}N\). Since \(BV=c^2\rho\) and \(V\in H^2\),
	\[
	c^2D
	=
	\langle BV,V\rangle
	=
	G+\mu^2W,
	\qquad
	c^2D_1
	=
	2\mu\langle c^2\rho,\varphi\rangle
	=
	2\mu\langle BV,B^{-1}V\rangle
	=
	2\mu W .
	\]
	This proves \eqref{eq:id1}. The first identity in \eqref{eq:id2} is
	\(\langle-\Delta Q+\omega Q-VQ,Q\rangle=0\). For the second one, let
	\[
	S(u)
	:=
	\frac12\|\nabla u\|_2^2
	+
	\frac\omega2\|u\|_2^2
	-
	\frac14D_\mu(u),
	\qquad
	u_\la:=Q(\cdot/\la).
	\]
	By Lemma \ref{lem:basic}(c), \(x\cdot\nabla Q\in H^1\), so
	\(\la\mapsto u_\la\in H^1\) is \(C^1\) near \(\la=1\). Since
	\(Y_\mu(\la z)=\la^{-1}Y_{\la\mu}(z)\), we have
	\[
	S(u_\la)
	=
	\frac\la2T
	+
	\frac{\omega\la^3}{2}N
	-
	\frac{\la^5}{4}D_{\la\mu}(Q),
	\qquad
	\partial_\mu D_\mu(Q)
	=
	-D_1 .
	\]
	Since \(Q\) is a critical point of \(S\),
	\(\frac{d}{d\la}S(u_\la)|_{\la=1}=0\), that is,
	\[
	2T+6\omega N
	=
	5D-\mu D_1 .
	\]
	Together with \(T+\omega N=D\), this gives the remaining identities in
	\eqref{eq:id2}. Then
	\[
	\cE_\mu(Q)
	=
	\frac T2-\frac D4
	=
	\frac{D+\mu D_1}{8}-\frac{2D}{8}
	=
	\frac{\mu D_1-D}{8},
	\]
	and \eqref{eq:id1} gives the other expressions in \eqref{eq:id3}; note that
	\(\int g_2\rho=D-\mu D_1\). Finally, \eqref{eq:id2} and \eqref{eq:id1} give
	\[
	4\omega c^2N
	=
	3c^2D-\mu c^2D_1
	=
	3G+3\mu^2W-2\mu^2W
	=
	3G+\mu^2W,
	\]
	and inserting \(c^2N=\mu^2\int V\) yields \eqref{eq:id4}.
\end{proof}

\subsection{The linearized operators}

\begin{lemma}[Linearized operators]\label{lem:operators}
	Let \(Q>0\) solve \eqref{eq:EL}. On real-valued functions, the operators
	\[
	L_-
	=
	-\Delta+\omega-V,
	\qquad
	L_+
	=
	L_--2\mathcal K
	\]
	are self-adjoint on \(L^2(\mathbb R^3)\) with domain \(H^2(\mathbb R^3)\), and
	commute with rotations. The operator \(\mathcal K\) is bounded, nonnegative and
	compact, and
	\[
	\sigma_{\rm ess}(L_\pm)
	=
	[\omega,\infty).
	\]
	Moreover, \(L_-\ge0\) and \(\ker L_-=\spn\{Q\}\).
\end{lemma}

\begin{proof}
	Since \(V\in L^\infty\), \(L_-\) is self-adjoint on \(H^2\). We have
	\(\mathcal K=c^2(QB^{-1/2})(B^{-1/2}Q)\), where multiplication by \(Q\) is
	bounded and \(B^{-1/2}Q\) is compact on \(L^2\), because \(Q\in L^4\) and
	\((|k|^2+\mu^2)^{-1/2}\in L^4(\mathbb R^3)\), so that \(B^{-1/2}Q\) belongs to the
	Schatten class \(\mathfrak S_4\) \cite[Theorem XI.20]{RSIV-1978}. Hence
	\(\mathcal K\) is compact, and
	\[
	\langle\mathcal Ku,u\rangle
	=
	c^2\big\|B^{-1/2}(Qu)\big\|_2^2
	\ge
	0 .
	\]
	Since \(V\to0\) at infinity, \(V(-\Delta+1)^{-1}\) is compact, and Weyl's theorem
	gives \(\sigma_{\rm ess}(L_\pm)=\sigma_{\rm ess}(-\Delta+\omega)=[\omega,\infty)\).
	Rotation invariance is clear. Finally, \(Q>0\) satisfies \(L_-Q=0\). The ground
	state representation \(\langle L_-(Qh),Qh\rangle=\int Q^2|\nabla h|^2\) for
	\(h\in C_c^\infty\) (see Lemma \ref{lem:gsr}) shows \(L_-\ge0\) and that
	\(0\) is a simple eigenvalue.
\end{proof}

\begin{definition}\label{def:morse}
	Let \(Q>0\) be a radial solution of \eqref{eq:EL}. We say that \(Q\) has radial
	Morse index one if \(L_+\), restricted to \(L^2_\rad(\mathbb R^3)\), has exactly
	one negative eigenvalue (counted with multiplicity).
\end{definition}

\begin{lemma}[Scaling identities]\label{lem:lin}
	Let \(Q>0\) solve \eqref{eq:EL}, and let \(\Lambda Q:=2Q+x\cdot\nabla Q\). Then
	\begin{equation}\label{eq:Lplus}
		L_-Q=0,
		\qquad
		L_+Q=-2VQ,
		\qquad
		L_+\Lambda Q
		=
		-(2\omega+\mu E)Q
		=
		-\beta VQ,
		\qquad
		\langle Q,\Lambda Q\rangle
		=
		\frac N2 .
	\end{equation}
	Moreover,
	\begin{equation}\label{eq:beta}
		\beta
		=
		\frac{2\omega}{V}+2\mu^2\psi,
		\qquad
		\frac{g_2}{V}
		=
		1-2\mu^2\psi .
	\end{equation}
	If \(\omega\mapsto Q_\omega\in H^2\) is a \(C^1\) family of solutions of
	\eqref{eq:EL}, then
	\[
	L_+\partial_\omega Q_\omega
	=
	-Q_\omega,
	\qquad
	\frac{d}{d\omega}\cE_\mu(Q_\omega)
	=
	-\frac\omega2N'(\omega),
	\qquad
	N(\omega):=\|Q_\omega\|_2^2 .
	\]
\end{lemma}

\begin{proof}
	Since \(c^2B^{-1}\rho=V\), we have \(\mathcal KQ=VQ\), and hence
	\(L_+Q=L_-Q-2VQ=-2VQ\). For \(\la>0\), the function \(Q_\la=\la^2Q(\la\,\cdot)\)
	satisfies
	\[
	-\Delta Q_\la+\la^2\omega Q_\la
	=
	\big(Y_{\la\mu}*Q_\la^2\big)Q_\la .
	\]
	Indeed, the substitution \(y=\la y'\) and \(Y_\mu(\la z)=\la^{-1}Y_{\la\mu}(z)\)
	give \(\big(Y_{\la\mu}*Q_\la^2\big)(x)=\la^2V(\la x)\). Differentiating at
	\(\la=1\), and using
	\[
	\partial_\la Y_{\la\mu}\big|_{\la=1}
	=
	-\mu e^{-\mu|\cdot|},
	\qquad
	\partial_\la Q_\la\big|_{\la=1}
	=
	\Lambda Q,
	\]
	we obtain \(L_+\Lambda Q+2\omega Q+\mu EQ=0\). Moreover,
	\[
	\langle Q,\Lambda Q\rangle
	=
	2N+\frac12\int_{\mathbb R^3}x\cdot\nabla\rho\,dx
	=
	2N-\frac32N
	=
	\frac N2 .
	\]
	Identity \eqref{eq:beta} follows from \(E=2\mu\varphi\). Differentiating
	\eqref{eq:EL} in \(\omega\) gives \(L_+\partial_\omega Q_\omega=-Q_\omega\).
	Finally, since \(\cE_\mu'(Q)=-\Delta Q-VQ=-\omega Q\),
	\[
	\frac{d}{d\omega}\cE_\mu(Q_\omega)
	=
	-\omega\langle Q_\omega,\partial_\omega Q_\omega\rangle
	=
	-\frac\omega2N'(\omega).
	\qedhere
	\]
\end{proof}

\begin{lemma}[A two-dimensional lemma]\label{lem:2d}
	Let \(L\) be a self-adjoint operator, bounded from below, on a real Hilbert space
	\(\mathcal H\), with quadratic form \(\mathcal Q\) and form domain
	\(\mathcal D\).
	\begin{enumerate}[(a)]
	\item Suppose that the spectral subspace of \(L\) for \((-\infty,0)\) has
	dimension at most one, and that \(g\in\mathcal D\) satisfies \(\mathcal Q(g)<0\).
	Then \(\mathcal Q(v)\ge0\) for every \(v\in\mathcal D\) with
	\(\mathfrak q(v,g)=0\), where \(\mathfrak q\) is the bilinear form of \(L\). If
	\(g\in D(L)\), then \(\mathfrak q(v,g)=\langle v,Lg\rangle\).
	\item Suppose that \(L\) is invertible, that its spectral subspace for
	\((-\infty,0)\) has dimension one, and that \(\langle L^{-1}f,f\rangle<0\). Then
	\(\mathcal Q(v)\ge0\) for every \(v\in\mathcal D\) with \(\langle v,f\rangle=0\).
	\item Suppose that \(L\) is invertible, that its spectral subspace for
	\((-\infty,0)\) is spanned by one eigenvector, and that \(\mathcal Q\ge0\) on
	\(f^\perp\cap\mathcal D\). Then \(\langle L^{-1}f,f\rangle\le0\).
	\end{enumerate}
\end{lemma}

\begin{proof}
	(a) Let \(v\in\mathcal D\) with \(\mathfrak q(v,g)=0\) and \(\mathcal Q(v)<0\).
	If \(v=tg\), then \(0=\mathfrak q(v,g)=t\mathcal Q(g)\), so \(t=0\) and
	\(v=0\), which is impossible. Hence \(v\) and \(g\) are linearly independent, and
	\[
	\mathcal Q(ag+bv)
	=
	a^2\mathcal Q(g)+b^2\mathcal Q(v)
	<
	0,
	\qquad
	(a,b)\ne(0,0).
	\]
	By the min-max principle, the spectral subspace of \(L\) for \((-\infty,0)\) has
	dimension at least two, a contradiction.

	(b) Apply (a) with \(g=L^{-1}f\), for which \(\mathcal Q(g)=\langle f,L^{-1}f\rangle<0\)
	and \(Lg=f\).

	(c) Let \(Le_1=-\la_1e_1\) with \(\|e_1\|=1\) and \(\la_1>0\). If
	\(\langle e_1,f\rangle=0\), then \(\mathcal Q(e_1)=-\la_1<0\) contradicts the
	assumption. Let \(u=L^{-1}f\),
	\(t=\langle u,f\rangle/\langle e_1,f\rangle\) and \(v=u-te_1\in f^\perp\). Then
	\[
	0
	\le
	\mathcal Q(v)
	=
	\langle f,u\rangle
	-
	2t\langle f,e_1\rangle
	-
	\la_1t^2
	=
	-\langle f,u\rangle
	-
	\la_1t^2,
	\]
	and hence \(\langle L^{-1}f,f\rangle=\langle f,u\rangle\le0\).
\end{proof}

\section{The sharp inequality and the binding threshold}\label{sec:threshold}

\subsection{Two sharp Gagliardo--Nirenberg inequalities}

\begin{lemma}[Two sharp Gagliardo--Nirenberg inequalities]\label{lem:GN}
	The following assertions hold.
	\begin{enumerate}[(a)]
	\item There exists \(C_W>0\) such that, for every \(u\in H^1(\mathbb R^3;\mathbb C)\),
	\begin{equation}\label{eq:Weinstein}
		\|u\|_3^3
		\le
		C_W\,
		\|u\|_2^{3/2}\,
		\|\nabla u\|_2^{3/2},
	\end{equation}
	with equality if and only if \(u=aR(b(\cdot-y))\) for some \(a\in\mathbb C\),
	\(b>0\) and \(y\in\mathbb R^3\).
	\item Let \(\mu>0\). There exists \(C_\mu>0\) such that, for every real
	\(f\in H^1(\mathbb R^3)\),
	\begin{equation}\label{eq:fixed-frequency-GN}
		\|f\|_3^3
		\le
		C_\mu\,
		\langle Bf,f\rangle^{3/2},
		\qquad
		\langle Bf,f\rangle
		=
		\|\nabla f\|_2^2+\mu^2\|f\|_2^2,
	\end{equation}
	with equality if and only if \(f=aR(\mu(\cdot-y))\) for some \(a\in\mathbb R\)
	and \(y\in\mathbb R^3\).
	\end{enumerate}
\end{lemma}

\begin{proof}
	We first prove (b). If \(f(x)=g(\mu x)\), then
	\[
	\|f\|_3^3
	=
	\mu^{-3}\|g\|_3^3,
	\qquad
	\langle Bf,f\rangle
	=
	\mu^{-1}\big(\|\nabla g\|_2^2+\|g\|_2^2\big),
	\]
	so \(C_\mu=\mu^{-3/2}C_1\), and it suffices to take \(\mu=1\). Let
	\[
	J(g)
	:=
	\frac{\|g\|_3^3}{\|g\|_{H^1}^3},
	\qquad
	g\in H^1(\mathbb R^3)\setminus\{0\}.
	\]
	By the Sobolev inequality, \(\sup J<\infty\). Let \((g_n)\) be a maximizing
	sequence. Since \(J\) is homogeneous of degree zero, we may assume
	\(\|g_n\|_{H^1}=1\). Replacing \(g_n\) by \(|g_n|^*\), the \(L^p\)-norms are
	preserved and \(\|\nabla|g_n|^*\|_2\le\|\nabla g_n\|_2\)
	\cite[Theorem 6.17 and Lemma 7.17]{LL-2001}. Hence we may assume that the \(g_n\)
	are nonnegative, radial and radially nonincreasing, with \(\|g_n\|_{H^1}\le1\).
	By the compact embedding \(H^1_\rad\subset L^3\) \cite{S-1977}, after passing to
	a subsequence, \(g_n\rightharpoonup g\) in \(H^1\) and \(g_n\to g\) in \(L^3\).
	Then \(\|g\|_3^3=\sup J>0\) and \(\|g\|_{H^1}\le1\), so \(J(g)\ge\sup J\), and
	\(g\) is a maximizer.

	Let \(g\) be any maximizer. For \(\phi\in H^1\),
	\(\frac{d}{dt}\log J(g+t\phi)|_{t=0}=0\) gives
	\[
	-\Delta g+g
	=
	\gamma\,|g|g,
	\qquad
	\gamma
	:=
	\frac{\|g\|_{H^1}^2}{\|g\|_3^3}
	>
	0 .
	\]
	By a bootstrap argument as in Lemma \ref{lem:basic}(b), \(g\) is continuous.
	Since \(J(|g|)\ge J(g)\), \(|g|\) is also a maximizer, and it satisfies
	\(-\Delta|g|+|g|=\gamma'|g|^2\ge0\) for some \(\gamma'>0\). The strong maximum
	principle gives \(|g|>0\). Hence \(g\) has a constant sign. By \cite{GNN-1981},
	the positive solution \(|g|\) of \(-\Delta v+v=\gamma'v^2\) is radially
	symmetric about some \(y\in\mathbb R^3\), and by \cite{K-1989},
	\(|g|=(\gamma')^{-1}R(\cdot-y)\). Conversely, every function \(aR(\cdot-y)\) is a
	maximizer. This proves (b).

	The proof of (a) is the same, with \(J\) replaced by
	\[
	J_W(u)
	:=
	\frac{\|u\|_3^3}{\|u\|_2^{3/2}\|\nabla u\|_2^{3/2}},
	\]
	which is invariant under \(u\mapsto au(b\,\cdot)\), so that we may normalize
	\(\|u_n\|_2=\|\nabla u_n\|_2=1\) \cite{W-1983}. If \(u\) is a maximizer, then
	\(J_W(|u|)\ge J_W(u)\), with strict inequality unless
	\(\|\nabla|u|\|_2=\|\nabla u\|_2\). Hence \(|u|\) is a maximizer and
	\(\|\nabla|u|\|_2=\|\nabla u\|_2\). The Euler--Lagrange equation for \(|u|\)
	reads
	\[
	-\Delta|u|+\alpha|u|
	=
	\gamma|u|^2,
	\qquad
	\alpha
	=
	\frac{\|\nabla u\|_2^2}{\|u\|_2^2},
	\qquad
	\gamma
	=
	\frac{2\|\nabla u\|_2^2}{\|u\|_3^3}.
	\]
	Thus \(|u|>0\), and \(u=e^{i\theta}|u|\) by \cite[Theorem 7.8]{LL-2001}.
	Moreover \(v(x)=\frac{\gamma}{\alpha}|u|(x/\sqrt\alpha)\) solves
	\(-\Delta v+v=v^2\), so \(|u|=\frac\alpha\gamma R(\sqrt\alpha(\cdot-y))\) by
	\cite{GNN-1981,K-1989}.
\end{proof}

\subsection{The sharp inequality}

\begin{theorem}[Sharp Yukawa inequality]\label{thm:sharp-ineq}
	Inequality \eqref{eq:sharp} holds for every \(u\in H^1(\mathbb R^3)\), with
	equality if and only if \(u=0\) or \(u=aP_\mu(\cdot-y)\) for some
	\(a\in\mathbb C\setminus\{0\}\) and \(y\in\mathbb R^3\).
\end{theorem}

\begin{proof}
	Let \(\rho=|u|^2\in L^1\cap L^3\) and \(f=B^{-1}\rho\). Since \(B^{-1}\) is
	positivity preserving, \(f\ge0\), and \(f\in H^1\). By H\"older's inequality and
	\eqref{eq:fixed-frequency-GN},
	\[
	\langle Bf,f\rangle
	=
	\langle\rho,f\rangle
	\le
	\|\rho\|_{3/2}\|f\|_3
	\le
	\|u\|_3^2\,C_\mu^{1/3}\langle Bf,f\rangle^{1/2}.
	\]
	Hence \(\langle Bf,f\rangle\le C_\mu^{2/3}\|u\|_3^4\). Since \(c^2B^{-1}\) has
	kernel \(Y_\mu\), we obtain from \eqref{eq:Weinstein}
	\begin{equation}\label{eq:K-constant}
		D_\mu(u)
		=
		c^2\langle\rho,B^{-1}\rho\rangle
		=
		c^2\langle Bf,f\rangle
		\le
		c^2C_\mu^{2/3}\|u\|_3^4
		\le
		K\,\|u\|_2^2\,\|\nabla u\|_2^2,
		\qquad
		K:=c^2C_\mu^{2/3}C_W^{4/3}.
	\end{equation}

	We claim that \(K=2/N_c\). By \eqref{eq:P} and \eqref{eq:R},
	\[
	-\Delta P_\mu+\mu^2P_\mu
	=
	cP_\mu^2,
	\qquad\text{so that}\qquad
	B^{-1}P_\mu^2
	=
	\frac{P_\mu}{c},
	\qquad
	Y_\mu*P_\mu^2
	=
	cP_\mu .
	\]
	For \(u=P_\mu\) all three inequalities in \eqref{eq:K-constant} are equalities.
	Indeed, \(P_\mu\) is an optimizer of \eqref{eq:Weinstein}, \(f=P_\mu/c\) is an
	optimizer of \eqref{eq:fixed-frequency-GN}, and equality holds in H\"older's
	inequality because \(f^3\) is proportional to \(\rho^{3/2}\). Hence
	\[
	D_\mu(P_\mu)
	=
	K\,N_c\,\|\nabla P_\mu\|_2^2 .
	\]
	On the other hand, \(P_\mu\) is a positive solution of \eqref{eq:EL} with
	\(\omega=\mu^2\) and \(V=cP_\mu\). Lemma \ref{lem:identities} gives
	\(W=c^2N_c\), \(D_1=2\mu W/c^2=2\mu N_c\), and
	\[
	4\mu^2N_c
	=
	3D-\mu D_1
	=
	3D-2\mu^2N_c .
	\]
	Therefore \(D=2\mu^2N_c\) and \(T=D-\mu^2N_c=\mu^2N_c\), so \(D=2T\). Thus
	\(K=2/N_c\).

	Suppose now that \(u\ne0\) gives equality in \eqref{eq:sharp}. Then equality
	holds in \eqref{eq:Weinstein}, so \(u=aR(b(\cdot-y))\) by Lemma
	\ref{lem:GN}(a). Equality in H\"older's inequality gives \(f=\la|u|\) for some
	\(\la>0\), and equality in \eqref{eq:fixed-frequency-GN} gives
	\(f=a'R(\mu(\cdot-y'))\). Hence \(b=\mu\), \(y=y'\), and \(u=aP_\mu(\cdot-y)\)
	after renaming \(a\). Conversely, every such \(u\) gives equality by homogeneity.
\end{proof}

\subsection{Threshold, existence and localization}

\begin{theorem}[Binding threshold]\label{thm:threshold}
	Let \(\mu>0\).
	\begin{enumerate}[(a)]
	\item \(e_\mu(N)=0\) for \(0<N\le N_c\). For \(N<N_c\) it is not attained, and
	for \(N=N_c\) the minimizers are exactly \(e^{i\theta}P_\mu(\cdot-y)\).
	\item For \(N>N_c\), \(e_\mu(N)\) is finite, satisfies the bound in Theorem
	\ref{thm:sharp}(b), and is attained.
	\item Let \(N\ge N_c\). Every minimizer of \(e_\mu(N)\) is of the form
	\(e^{i\theta}Q(\cdot-y)\), where \(Q\) is a positive radial solution of
	\eqref{eq:EL} with
	\[
	\omega
	=
	\frac{D_\mu(Q)-\|\nabla Q\|_2^2}{N}
	>
	0 .
	\]
	Moreover, \(\langle L_+v,v\rangle\ge0\) for every real \(v\in H^1\) with
	\(\langle v,Q\rangle=0\), and \(Q\) has radial Morse index one.
	\item Let \(N>N_c\). For every minimizer as in (c), \(\omega\ge\mu^2N/N_c\).
	\end{enumerate}
\end{theorem}

\begin{proof}
	(a) Let \(\|u\|_2^2=N\le N_c\). By \eqref{eq:sharp},
	\[
	\cE_\mu(u)
	\ge
	\frac12\|\nabla u\|_2^2-\frac{N}{2N_c}\|\nabla u\|_2^2
	=
	\frac12\Big(1-\frac N{N_c}\Big)\|\nabla u\|_2^2
	\ge
	0 .
	\]
	For \(u_\la=\la^{3/2}u(\la\,\cdot)\), we have \(\|u_\la\|_2=\|u\|_2\) and
	\(\cE_\mu(u_\la)\le\frac{\la^2}{2}\|\nabla u\|_2^2\to0\) as \(\la\to0\). Hence
	\(e_\mu(N)=0\). If \(N<N_c\) and \(u\ne0\), the lower bound is strictly positive,
	so \(e_\mu(N)\) is not attained. If \(N=N_c\) and \(\cE_\mu(u)=0\), then equality
	holds in \eqref{eq:sharp}, and Theorem \ref{thm:sharp-ineq} gives
	\(u=aP_\mu(\cdot-y)\) with \(|a|=1\).

	(b) Since \(Y_\mu\le Y_0\), the Hardy--Littlewood--Sobolev and
	Gagliardo--Nirenberg inequalities give
	\[
	D_\mu(u)
	\le
	C\|u\|_{12/5}^4
	\le
	CN^{3/2}\|\nabla u\|_2,
	\qquad\text{so that}\qquad
	\cE_\mu(u)
	\ge
	\frac12\|\nabla u\|_2^2-CN^{3/2}\|\nabla u\|_2
	\ge
	-C'N^3 .
	\]
	By Theorem \ref{thm:sharp-ineq}, \(\|\nabla P_\mu\|_2^2=\mu^2N_c\) and
	\(D_\mu(P_\mu)=2\mu^2N_c\). Hence
	\[
	\cE_\mu\Big(\sqrt{N/N_c}\,P_\mu\Big)
	=
	\frac{N}{2N_c}\mu^2N_c
	-
	\frac{N^2}{4N_c^2}2\mu^2N_c
	=
	-\frac{\mu^2N}{2N_c}(N-N_c).
	\]
	Let \((u_n)\) be a minimizing sequence. Replacing \(u_n\) by \(|u_n|^*\), the
	\(L^2\)-norm is preserved, the kinetic energy does not increase
	\cite[Theorem 6.17 and Lemma 7.17]{LL-2001}, and \(D_\mu\) does not decrease by
	Riesz's rearrangement inequality \cite[Theorem 3.7]{LL-2001}. Hence we may assume
	that the \(u_n\) are nonnegative, radial and radially nonincreasing. By the lower
	bound above, \((u_n)\) is bounded in \(H^1\). By \cite{S-1977}, after passing to
	a subsequence, \(u_n\rightharpoonup u\) in \(H^1\) and \(u_n\to u\) in
	\(L^{12/5}\). Thus \(D_\mu(u_n)\to D_\mu(u)\), and
	\[
	\cE_\mu(u)
	\le
	\liminf_{n\to\infty}\cE_\mu(u_n)
	=
	e_\mu(N)
	<
	0 .
	\]
	In particular \(u\ne0\). Let \(M:=\|u\|_2^2\le N\), and suppose \(M<N\). With
	\(s=\sqrt{N/M}>1\),
	\[
	e_\mu(N)
	\le
	\cE_\mu(su)
	=
	\frac{s^2}{2}\|\nabla u\|_2^2-\frac{s^4}{4}D_\mu(u)
	<
	s^2\cE_\mu(u)
	\le
	s^2e_\mu(N)
	<
	e_\mu(N),
	\]
	a contradiction. Hence \(M=N\), and \(u\) is a minimizer.

	(c) Let \(u\) be a minimizer. Then \(\cE_\mu(|u|)\le\cE_\mu(u)\), so \(|u|\) is
	also a minimizer, and \(\|\nabla|u|\|_2=\|\nabla u\|_2\). By the Lagrange
	multiplier rule, \(|u|\) is a weak solution of \eqref{eq:EL} for some
	\(\omega\in\mathbb R\). We first show that \(\omega>0\). Testing the weak equation
	with \(|u|\), we get
	\[
	\omega N
	=
	D_\mu(|u|)-\|\nabla|u|\|_2^2 .
	\]
	By (a) and (b), \(\cE_\mu(|u|)=e_\mu(N)\le0\), that is,
	\(D_\mu(|u|)\ge2\|\nabla|u|\|_2^2\). Since \(|u|\ne0\) belongs to \(H^1\), we
	have \(\|\nabla|u|\|_2>0\), and therefore
	\[
	\omega N
	\ge
	\|\nabla|u|\|_2^2
	>
	0 .
	\]
	Hence Section \ref{sec:preliminaries} applies to \(|u|\). Lemma
	\ref{lem:basic}(b) gives \(|u|>0\), and \(u=e^{i\theta}|u|\) by
	\cite[Theorem 7.8]{LL-2001}. Next, \(|u|^*\) is also a minimizer, so
	\(D_\mu(|u|^*)=D_\mu(|u|)\). Since \(Y_\mu\) is strictly symmetric decreasing,
	the equality case of Riesz's inequality \cite[Theorem 3.9]{LL-2001} gives
	\(|u|=|u|^*(\cdot-y)\). We set \(Q=|u|^*\). Then \(Q\) solves \eqref{eq:EL} with
	\(\omega=(D_\mu(Q)-\|\nabla Q\|_2^2)/N>0\).

	For the second-order condition, let \(v\in H^1\) be real with
	\(\langle v,Q\rangle=0\), and let
	\[
	u(t)
	=
	\Big(1+\frac{t^2\|v\|_2^2}{N}\Big)^{-1/2}(Q+tv)
	=
	Q+tv-\frac{t^2\|v\|_2^2}{2N}Q+O(t^3)
	\quad\text{in }H^1 .
	\]
	Then \(\|u(t)\|_2^2=N\), and \(\cE_\mu\) is \(C^2\) on real \(H^1\). Since
	\(\cE_\mu'(Q)=-\omega Q\), \(\langle\cE_\mu'(Q),v\rangle=0\) and
	\(\langle\cE_\mu'(Q),Q\rangle=-\omega N\), we obtain
	\[
	\cE_\mu(u(t))
	=
	\cE_\mu(Q)
	+
	\frac{t^2}{2}
	\Big(
	\omega\|v\|_2^2
	+
	\langle\cE_\mu''(Q)v,v\rangle
	\Big)
	+
	O(t^3)
	=
	\cE_\mu(Q)
	+
	\frac{t^2}{2}\langle L_+v,v\rangle
	+
	O(t^3).
	\]
	Since \(Q\) is a minimizer, \(\langle L_+v,v\rangle\ge0\). Consequently, the
	spectral subspace of \(L_+\) for \((-\infty,0)\) has dimension at most one. Since
	\(\langle L_+Q,Q\rangle=-2D<0\), it has dimension exactly one. The corresponding
	eigenvalue is simple, and since \(L_+\) commutes with rotations, its eigenfunction
	is radial. Hence \(Q\) has radial Morse index one.

	(d) Let \(h(t):=\cE_\mu(\sqrt t\,Q)=\frac t2T-\frac{t^2}{4}D\), \(t>0\). Then
	\(h\) is concave and
	\[
	h'(1)
	=
	\frac{T-D}{2}
	=
	-\frac{\omega N}{2}.
	\]
	For \(M>0\) and \(t=M/N\), we have \(\|\sqrt t\,Q\|_2^2=M\), and therefore
	\begin{equation}\label{eq:supergrad}
		e_\mu(M)
		\le
		h(t)
		\le
		h(1)+h'(1)(t-1)
		=
		e_\mu(N)-\frac\omega2(M-N).
	\end{equation}
	Taking \(M=N_c<N\) and using (a) and (b), we obtain
	\[
	0
	\le
	e_\mu(N)+\frac\omega2(N-N_c)
	\le
	-\frac{\mu^2N}{2N_c}(N-N_c)+\frac\omega2(N-N_c).
	\]
	Since \(N>N_c\), this gives \(\omega\ge\mu^2N/N_c\).
\end{proof}

\begin{proof}[Proof of Theorem \ref{thm:sharp}]
	Inequality \eqref{eq:sharp} and its equality cases are Theorem
	\ref{thm:sharp-ineq}; parts (a) and (b) are Theorem \ref{thm:threshold}(a) and (b).
\end{proof}

\section{The comparison principle and the point \texorpdfstring{\(\omega=\mu^2\)}{omega=mu2}}\label{sec:comparison}

\begin{proposition}[Comparison identity]\label{prop:comparison}
	Let \(Q>0\) solve \eqref{eq:EL}, and let \(\delta=\omega-\mu^2\). Then
	\(D_V:=V-cQ\in H^2\) satisfies
	\begin{equation}\label{eq:comparison-identity}
		(B+cQ)D_V
		=
		c\delta Q .
	\end{equation}
	The operator \((B+cQ)^{-1}\) is positivity preserving, the function
	\(y:=(B+cQ)^{-1}Q\) is positive, and
	\[
	V-cQ
	=
	c\delta\,y .
	\]
	In particular, \(\sign(V-cQ)=\sign\delta\) pointwise.
\end{proposition}

\begin{proof}
	Since \(BV=c^2Q^2\) and \(BQ=-\Delta Q+\mu^2Q=VQ-\delta Q\), we have
	\[
	BD_V
	=
	c^2Q^2-cVQ+c\delta Q,
	\qquad
	(B+cQ)D_V
	=
	c^2Q^2-cVQ+c\delta Q+cQV-c^2Q^2
	=
	c\delta Q .
	\]
	Let \(0\le f\in L^2\) and \(u=(B+cQ)^{-1}f\in H^2\). Testing the equation with
	\(u^-=\max\{-u,0\}\in H^1\), we get
	\[
	-\|\nabla u^-\|_2^2-\int_{\mathbb R^3}(\mu^2+cQ)(u^-)^2\,dx
	=
	\langle f,u^-\rangle
	\ge
	0,
	\]
	so \(u^-=0\). Hence \(y\ge0\). Since \(-\Delta y+(\mu^2+cQ)y=Q>0\), the strong
	maximum principle gives \(y>0\). Finally, \(D_V\) and \(c\delta y\) are two
	\(L^2\)-solutions of \eqref{eq:comparison-identity}, and \(B+cQ\ge\mu^2\) is
	injective, so \(D_V=c\delta y\).
\end{proof}

\begin{proposition}[The point \(\omega=\mu^2\)]\label{prop:anchor}
	Let \(\omega=\mu^2\), and let \(Q>0\) solve \eqref{eq:EL}. Then \(V=cQ\) and
	\(Q=P_\mu(\cdot-y)\) for some \(y\in\mathbb R^3\). Moreover:
	\begin{enumerate}[(a)]
	\item \(L_+=(A+cP_\mu)A^{-1}(A-2cP_\mu)\) with \(A=-\Delta+\mu^2\), and
	\(\ker L_+=\spn\{\partial_1P_\mu,\partial_2P_\mu,\partial_3P_\mu\}\);
	\item \(\|\nabla P_\mu\|_2^2=\mu^2N_c\), \(D_\mu(P_\mu)=2\mu^2N_c\) and
	\(\cE_\mu(P_\mu)=0\);
	\item \(P_\mu\) has radial Morse index one, and \(L_+\) is invertible on
	\(L^2_\rad\).
	\end{enumerate}
\end{proposition}

\begin{proof}
	By Proposition \ref{prop:comparison} with \(\delta=0\), \(V=cQ\). Hence
	\(-\Delta Q+\mu^2Q=cQ^2\), and \(v(x):=\frac{c}{\mu^2}Q(x/\mu)\) solves
	\(-\Delta v+v=v^2\). By \cite{GNN-1981,K-1989}, \(v=R(\cdot-y')\), that is,
	\(Q=P_\mu(\cdot-y)\) with \(y=y'/\mu\).

	(a) Since \(A=B\) and \(c^2A^{-1}P_\mu^2=cP_\mu\), we have
	\(L_+=A-cP_\mu-2c^2P_\mu A^{-1}P_\mu\), and
	\[
	(A+cP_\mu)A^{-1}(A-2cP_\mu)
	=
	(A+cP_\mu)\big(1-2cA^{-1}P_\mu\big)
	=
	A-cP_\mu-2c^2P_\mu A^{-1}P_\mu .
	\]
	Since \(A+cP_\mu\ge\mu^2\) and \(A^{-1}\) are injective,
	\(\ker L_+=\ker(A-2cP_\mu)\). After the scaling \(x\mapsto\mu x\), the operator
	\(A-2cP_\mu\) becomes \(\mu^2(-\Delta+1-2R)\), whose kernel is spanned by
	\(\partial_jR\) \cite{K-1989,W-1985}.

	(b) This was shown in the proof of Theorem \ref{thm:sharp-ineq}. Then
	\(\cE_\mu(P_\mu)=\frac12\mu^2N_c-\frac14\cdot2\mu^2N_c=0\).

	(c) By Theorem \ref{thm:threshold}(a), \(P_\mu\) is a minimizer of
	\(e_\mu(N_c)\). The argument in the proof of Theorem \ref{thm:threshold}(c)
	gives radial Morse index one. By (a), \(\ker L_+\cap L^2_\rad=\{0\}\), and since
	\(0\notin\sigma_{\rm ess}(L_+)\), \(L_+\) is invertible on \(L^2_\rad\).
\end{proof}

\begin{proof}[Proof of Proposition \ref{prop:structure}]
	This is Proposition \ref{prop:comparison} together with Proposition
	\ref{prop:anchor}(a).
\end{proof}

\section{Monotonicity in the regime \texorpdfstring{\(\omega\ge\mu^2\)}{omega>=mu2}}\label{sec:monotonicity}

\begin{lemma}[Ground-state factorization]\label{lem:factorization}
	Let \(Z\in C^\infty(\mathbb R^3)\) be positive, let \(m\in C^\infty(\mathbb R^3)\),
	and let \(M=-\Delta+m\). For every \(\eta\in C^\infty(\mathbb R^3)\),
	\[
	M(Z\eta)
	=
	Z\Big(
	-Z^{-2}\operatorname{div}\big(Z^2\nabla\eta\big)
	+
	k\eta
	\Big),
	\qquad
	k
	:=
	\frac{MZ}{Z}.
	\]
	If \(Z\) and \(\eta\) are radial, then
	\[
	-Z^{-2}\operatorname{div}\big(Z^2\nabla\eta\big)
	=
	-\eta''-\Big(\frac2r+\frac{2Z'}{Z}\Big)\eta'
	=
	-\frac{\big(r^2Z^2\eta'\big)'}{r^2Z^2}.
	\]
\end{lemma}

\begin{proof}
	We have \(-\Delta(Z\eta)=-Z\Delta\eta-2\nabla Z\cdot\nabla\eta-\eta\Delta Z\), and
	\[
	\operatorname{div}\big(Z^2\nabla\eta\big)
	=
	Z^2\Delta\eta+2Z\nabla Z\cdot\nabla\eta .
	\]
	Hence \(-Z\Delta\eta-2\nabla Z\cdot\nabla\eta=-Z^{-1}\operatorname{div}(Z^2\nabla\eta)\),
	and \(M(Z\eta)=-Z^{-1}\operatorname{div}(Z^2\nabla\eta)+\eta MZ\). The radial
	formula is a direct computation.
\end{proof}

\begin{lemma}[A maximum principle in the \(\ell=1\) sector]\label{lem:MP}
	Let \(Z,k,f\in C^\infty(\mathbb R^3)\) be radial, with \(Z>0\), \(Z'<0\) on
	\((0,\infty)\) and \(Z''(0)<0\). Let \(\eta\in C^\infty(\mathbb R^3)\) be radial
	with
	\begin{equation}\label{eq:Neta}
		\mathcal N\eta
		:=
		-Z^{-2}\operatorname{div}\big(Z^2\nabla\eta\big)+k\eta
		=
		f .
	\end{equation}
	Put \(\zeta:=1/Z\), \(g:=\mathcal N\zeta\), \(p:=\eta'\), \(z:=\zeta'\), and
	\[
	\mathcal Lp
	:=
	-p''
	-
	\Big(\frac2r+\frac{2Z'}{Z}\Big)p'
	+
	\Big(\frac2{r^2}-2\Big(\frac{Z'}{Z}\Big)'+k\Big)p .
	\]
	Then \(\mathcal Lp=f'-k'\eta\) and \(\mathcal Lz=g'-k'\zeta\). Assume that
	\begin{enumerate}[(i)]
	\item \(f'-k'\eta\ge0\) on \((0,\infty)\);
	\item \(g'-k'\zeta>0\) on \((0,\infty)\), and
	\(\lim_{r\to0}r^{-1}(g'-k'\zeta)>0\);
	\item \(p>0\) on \([r_2,\infty)\) for some \(r_2>0\).
	\end{enumerate}
	Then \(p>0\) on \((0,\infty)\).
\end{lemma}

\begin{proof}
	By Lemma \ref{lem:factorization}, \eqref{eq:Neta} reads
	\(-\eta''-(\frac2r+\frac{2Z'}{Z})\eta'+k\eta=f\). Differentiating, we obtain
	\[
	-\eta'''
	-
	\Big(\frac2r+\frac{2Z'}{Z}\Big)\eta''
	+
	\Big(\frac2{r^2}-2\Big(\frac{Z'}{Z}\Big)'\Big)\eta'
	+
	k\eta'
	+
	k'\eta
	=
	f',
	\]
	that is, \(\mathcal Lp=f'-k'\eta\). The same computation with \(\eta\) replaced
	by \(\zeta\) gives \(\mathcal Lz=g'-k'\zeta\).

	Since \(\eta\) and \(\zeta\) are smooth and radial, there are smooth functions
	\(\tilde\eta,\tilde\zeta\) on \([0,\infty)\) with \(\eta(x)=\tilde\eta(|x|^2)\)
	and \(\zeta(x)=\tilde\zeta(|x|^2)\) \cite{Wh-1943}. Hence
	\[
	\hat p(r)
	:=
	\frac{p(r)}{r}
	=
	2\tilde\eta'(r^2),
	\qquad
	\hat z(r)
	:=
	\frac{z(r)}{r}
	=
	2\tilde\zeta'(r^2)
	\]
	define smooth radial functions on \(\mathbb R^5\). Moreover
	\(\hat z(0)=\zeta''(0)=-Z''(0)/Z(0)^2>0\) and \(z=-Z'/Z^2>0\) on \((0,\infty)\),
	so \(\hat z>0\) on \(\mathbb R^5\). With \(p=r\hat p\), we have \(p'=\hat p+r\hat p'\)
	and \(p''=2\hat p'+r\hat p''\), and therefore
	\[
	-p''-\frac2rp'+\frac2{r^2}p
	=
	-r\Big(\hat p''+\frac4r\hat p'\Big)
	=
	r\big(-\Delta_{\mathbb R^5}\hat p\big),
	\qquad
	-\frac{2Z'}{Z}p'
	=
	r\Big(-\frac{2Z'}{Z}\hat p'-\frac{2Z'}{rZ}\hat p\Big).
	\]
	Consequently \(\mathcal Lp=r\hat{\mathcal L}\hat p\), where
	\[
	\hat{\mathcal L}
	:=
	-\Delta_{\mathbb R^5}
	-
	\frac{2Z'}{Z}\partial_r
	+
	k
	-
	\frac{2Z'}{rZ}
	-
	2\Big(\frac{Z'}{Z}\Big)' .
	\]
	Since \(Z'/(rZ)=2\tilde Z'(r^2)/\tilde Z(r^2)\) is smooth, \(\hat{\mathcal L}\) has
	smooth coefficients on \(\mathbb R^5\), and the drift
	\(\frac{2Z'}{Z}\partial_r=\frac{2Z'}{rZ}\,x\cdot\nabla\) is smooth. By (ii),
	\(\hat{\mathcal L}\hat z=r^{-1}(g'-k'\zeta)>0\) on \(\mathbb R^5\), including the
	origin. By (i), \(\hat{\mathcal L}\hat p\ge0\) on \(\mathbb R^5\setminus\{0\}\),
	and hence on \(\mathbb R^5\) by continuity.

	Let \(h:=\hat p/\hat z=p/z\in C^\infty(\mathbb R^5)\). By (iii), \(h>0\) for
	\(|x|\ge r_2\). Expanding \(\hat{\mathcal L}(\hat zh)\), we obtain
	\begin{equation}\label{eq:hop}
		-\hat{\mathcal L}\hat p
		=
		\hat z\,\Delta_{\mathbb R^5}h
		+
		\Big(2\nabla\hat z+\frac{2Z'}{rZ}\,\hat z\,x\Big)\cdot\nabla h
		-
		\big(\hat{\mathcal L}\hat z\big)h
		\le
		0 .
	\end{equation}
	If \(\min h<0\), the minimum is attained at some \(x_1\in\overline{B_{r_2}}\),
	where \(\nabla h(x_1)=0\) and \(\Delta_{\mathbb R^5}h(x_1)\ge0\). Then the left
	side of \eqref{eq:hop} at \(x_1\) is at least
	\(-(\hat{\mathcal L}\hat z)(x_1)h(x_1)>0\), a contradiction. Hence \(h\ge0\). In
	\eqref{eq:hop} the zeroth-order coefficient \(-\hat{\mathcal L}\hat z\) is
	negative. If \(h\) vanished at some point, it would attain the minimum \(0\) at an
	interior point, and the strong maximum principle \cite[Theorem 3.5]{GT-2001}
	would give \(h\equiv0\), contradicting (iii). Hence \(h>0\) on \(\mathbb R^5\),
	that is, \(p>0\) on \((0,\infty)\).
\end{proof}

\begin{proposition}[Monotonicity of \(V/Q\) and \(c^2Q^2/V\)]\label{prop:UV}
	Let \(\delta=\omega-\mu^2\ge0\), and let \(Q>0\) be a radial solution of
	\eqref{eq:EL}. Then \(U:=V/Q\) is nondecreasing on \((0,\infty)\), strictly
	increasing if \(\delta>0\), and \(\theta=c^2Q^2/V\) is strictly decreasing on
	\((0,\infty)\).
\end{proposition}

\begin{proof}
	If \(\delta=0\), then \(U\equiv c\) and \(\theta=cQ\) by Proposition
	\ref{prop:anchor}, and the claim follows from Proposition \ref{prop:radial}.

	Let \(\delta>0\), let \(y=(B+cQ)^{-1}Q>0\) and \(\eta=y/Q\). By Proposition
	\ref{prop:comparison},
	\[
	U
	=
	c+c\delta\,\eta .
	\]
	By Lemma \ref{lem:factorization} with \(Z=Q\) and \(M=B+cQ\), the equation
	\((B+cQ)(Q\eta)=Q\) becomes \eqref{eq:Neta} with
	\[
	Z=Q,
	\qquad
	k
	=
	\frac{(B+cQ)Q}{Q}
	=
	V-\omega+\mu^2+cQ
	=
	V+cQ-\delta,
	\qquad
	f=1 .
	\]
	We verify the assumptions of Lemma \ref{lem:MP}. By Proposition \ref{prop:radial},
	\(Q'<0\) on \((0,\infty)\) and \(Q''(0)<0\).

	(i) Since \(k'=V'+cQ'<0\) and \(\eta>0\), we have \(f'-k'\eta=-k'\eta\ge0\).

	(ii) For \(\zeta=1/Q\), using \(\Delta Q=(\omega-V)Q\),
	\[
	g
	=
	\mathcal N\zeta
	=
	\frac{\Delta Q}{Q^2}+\frac kQ
	=
	\frac{\omega-V+V+cQ-\delta}{Q}
	=
	\frac{\mu^2}{Q}+c,
	\qquad
	g'-k'\zeta
	=
	\mu^2z-\frac{k'}{Q}
	>
	0 .
	\]
	Moreover \(r^{-1}(g'-k'\zeta)\to\mu^2\zeta''(0)-k''(0)/Q(0)\) as \(r\to0\), where
	\(\zeta''(0)=-Q''(0)/Q(0)^2>0\) and \(k''(0)\le0\), since \(k'<0\) on
	\((0,\infty)\) and \(k'(r)=k''(0)r+O(r^3)\).

	(iii) By Lemma \ref{lem:factorization},
	\[
	\big(r^2Q^2\eta'\big)'
	=
	r^2Q^2(k\eta-1).
	\]
	Since \(k(r)\to-\delta<0\) and \(\eta>0\), the right-hand side is negative on
	\([r_2,\infty)\) for some \(r_2>0\). Moreover
	\[
	r^2Q^2\eta'
	=
	r^2\big(Qy'-yQ'\big)
	\to
	0
	\qquad(r\to\infty),
	\]
	because \(Q\) and \(Q'\) decay exponentially (Lemma \ref{lem:basic}(c)) while
	\(y,y'\) are bounded (\(y\in H^k\) for every \(k\), as in Lemma
	\ref{lem:basic}(b)). Since \(r^2Q^2\eta'\) is strictly decreasing on
	\([r_2,\infty)\) and tends to \(0\), it is positive there, so \(\eta'>0\) on
	\([r_2,\infty)\).

	Lemma \ref{lem:MP} gives \(\eta'>0\) on \((0,\infty)\). Hence \(U'=c\delta\eta'>0\),
	and \(\theta=c^2Q/U\) is strictly decreasing, since \(Q\) is strictly decreasing
	and \(U\) is increasing.
\end{proof}

\begin{proposition}[Monotonicity of \(\psi\) and \(\beta\)]\label{prop:psi}
	Let \(\delta\ge0\), and let \(Q>0\) be a radial solution of \eqref{eq:EL}. Then
	\(\psi=B^{-1}V/V\) is strictly increasing on \((0,\infty)\). Consequently,
	\(\beta\) is strictly increasing, \(g_2/V=1-2\mu^2\psi\) is strictly decreasing,
	and \(g_2(r)<0\) for all large \(r\).
\end{proposition}

\begin{proof}
	By Lemma \ref{lem:factorization} with \(Z=V\) and \(M=B\), the equation
	\(B(V\psi)=V\) becomes \eqref{eq:Neta} with
	\[
	Z=V,
	\qquad
	k
	=
	\frac{BV}{V}
	=
	\frac{c^2\rho}{V}
	=
	\theta,
	\qquad
	f=1 .
	\]
	By Proposition \ref{prop:radial}, \(V'<0\) on \((0,\infty)\). We verify the
	remaining assumptions of Lemma \ref{lem:MP}.

	\(V''(0)<0\): If \(\theta(0)\le\mu^2\), then \(\theta<\mu^2\) on \((0,\infty)\) by
	Proposition \ref{prop:UV}, so \(-\Delta V=(\theta-\mu^2)V<0\) there, and
	\[
	r^2V'(r)
	=
	\int_0^rs^2\big(\mu^2-\theta(s)\big)V(s)\,ds
	>
	0,
	\]
	a contradiction. Hence \(\theta(0)>\mu^2\) and \(3V''(0)=(\mu^2-\theta(0))V(0)<0\).

	(i) \(f'-k'\eta=-\theta'\psi\ge0\), since \(\theta\) is decreasing and \(\psi>0\).

	(ii) For \(\zeta=1/V\), using \(\Delta V=\mu^2V-c^2\rho\),
	\[
	g
	=
	\frac{\Delta V}{V^2}+\frac{\theta}{V}
	=
	\frac{\mu^2V-c^2\rho+c^2\rho}{V^2}
	=
	\frac{\mu^2}{V},
	\qquad
	g'-k'\zeta
	=
	\mu^2z-\frac{\theta'}{V}
	>
	0,
	\]
	and \(r^{-1}(g'-k'\zeta)\to\mu^2\zeta''(0)-\theta''(0)/V(0)>0\), since
	\(\zeta''(0)=-V''(0)/V(0)^2>0\) and \(\theta''(0)\le0\).

	(iii) By Lemma \ref{lem:factorization},
	\[
	\big(r^2V^2\psi'\big)'
	=
	r^2V^2(\theta\psi-1).
	\]
	Since \(\mu\le\sqrt\omega<2\sqrt\omega\), Lemma \ref{lem:basic}(c),(d) apply. Fix
	\(a\in(\mu/2,\sqrt\omega)\). Then \(\varphi=E/(2\mu)\le Ce^{-\mu r}\),
	\(V\ge C^{-1}r^{-1}e^{-\mu r}\) and \(\rho\le Ce^{-2ar}\) for \(r\ge1\), so
	\[
	\theta\psi
	=
	\frac{c^2\rho\,\varphi}{V^2}
	\le
	Cr^2e^{-(2a-\mu)r}
	\to
	0 .
	\]
	Thus \(\theta\psi-1<0\) on \([r_2,\infty)\) for some \(r_2\). Moreover
	\(r^2V^2\psi'=r^2(V\varphi'-\varphi V')\to0\) by Lemma \ref{lem:basic}(d). As in
	the proof of Proposition \ref{prop:UV}, \(\psi'>0\) on \([r_2,\infty)\).

	Lemma \ref{lem:MP} gives \(\psi'>0\) on \((0,\infty)\). The statements on
	\(\beta\) and \(g_2/V\) follow from \eqref{eq:beta} and \(V'<0\).

	Finally, let \(d=2/\mu\) and \(a\in(\mu/2,\sqrt\omega)\). Splitting the integral
	defining \(V\) at \(|x-y|=d\), we obtain
	\[
	V(x)
	\le
	\frac1d\int_{|x-y|\ge d}e^{-\mu|x-y|}\rho(y)\,dy
	+
	\int_{|x-y|<d}\frac{\rho(y)}{|x-y|}\,dy
	\le
	\frac\mu2E(x)
	+
	2\pi d^2\,C_a^2e^{-2a(|x|-d)} .
	\]
	By Lemma \ref{lem:basic}(d), \(\mu E(x)\ge C^{-1}\mu e^{-\mu|x|}\). Since
	\(2a>\mu\), we get \(g_2=V-\mu E\le-\frac\mu2E+Ce^{-2a|x|}<0\) for \(|x|\) large.
\end{proof}

\section{A rearrangement inequality for the exchange term}\label{sec:rearrangement}

Throughout this section \(Q>0\) is a radial solution of \eqref{eq:EL} with
\(\mu<2\sqrt\omega\); by Proposition \ref{prop:radial}, \(Q\) and \(V\) are
strictly decreasing in \(r\). We write
\[
\kk(f,g)
:=
\iint_{\mathbb R^3\times\mathbb R^3}
f(x)\rho(x)Y_\mu(x-y)\rho(y)g(y)\,dx\,dy,
\qquad
\kk[f]:=\kk(f,f),
\]
and, for \(0<s,t\le\infty\),
\[
\chi_s:=1_{B_s},
\qquad
m_s:=\int_{B_s}\rho\,dx,
\qquad
\mathcal G(s,t):=\kk(\chi_s,\chi_t),
\qquad
\mathcal G_\infty:=\mathcal G(\infty,\infty)=D .
\]
Note that \(\mathcal G(s,\infty)=\int_{B_s}V\rho\,dx\) and \(m_\infty=N\).

\subsection{Total positivity}

\begin{lemma}[The radial Yukawa kernel]\label{lem:radial-kernel}
	For radial \(f,g\) with \(\iint|f|\rho Y_\mu\rho|g|<\infty\),
	\begin{equation}\label{eq:radial-kernel}
		\kk(f,g)
		=
		\int_0^\infty\!\!\int_0^\infty
		f(r)\,k(r,r')\,g(r')\,d\nu(r)\,d\nu(r'),
		\qquad
		d\nu(r)
		=
		4\pi r^2\rho(r)\,dr,
	\end{equation}
	where
	\[
	k(r,r')
	=
	\frac{\sinh\big(\mu\min\{r,r'\}\big)\,e^{-\mu\max\{r,r'\}}}{\mu\,r\,r'}
	=
	H(r)H(r')\,\Phi\big(\min\{r,r'\}\big),
	\]
	with
	\[
	H(r)=\frac{e^{-\mu r}}{r},
	\qquad
	\Phi(a)=\frac{e^{2\mu a}-1}{2\mu}.
	\]
\end{lemma}

\begin{proof}
	Let \(r,r'>0\) and \(\sigma_0\in S^2\). With \(t=\sigma_0\cdot\sigma\) and
	\(d=(r^2+r'^2-2rr't)^{1/2}\), we have \(d\,dd=-rr'\,dt\), and hence
	\[
	\int_{S^2}Y_\mu(r\sigma_0-r'\sigma)\,d\sigma
	=
	2\pi\int_{-1}^1\frac{e^{-\mu d}}{d}\,dt
	=
	\frac{2\pi}{rr'}\int_{|r-r'|}^{r+r'}e^{-\mu d}\,dd
	=
	\frac{2\pi}{\mu rr'}\Big(e^{-\mu|r-r'|}-e^{-\mu(r+r')}\Big)
	=
	4\pi k(r,r').
	\]
	Integrating in polar coordinates gives \eqref{eq:radial-kernel}. The factorization
	follows from
	\(\sinh(\mu a)e^{\mu a}=\frac12(e^{2\mu a}-1)\) and \(\frac{1}{rr'}=\frac1{\max\{r,r'\}\min\{r,r'\}}\).
\end{proof}

We say that a kernel \(K:I\times J\to[0,\infty)\), \(I,J\subset[0,\infty]\), is
\(\mathrm{TP}_2\) if
\[
K(x_1,y_1)K(x_2,y_2)
\ge
K(x_1,y_2)K(x_2,y_1)
\qquad
\text{for all }x_1<x_2,\ y_1<y_2 .
\]

\begin{lemma}[Composition of \(\mathrm{TP}_2\) kernels]\label{lem:composition}
	Let \(\sigma\) be a Borel measure on \(J\subset[0,\infty)\), and let
	\(K:I\times J\to[0,\infty)\) and \(L:J\times I'\to[0,\infty)\) be measurable
	\(\mathrm{TP}_2\) kernels such that
	\(M(x,z):=\int_JK(x,y)L(y,z)\,d\sigma(y)<\infty\). Then \(M\) is
	\(\mathrm{TP}_2\).
\end{lemma}

\begin{proof}
	Let \(x_1<x_2\) and \(z_1<z_2\). By Fubini's theorem,
	\[
	M(x_1,z_1)M(x_2,z_2)-M(x_1,z_2)M(x_2,z_1)
	=
	\iint_{J\times J}K(x_1,y_1)K(x_2,y_2)\,\Delta_L(y_1,y_2)\,d\sigma(y_1)\,d\sigma(y_2),
	\]
	where \(\Delta_L(y_1,y_2)=L(y_1,z_1)L(y_2,z_2)-L(y_1,z_2)L(y_2,z_1)\). Since
	\(\Delta_L(y_2,y_1)=-\Delta_L(y_1,y_2)\), symmetrization gives
	\[
	M(x_1,z_1)M(x_2,z_2)-M(x_1,z_2)M(x_2,z_1)
	=
	\iint_{y_1<y_2}\Delta_K(y_1,y_2)\,\Delta_L(y_1,y_2)\,d\sigma(y_1)\,d\sigma(y_2),
	\]
	with \(\Delta_K(y_1,y_2)=K(x_1,y_1)K(x_2,y_2)-K(x_1,y_2)K(x_2,y_1)\); the diagonal
	\(\{y_1=y_2\}\) contributes nothing, since \(\Delta_L\) vanishes there. For
	\(y_1<y_2\) both factors are nonnegative.
\end{proof}

\begin{lemma}[Total positivity of the exchange matrix]\label{lem:TP}
	The following assertions hold.
	\begin{enumerate}[(a)]
	\item \(\mathcal G\) is \(\mathrm{TP}_2\) on \((0,\infty]\times(0,\infty]\). In
	particular,
	\begin{equation}\label{eq:Gamma}
		\Gamma(s,t)
		:=
		\mathcal G(s,t)
		-
		\frac{\mathcal G(s,\infty)\,\mathcal G(t,\infty)}{\mathcal G_\infty}
		\ge
		0 .
	\end{equation}
	\item For every \(s>0\),
	\[
	\ep_s
	:=
	\frac{m_s}{N}-\frac{\mathcal G(s,\infty)}{\mathcal G_\infty}
	\le
	0 .
	\]
	\item For all \(s,t>0\),
	\begin{equation}\label{eq:Gamma-hat}
		\hat\Gamma(s,t)
		:=
		\kk\Big(\chi_s-\frac{m_s}{N},\,\chi_t-\frac{m_t}{N}\Big)
		=
		\Gamma(s,t)+\mathcal G_\infty\,\ep_s\,\ep_t
		\ge
		0 .
	\end{equation}
	\end{enumerate}
\end{lemma}

\begin{proof}
	(a) The kernel \((s,r)\mapsto1_{\{r<s\}}\) is \(\mathrm{TP}_2\): if \(s_1<s_2\),
	\(r_1<r_2\) and \(1_{\{r_2<s_1\}}1_{\{r_1<s_2\}}=1\), then
	\(r_1<r_2<s_1<s_2\), and hence \(1_{\{r_1<s_1\}}1_{\{r_2<s_2\}}=1\). The same holds
	for \((r',t)\mapsto1_{\{r'<t\}}\). The kernel \(k\) is \(\mathrm{TP}_2\). Indeed,
	since the factor \(H(r)H(r')\) cancels in the defining inequality, it suffices to
	consider \(\Phi(\min\{r,r'\})\) with \(\Phi\) increasing. For \(r_1<r_2\) and
	\(r_1'<r_2'\), the smallest of the four numbers \(\min\{r_i,r_j'\}\) is
	\(\min\{r_1,r_1'\}\), the largest is \(\min\{r_2,r_2'\}\), and one of
	\(\min\{r_1,r_2'\}\) and \(\min\{r_2,r_1'\}\) equals \(\min\{r_1,r_1'\}\). Hence
	\[
	\Phi(\min\{r_1,r_1'\})\,\Phi(\min\{r_2,r_2'\})
	\ge
	\Phi(\min\{r_1,r_2'\})\,\Phi(\min\{r_2,r_1'\}).
	\]
	By Lemma \ref{lem:radial-kernel},
	\[
	\mathcal G(s,t)
	=
	\int_0^\infty\!\!\int_0^\infty
	1_{\{r<s\}}\,k(r,r')\,1_{\{r'<t\}}\,d\nu(r)\,d\nu(r'),
	\]
	and two applications of Lemma \ref{lem:composition} show that \(\mathcal G\) is
	\(\mathrm{TP}_2\). Taking \(s_2=t_2=\infty\) gives \eqref{eq:Gamma}.

	(b) Since \(N=m_s+\int_{B_s^c}\rho\) and
	\(\mathcal G_\infty=\mathcal G(s,\infty)+\int_{B_s^c}V\rho\), the claim
	\(\ep_s\le0\) is equivalent to
	\[
	\int_{B_s}\rho\,dx\int_{B_s^c}V\rho\,dx
	\le
	\int_{B_s}V\rho\,dx\int_{B_s^c}\rho\,dx .
	\]
	This holds since \(V\le V(s)\) on \(B_s^c\) and \(V\ge V(s)\) on \(B_s\), so that
	both sides are compared with \(V(s)\,m_s\int_{B_s^c}\rho\).

	(c) Write \(m_s/N=g_s+\ep_s\) with \(g_s=\mathcal G(s,\infty)/\mathcal G_\infty\).
	Since \(\kk(\chi_s,1)=\mathcal G(s,\infty)\) and \(\kk(1,1)=\mathcal G_\infty\),
	\[
	\begin{aligned}
	\hat\Gamma(s,t)
	&=
	\mathcal G(s,t)
	-
	\frac{m_t}{N}\mathcal G(s,\infty)
	-
	\frac{m_s}{N}\mathcal G(t,\infty)
	+
	\frac{m_sm_t}{N^2}\mathcal G_\infty\\
	&=
	\mathcal G(s,t)
	-
	(g_t+\ep_t)g_s\mathcal G_\infty
	-
	(g_s+\ep_s)g_t\mathcal G_\infty
	+
	(g_s+\ep_s)(g_t+\ep_t)\mathcal G_\infty\\
	&=
	\mathcal G(s,t)-g_sg_t\mathcal G_\infty+\ep_s\ep_t\mathcal G_\infty
	=
	\Gamma(s,t)+\mathcal G_\infty\ep_s\ep_t .
	\end{aligned}
	\]
	By (a) and (b), both terms are nonnegative.
\end{proof}

\subsection{The ground-state representation of \texorpdfstring{\(L_+\)}{L+}}

We denote by \(\mathcal W\) the class of radial, locally Lipschitz functions
\(w\) on \(\mathbb R^3\) such that, for some \(C,K\ge0\),
\[
|w(x)|+|w'(|x|)|
\le
C(1+|x|)^K
\qquad\text{for a.e. }x\in\mathbb R^3 .
\]

\begin{lemma}[Admissible quotients]\label{lem:admissible}
	Let \(v\in H^2_\rad(\mathbb R^3)\) satisfy \(L_+v=aQ\) for some
	\(a\in\mathbb R\). Then \(w:=v/Q\in\mathcal W\) with \(K=1\).
\end{lemma}

\begin{proof}
	We write \(L_-v=F\), with \(F:=aQ+2\mathcal Kv=aQ+2Q\,(Y_\mu*(Qv))\). Since
	\(Y_\mu*(Qv)\) is bounded, \(|F|\le C_1Q\). By Lemma \ref{lem:basic}(a) and Lemma
	\ref{lem:asymptotics}, there exists \(r_1\ge4/\sqrt\omega\) such that
	\(V\le\omega/2\) and \(-Q'/Q\ge\frac34\sqrt\omega\) on \([r_1,\infty)\). Since
	\(\Delta(1+|x|)=2/|x|\),
	\[
	L_-\big((1+r)Q\big)
	=
	-2Q'-\frac2rQ
	=
	2Q\Big(\frac{|Q'|}{Q}-\frac1r\Big)
	\ge
	\sqrt\omega\,Q
	\qquad\text{on }\{r\ge r_1\}.
	\]
	Let \(M\ge C_1/\sqrt\omega\) be so large that \(M(1+r_1)Q(r_1)\ge|v(r_1)|\). Then
	\(\phi_\pm:=M(1+r)Q\pm v\) satisfy \(L_-\phi_\pm\ge0\) on
	\(\Omega=\{|x|>r_1\}\), \(\phi_\pm\ge0\) on \(\partial\Omega\), and
	\(\phi_\pm\to0\) at infinity. Since \(\omega-V>0\) on \(\Omega\), the argument in
	the proof of Lemma \ref{lem:basic}(c) gives \(\phi_\pm\ge0\), that is,
	\(|v|\le M(1+r)Q\) on \(\Omega\), and hence on \(\mathbb R^3\) after enlarging
	\(M\).

	For \(|x|\ge2\), the interior estimate \cite[Theorem 8.32]{GT-2001} for
	\((-\Delta+\omega)v=Vv+F\) on \(B_1(x)\), together with Lemma
	\ref{lem:asymptotics}, gives
	\[
	|\nabla v(x)|
	\le
	C\sup_{B_1(x)}\big(|v|+|F|\big)
	\le
	C\sup_{y\in B_1(x)}(1+|y|)Q(y)
	\le
	C'(1+|x|)Q(x).
	\]
	Since \(|Q'|\le CQ\) on \([1,\infty)\), we obtain
	\(|w'|\le|v'|/Q+|v||Q'|/Q^2\le C(1+r)\) on \([2,\infty)\). On \([0,2]\), \(w\)
	is smooth, because \(Q>0\).
\end{proof}

\begin{lemma}[Ground-state representation]\label{lem:gsr}
	For every \(w\in\mathcal W\), we have \(Qw\in H^1(\mathbb R^3)\),
	\begin{equation}\label{eq:gsr-minus}
		\langle L_-(Qw),Qw\rangle
		=
		\int_{\mathbb R^3}\rho\,|\nabla w|^2\,dx,
	\end{equation}
	and
	\begin{equation}\label{eq:gsr}
		\langle L_+(Qw),Qw\rangle
		=
		\int_{\mathbb R^3}\rho\,|\nabla w|^2\,dx
		-
		2\kk[w],
	\end{equation}
	where \(\langle L_\pm u,u\rangle\) denotes the quadratic form.
\end{lemma}

\begin{proof}
	By Lemma \ref{lem:basic}(c), \(Qw\in L^2\) and
	\(\nabla(Qw)=w\nabla Q+Q\nabla w\in L^2\). Let first \(w\) be Lipschitz with
	compact support. Since \(-\Delta Q=(V-\omega)Q\),
	\[
	\int(V-\omega)Q^2w^2
	=
	\int\nabla Q\cdot\nabla(Qw^2)
	=
	\int|\nabla Q|^2w^2+2\int Qw\nabla Q\cdot\nabla w,
	\]
	and therefore
	\[
	\int\big(|\nabla(Qw)|^2+(\omega-V)Q^2w^2\big)
	=
	\int Q^2|\nabla w|^2 .
	\]
	For general \(w\in\mathcal W\), let \(\chi\in C_c^\infty(B_2)\) with \(\chi=1\) on
	\(B_1\), and apply the identity to \(w\chi(\cdot/n)\). By the exponential decay of
	\(Q\) and \(\nabla Q\) and dominated convergence, we can let \(n\to\infty\), which
	gives \eqref{eq:gsr-minus}. Finally,
	\[
	\langle\mathcal K(Qw),Qw\rangle
	=
	\big\langle Y_\mu*(\rho w),\rho w\big\rangle
	=
	\kk[w],
	\]
	and \eqref{eq:gsr} follows from \(L_+=L_--2\mathcal K\).
\end{proof}

\subsection{The layer-cake representation and the rearrangement}

\begin{lemma}[Layer-cake representation]\label{lem:repr}
	Let \(w\in\mathcal W\) with \(\int w\rho=0\). Then
	\begin{equation}\label{eq:repr-a}
		w
		=
		-\int_0^\infty w'(s)\Big(\chi_s-\frac{m_s}{N}\Big)\,ds,
		\qquad
		\kk[w]
		=
		\int_0^\infty\!\!\int_0^\infty w'(s)\,w'(t)\,\hat\Gamma(s,t)\,ds\,dt .
	\end{equation}
	All integrals converge absolutely.
\end{lemma}

\begin{proof}
	For a.e. \(x\),
	\(w(x)=w(0)+\int_0^{|x|}w'(s)\,ds=w(0)+\int_0^\infty w'(s)\big(1-\chi_s(x)\big)\,ds\).
	Hence
	\[
	w
	=
	w(0)
	+
	\int_0^\infty w'(s)\Big(1-\frac{m_s}{N}\Big)\,ds
	-
	\int_0^\infty w'(s)\Big(\chi_s-\frac{m_s}{N}\Big)\,ds .
	\]
	Here \(1-m_s/N=N^{-1}\int_{B_s^c}\rho\) decays exponentially, so the first
	integral converges. Moreover
	\[
	\int_0^\infty\!\!\int_{\mathbb R^3}|w'(s)|\,\Big|\chi_s(x)-\frac{m_s}{N}\Big|\,\rho(x)\,dx\,ds
	=
	\int_0^\infty|w'(s)|\,\frac{2m_s(N-m_s)}{N}\,ds
	<
	\infty,
	\]
	and \(\int\rho\,(\chi_s-m_s/N)=0\) for every \(s\). By Fubini's theorem, the last
	term in the formula for \(w\) has zero \(\rho\)-integral. Since \(\int w\rho=0\),
	the constant \(w(0)+\int_0^\infty w'(s)(1-m_s/N)\,ds\) vanishes, and the first
	identity in \eqref{eq:repr-a} follows. For the second identity, note that
	\[
	\int_0^\infty|w'(s)|\,\Big|\chi_s(x)-\frac{m_s}{N}\Big|\,ds
	\le
	\int_0^{|x|}|w'|\,ds+\int_0^\infty|w'(s)|\Big(1-\frac{m_s}{N}\Big)ds
	\le
	C(1+|x|)^{K+1}.
	\]
	Since \((1+|x|)^{K+1}(1+|y|)^{K+1}\rho(x)Y_\mu(x-y)\rho(y)\) is integrable, Fubini's
	theorem gives
	\(\kk[w]=\iint w'(s)w'(t)\,\kk(\chi_s-\frac{m_s}N,\chi_t-\frac{m_t}N)\,ds\,dt\),
	which is \eqref{eq:repr-a} by \eqref{eq:Gamma-hat}.
\end{proof}

\begin{proposition}[Monotone rearrangement]\label{prop:rearr}
	Let \(w\in\mathcal W\) with \(\int w\rho=0\), and let
	\[
	\hat w
	:=
	\int_0^\infty|w'(s)|\Big(\chi_s-\frac{m_s}{N}\Big)\,ds .
	\]
	Then \(\hat w\in\mathcal W\) is radially nonincreasing, \(\hat w'=-|w'|\) a.e.,
	\(\int\hat w\rho=0\), and
	\[
	\langle L_+(Q\hat w),Q\hat w\rangle
	\le
	\langle L_+(Qw),Qw\rangle .
	\]
\end{proposition}

\begin{proof}
	Since \(\chi_s(x)-\frac{m_s}{N}=\big(1-\frac{m_s}{N}\big)-1_{\{s\le|x|\}}\), we
	have
	\[
	\hat w(x)
	=
	\int_0^\infty|w'(s)|\Big(1-\frac{m_s}{N}\Big)\,ds
	-
	\int_0^{|x|}|w'(s)|\,ds,
	\]
	where the first integral converges. Hence \(\hat w'=-|w'|\) a.e. and
	\(\hat w\in\mathcal W\). As in the proof of Lemma \ref{lem:repr},
	\(\int\hat w\rho=0\). By Lemma \ref{lem:gsr}, the weighted Dirichlet terms of
	\(w\) and \(\hat w\) coincide. By Lemma \ref{lem:repr} applied to \(w\) and
	\(\hat w\), and by \eqref{eq:Gamma-hat},
	\[
	\kk[w]
	=
	\iint w'(s)w'(t)\hat\Gamma(s,t)\,ds\,dt
	\le
	\iint|w'(s)||w'(t)|\hat\Gamma(s,t)\,ds\,dt
	=
	\kk[\hat w].
	\]
	The claim follows from \eqref{eq:gsr}.
\end{proof}

\section{The positive branch}\label{sec:branch}

Let \(\kappa=\mu/\sqrt\omega\). The substitution
\(Q(x)=\omega\,q(\sqrt\omega x)\) maps \eqref{eq:EL} to
\begin{equation}\label{eq:scaled}
	-\Delta q+q
	=
	\big(Y_\kappa*q^2\big)q
	\qquad\text{in }\mathbb R^3,
\end{equation}
and preserves positivity, radial symmetry, Morse indices and kernels of the
linearized operators. Moreover
\begin{equation}\label{eq:scaled-norms}
	\|Q\|_2^2=\sqrt\omega\,\|q\|_2^2,
	\qquad
	\|\nabla Q\|_2^2=\omega^{3/2}\|\nabla q\|_2^2,
	\qquad
	D_\mu(Q)=\omega^{3/2}D_\kappa(q).
\end{equation}

\subsection{The theorem of Chen and Wang}

\begin{theorem}[\cite{CW-2026}]\label{thm:CW}
	Let \(\mu,\omega>0\). Up to translations, \eqref{eq:EL} has exactly one positive
	solution \(Q_\omega\in H^1(\mathbb R^3)\). It is radial, \(L_+\) has exactly one
	negative eigenvalue, and
	\[
	\ker L_+
	=
	\spn\{\partial_1Q_\omega,\partial_2Q_\omega,\partial_3Q_\omega\}.
	\]
\end{theorem}

\begin{proof}
	Let \(q\) be the rescaled function, \(W=Y_\kappa*q^2\), \(v=\sqrt2\,c\,q\) and
	\(w=W\). Since \((-\Delta+\kappa^2)W=c^2q^2=\frac12v^2\), the pair \((v,w)\) is a
	positive finite-energy solution of \eqref{eq:SHG} with \(\alpha=\kappa^2\), and
	conversely every such solution arises in this way. By \cite[Theorem 1.1]{CW-2026}
	with \(N=3\), it is unique up to translations, and the real linearized operator
	\[
	\mathcal L
	=
	\begin{pmatrix}
		-\Delta+1-w&-v\\
		-v&-\Delta+\kappa^2
	\end{pmatrix}
	\]
	has Morse index one and kernel \(\spn\{\partial_j(v,w)\}\). Since
	\(-\Delta+\kappa^2\) is positive, the Schur complement
	\[
	-\Delta+1-w-v(-\Delta+\kappa^2)^{-1}(v\,\cdot)
	=
	-\Delta+1-W-2q\,Y_\kappa*(q\,\cdot)
	\]
	has the same Morse index as \(\mathcal L\), and its kernel is the projection of
	\(\ker\mathcal L\) onto the first component \cite[Proposition 2.2]{CW-2026}. This
	operator is the linearization of \eqref{eq:scaled}, and the scaling
	\(Q(x)=\omega q(\sqrt\omega x)\) conjugates it to \(\omega^{-1}L_+\).
\end{proof}

We always take \(Q_\omega\) radial about the origin. Then \(L_+\), restricted to
\(L^2_\rad\), is invertible and has exactly one negative eigenvalue, since
\(\partial_jQ_\omega\) are not radial.

\subsection{Action ground states}

\begin{lemma}[Action ground states]\label{lem:action-gs}
	Let \(\kappa>0\),
	\[
	S_\kappa(q)
	=
	\frac12\|\nabla q\|_2^2+\frac12\|q\|_2^2-\frac14D_\kappa(q),
	\qquad
	\mathcal N_\kappa
	=
	\big\{q\in H^1(\mathbb R^3)\setminus\{0\}:\|q\|_{H^1}^2=D_\kappa(q)\big\}.
	\]
	Then
	\[
	m_\kappa
	:=
	\inf_{\mathcal N_\kappa}S_\kappa
	=
	\inf_{q\ne0}\frac{\|q\|_{H^1}^4}{4D_\kappa(q)}
	>
	0
	\]
	is attained, and every minimizer is, up to translation and a constant phase, a
	positive radial solution of \eqref{eq:scaled} with radial Morse index one. By
	Theorem \ref{thm:CW}, it is the rescaling \(q_\kappa\) of \(Q_\omega\),
	\(\omega=\mu^2/\kappa^2\). In particular, \(\|q_\kappa\|_{H^1}^2=4m_\kappa\).
\end{lemma}

\begin{proof}
	For \(q\ne0\) set \(t_q=\big(\|q\|_{H^1}^2/D_\kappa(q)\big)^{1/2}\). Then
	\(t_qq\in\mathcal N_\kappa\), and \(S_\kappa=\frac14\|\cdot\|_{H^1}^2\) on
	\(\mathcal N_\kappa\). This gives the formula for \(m_\kappa\). By the
	Hardy--Littlewood--Sobolev and Sobolev inequalities,
	\(D_\kappa(q)\le C\|q\|_{H^1}^4\), so \(m_\kappa\ge(4C)^{-1}>0\). Let \((q_n)\) be a
	minimizing sequence for the quotient. Replacing \(q_n\) by \(|q_n|^*\) does not
	increase the numerator and does not decrease \(D_\kappa\)
	\cite[Theorem 3.7 and Lemma 7.17]{LL-2001}. By homogeneity we may assume
	\(\|q_n\|_{H^1}=1\). By \cite{S-1977}, after passing to a subsequence,
	\(q_n\rightharpoonup q\) in \(H^1\) and \(D_\kappa(q_n)\to D_\kappa(q)\). Then
	\(D_\kappa(q)=(4m_\kappa)^{-1}>0\) and \(\|q\|_{H^1}\le1\), so \(q\) attains the
	infimum, and \(t_qq\) minimizes \(S_\kappa\) on \(\mathcal N_\kappa\).

	Let \(\tilde q\in\mathcal N_\kappa\) be any minimizer, and
	\(\mathcal F(q)=\|q\|_{H^1}^2-D_\kappa(q)\). Since
	\(\langle\mathcal F'(\tilde q),\tilde q\rangle=-2\|\tilde q\|_{H^1}^2\ne0\), the
	Lagrange multiplier rule gives \(S_\kappa'(\tilde q)=\tau\mathcal F'(\tilde q)\),
	and pairing with \(\tilde q\) gives \(\tau=0\). Hence \(\tilde q\) solves
	\eqref{eq:scaled}. As in the proof of Theorem \ref{thm:threshold}(c),
	\(|\tilde q|\) and \(|\tilde q|^*\) are also minimizers, \(|\tilde q|>0\),
	\(\tilde q=e^{i\theta}|\tilde q|\), and \(|\tilde q|=|\tilde q|^*(\cdot-y)\).

	For the Morse index, let \(v\in H^1_\rad\) be real with
	\(\langle\mathcal F'(\tilde q),v\rangle=0\). By the implicit function theorem
	there is a \(C^2\) curve \(\gamma(t)\in\mathcal N_\kappa\) with
	\(\gamma(0)=\tilde q\) and \(\gamma'(0)=v\). Since \(S_\kappa'(\tilde q)=0\),
	\[
	0
	\le
	\frac{d^2}{dt^2}S_\kappa(\gamma(t))\Big|_{t=0}
	=
	\langle S_\kappa''(\tilde q)v,v\rangle
	=
	\langle L_+v,v\rangle .
	\]
	Thus \(L_+\ge0\) on a subspace of codimension one of \(H^1_\rad\), and \(L_+\)
	has at most one negative radial eigenvalue. Since
	\(\langle L_+\tilde q,\tilde q\rangle=-2D_\kappa(\tilde q)<0\), it has exactly
	one. The last assertion follows from Theorem \ref{thm:CW}.
\end{proof}

\subsection{Analyticity and bounds for the mass}

\begin{proposition}[The branch]\label{prop:branch}
	The map \(\omega\mapsto Q_\omega\in H^2_\rad(\mathbb R^3)\) is real analytic on
	\((0,\infty)\), and \(Q_{\mu^2}=P_\mu\). There is a universal constant \(C\) such
	that
	\begin{equation}\label{eq:mass-lower}
		N(\omega)
		=
		\|Q_\omega\|_2^2
		\ge
		C^{-1}\max\Big\{\sqrt\omega,\frac{\mu^2}{\sqrt\omega}\Big\},
		\qquad
		\omega>0 .
	\end{equation}
\end{proposition}

\begin{proof}
	\emph{Analyticity.} We apply the implicit function theorem at fixed \(\mu\). Let
	\[
	\Phi(\omega,Q)
	:=
	-\Delta Q+\omega Q-\big(Y_\mu*Q^2\big)Q,
	\qquad
	\Phi:(0,\infty)\times H^2_\rad(\mathbb R^3)\to L^2_\rad(\mathbb R^3).
	\]
	The map \(\Phi\) is affine in \(\omega\) and a polynomial of degree three in
	\(Q\), and its cubic part is bounded, since
	\[
	\big\|\big(Y_\mu*(fg)\big)h\big\|_2
	\le
	\|Y_\mu\|_1\,\|fg\|_3\,\|h\|_6
	\le
	C\|f\|_{H^2}\|g\|_{H^2}\|h\|_{H^2}.
	\]
	Hence \(\Phi\) is real analytic, and
	\(\partial_Q\Phi(\omega,Q)=L_+:H^2_\rad\to L^2_\rad\). Let \(\omega_0>0\). By
	Theorem \ref{thm:CW} and Lemma \ref{lem:operators}, \(L_+\) at \(Q_{\omega_0}\) is
	self-adjoint on \(L^2_\rad\) with domain \(H^2_\rad\) and \(0\notin\sigma(L_+)\), so
	it is an isomorphism \(H^2_\rad\to L^2_\rad\). The analytic implicit function
	theorem \cite{BT-2003} gives \(\delta>0\), a neighborhood \(\mathcal U\) of
	\(Q_{\omega_0}\) in \(H^2_\rad\), and an analytic map
	\(\tilde Q:(\omega_0-\delta,\omega_0+\delta)\to\mathcal U\) whose graph is
	\(\Phi^{-1}(0)\cap\big((\omega_0-\delta,\omega_0+\delta)\times\mathcal U\big)\).

	We show that \(\tilde Q(\omega)>0\) for \(\omega\) close to \(\omega_0\). Let
	\(L_-(\omega)=-\Delta+\omega-Y_\mu*\tilde Q(\omega)^2\). Then
	\(L_-(\omega)\tilde Q(\omega)=0\), and \(\omega\mapsto Y_\mu*\tilde Q(\omega)^2\in L^\infty\)
	is continuous. By Lemma \ref{lem:operators}, \(0\) is the simple lowest
	eigenvalue of \(L_-(\omega_0)\), and the rest of \(\sigma(L_-(\omega_0))\) lies in
	\([e_1,\infty)\) with \(e_1>0\). For \(\omega\) close to \(\omega_0\),
	\(\sigma(L_-(\omega))\cap(-\infty,e_1/2)\) consists of one simple eigenvalue,
	which must be \(0\). Hence \(\tilde Q(\omega)\) is a ground state of
	\(L_-(\omega)\), so it has a sign, and it is positive because it is close to
	\(Q_{\omega_0}\). By Theorem \ref{thm:CW}, \(\tilde Q(\omega)=Q_\omega\). Thus
	\(\omega\mapsto Q_\omega\) is real analytic near every \(\omega_0>0\). By
	Proposition \ref{prop:anchor}, \(Q_{\mu^2}=P_\mu\).

	\emph{The bound \(N\ge C^{-1}\sqrt\omega\).} Let \(q=q_\kappa\) and
	\(n=\|q\|_2^2\). By Nehari's identity, the Hardy--Littlewood--Sobolev inequality,
	\(Y_\kappa\le Y_0\), and the Gagliardo--Nirenberg inequality,
	\[
	\|\nabla q\|_2^2+n
	=
	D_\kappa(q)
	\le
	C\|q\|_{12/5}^4
	\le
	Cn^{3/2}\|\nabla q\|_2,
	\]
	so \(\|\nabla q\|_2\le Cn^{3/2}\) and \(n\le D_\kappa(q)\le C^2n^3\). Thus
	\(n\ge C^{-1}\), and \(N(\omega)=\sqrt\omega\,n\ge C^{-1}\sqrt\omega\) by
	\eqref{eq:scaled-norms}.

	\emph{The bound \(N\ge C^{-1}\mu^2/\sqrt\omega\) for \(\omega\le\mu^2\).} Then
	\(\kappa\ge1\). By Young's inequality,
	\[
	D_\kappa(q)
	\le
	\|Y_\kappa\|_1\|q^2\|_2^2
	=
	\frac{4\pi}{\kappa^2}\|q\|_4^4 .
	\]
	Hence, by Lemma \ref{lem:action-gs},
	\[
	m_\kappa
	\ge
	\frac{\kappa^2}{16\pi}\,m_3,
	\qquad
	m_3
	:=
	\inf_{q\ne0}\frac{\|q\|_{H^1}^4}{\|q\|_4^4}
	>
	0 .
	\]
	Fix \(0\ne w\in C_c^\infty(\mathbb R^3)\). Since \(\frac{\kappa^2}{4\pi}Y_\kappa\) is
	a nonnegative approximate identity, \(\kappa^2D_\kappa(w)\to4\pi\|w\|_4^4\) as
	\(\kappa\to\infty\). Hence \(\kappa^2D_\kappa(w)\ge c_w>0\) for \(\kappa\ge1\), and
	\(m_\kappa\le C_6\kappa^2\) with \(C_6=\|w\|_{H^1}^4/(4c_w)\). By Lemma
	\ref{lem:action-gs}, \(\|q\|_{H^1}^2=4m_\kappa\). By Nehari's identity and the
	Gagliardo--Nirenberg inequality \(\|q\|_4^4\le C_{GN}\|q\|_2\|\nabla q\|_2^3\),
	\[
	\frac{\kappa^2m_3}{4\pi}
	\le
	\|q\|_{H^1}^2
	=
	D_\kappa(q)
	\le
	\frac{4\pi C_{GN}}{\kappa^2}\,\|q\|_2\,\|q\|_{H^1}^3
	\le
	4\pi C_{GN}(4C_6)^{3/2}\kappa\,\|q\|_2 .
	\]
	Thus \(\|q\|_2\ge\kappa/C_8\) with \(C_8=16\pi^2C_{GN}(4C_6)^{3/2}m_3^{-1}\), and
	\[
	N(\omega)
	=
	\sqrt\omega\,\|q\|_2^2
	\ge
	\frac{\sqrt\omega\,\kappa^2}{C_8^2}
	=
	\frac{\mu^2}{C_8^2\sqrt\omega}.
	\]
	For \(\omega\ge\mu^2\), \(\mu^2/\sqrt\omega\le\sqrt\omega\), and
	\eqref{eq:mass-lower} follows.
\end{proof}

\section{Monotonicity of the mass}\label{sec:mass}

In this section \(0<\mu\le\sqrt\omega\), and \(Q=Q_\omega\) is the solution given
by Theorem \ref{thm:CW}. By the remark following Theorem \ref{thm:CW}, \(L_+\) is
invertible on \(L^2_\rad\) and has exactly one negative radial eigenvalue.

\begin{lemma}[Running averages of \(g_2\)]\label{lem:R3}
	Assume \(\cE_\mu(Q)\le0\). Let
	\[
	\langle g_2\rangle
	:=
	\frac1N\int_{\mathbb R^3}g_2\rho\,dx,
	\qquad
	a(s)
	:=
	\frac1{m_s}\int_{B_s}g_2\rho\,dx .
	\]
	Then \(a(s)>\langle g_2\rangle\) for every \(s\in(0,\infty)\).
\end{lemma}

\begin{proof}
	By \eqref{eq:id3},
	\[
	\langle g_2\rangle
	=
	-\frac{8\cE_\mu(Q)}{N}
	\ge
	0 .
	\]
	By Proposition \ref{prop:psi}, \(g_2/V\) is strictly decreasing and \(g_2<0\) for
	large \(r\). If \(g_2(0)\le0\), then \(g_2<0\) on \((0,\infty)\) and
	\(\langle g_2\rangle<0\), which is impossible. Hence there is \(r_0\in(0,\infty)\)
	such that \(g_2>0\) on \([0,r_0)\) and \(g_2<0\) on \((r_0,\infty)\). For
	\(s\ge r_0\),
	\[
	m_sa(s)
	=
	N\langle g_2\rangle
	-
	\int_{B_s^c}g_2\rho\,dx
	>
	N\langle g_2\rangle
	\ge
	m_s\langle g_2\rangle .
	\]
	On \((0,r_0)\), \(g_2=V\cdot(g_2/V)\) is a product of two positive strictly
	decreasing functions, so \(g_2(s)<a(s)\), and
	\[
	a'(s)
	=
	\frac{4\pi s^2\rho(s)}{m_s}\big(g_2(s)-a(s)\big)
	<
	0 .
	\]
	Hence \(a(s)>a(r_0)>\langle g_2\rangle\) for \(s\in(0,r_0)\).
\end{proof}

\begin{lemma}[Degenerate points]\label{lem:twodir}
	If \(\langle L_+^{-1}Q,Q\rangle=0\), then \(\langle L_+v,v\rangle\ge0\) for every
	real \(v\in H^1_\rad\) with \(\langle v,Q\rangle=0\).
\end{lemma}

\begin{proof}
	This is the argument in \cite[proof of Proposition 3.3]{CGZ-2026}. Let
	\(w=-L_+^{-1}Q\). Then
	\[
	L_+w=-Q,
	\qquad
	\langle w,Q\rangle=0,
	\qquad
	\langle L_+w,w\rangle=0 .
	\]
	Suppose that \(v\perp Q\) and \(\langle L_+v,v\rangle<0\). Set
	\[
	z
	:=
	Q-\frac{\langle L_+Q,v\rangle}{\langle L_+v,v\rangle}\,v,
	\qquad\text{so that}\qquad
	\langle L_+z,v\rangle=0,
	\qquad
	\langle z,Q\rangle=N .
	\]
	For \(\ep>0\),
	\[
	\langle L_+(w+\ep z),v\rangle
	=
	-\langle Q,v\rangle
	=
	0,
	\qquad
	\langle L_+(w+\ep z),w+\ep z\rangle
	=
	-2\ep N+\ep^2\langle L_+z,z\rangle
	<
	0
	\]
	for \(\ep\) small, where all pairings are understood as values of the bilinear
	form of \(L_+\). By Lemma \ref{lem:2d}(a) with \(g=v\), this contradicts the fact
	that \(L_+\) has exactly one negative radial eigenvalue.
\end{proof}

\begin{proposition}[Nondegeneracy of the mass derivative]\label{prop:VKstep}
	If \(\cE_\mu(Q)\le0\), then \(\langle L_+^{-1}Q,Q\rangle\ne0\).
\end{proposition}

\begin{proof}
	Suppose that \(\langle L_+^{-1}Q,Q\rangle=0\). By Lemma \ref{lem:twodir},
	\begin{equation}\label{eq:positivity-Qperp}
		\langle L_+u,u\rangle\ge0
		\qquad
		\text{for every }u\in H^1_\rad\text{ with }\langle u,Q\rangle=0 .
	\end{equation}
	Let \(v_0=L_+^{-1}Q\) and \(w=v_0/Q\). By Lemma \ref{lem:admissible},
	\(w\in\mathcal W\). Moreover
	\[
	\int w\rho\,dx
	=
	\langle v_0,Q\rangle
	=
	0,
	\qquad
	\langle L_+v_0,v_0\rangle
	=
	\langle Q,v_0\rangle
	=
	0 .
	\]
	Let \(\hat w\) be as in Proposition \ref{prop:rearr}. Then \(Q\hat w\perp Q\)
	and \(\langle L_+(Q\hat w),Q\hat w\rangle\le0\). By \eqref{eq:positivity-Qperp},
	\(u_0:=Q\hat w\) minimizes the form on \(X_0:=H^1_\rad\cap Q^\perp\), with minimum
	value \(0\). For \(h\in X_0\) and \(t\in\mathbb R\),
	\(\langle L_+(u_0+th),u_0+th\rangle\ge0\), and hence \(\mathfrak l_+(u_0,h)=0\),
	where \(\mathfrak l_+\) denotes the bilinear form of \(L_+\). For general
	\(h\in H^1_\rad\), \(h-\frac{\langle h,Q\rangle}{N}Q\in X_0\), so
	\(\mathfrak l_+(u_0,h)=\la\langle h,Q\rangle\) with
	\(\la=\mathfrak l_+(u_0,Q)/N\). Thus \(L_+(Q\hat w)=\la Q\) weakly, and
	\(Q\hat w\in H^2\) by elliptic regularity. Since \(L_+\) is invertible on
	\(L^2_\rad\),
	\(Q\hat w=\la v_0\), that is, \(\hat w=\la w\). If \(\la=0\), then
	\(|w'|=-\hat w'=0\) a.e., so \(w\) is constant and \(w=0\), which is absurd since
	\(L_+v_0=Q\). Hence
	\[
	w=\la^{-1}\hat w,
	\qquad
	w'\not\equiv0 .
	\]
	By \eqref{eq:Lplus},
	\[
	N
	=
	\langle L_+v_0,Q\rangle
	=
	\langle v_0,L_+Q\rangle
	=
	-2\int Vw\rho\,dx,
	\qquad
	\frac N2
	=
	\langle Q,\Lambda Q\rangle
	=
	\langle v_0,L_+\Lambda Q\rangle
	=
	-\int(2\omega+\mu E)w\rho\,dx .
	\]
	Together with \(\int w\rho=0\), this gives
	\begin{equation}\label{eq:threeid}
		\int w\rho\,dx=0,
		\qquad
		\int Vw\rho\,dx=-\frac N2,
		\qquad
		\int g_2w\rho\,dx=0 .
	\end{equation}
	By the definition of \(\hat w\) and Fubini's theorem, for \(h\in\{V,g_2\}\),
	\[
	\int h\,\hat w\,\rho\,dx
	=
	\int_0^\infty|w'(s)|\,m_s\big(a_h(s)-\langle h\rangle\big)\,ds,
	\qquad
	a_h(s)
	=
	\frac1{m_s}\int_{B_s}h\rho\,dx,
	\qquad
	\langle h\rangle
	=
	\frac1N\int h\rho\,dx .
	\]
	If \(\la>0\), then \(\int Vw\rho>0\), since \(V\) is strictly decreasing and hence
	\(a_V(s)>\langle V\rangle\) for all \(s\). This contradicts \eqref{eq:threeid}. If
	\(\la<0\), then \(\int g_2w\rho<0\) by Lemma \ref{lem:R3}, which again
	contradicts \eqref{eq:threeid}.
\end{proof}

\begin{theorem}[Monotone mass]\label{thm:mass}
	We have \(N'(\omega)>0\) for every \(\omega\ge\mu^2\), and \(\cE_\mu(Q_\omega)<0\)
	for every \(\omega>\mu^2\).
\end{theorem}

\begin{proof}
	By Proposition \ref{prop:branch} and Lemma \ref{lem:lin},
	\[
	N'(\omega)
	=
	2\langle Q_\omega,\partial_\omega Q_\omega\rangle
	=
	-2\langle L_+^{-1}Q_\omega,Q_\omega\rangle,
	\]
	which is continuous in \(\omega\).

	We first consider \(\omega=\mu^2\). By Theorem \ref{thm:threshold}(a),
	\(Q_{\mu^2}=P_\mu\) minimizes \(e_\mu(N_c)\), and the second-order condition in
	Theorem \ref{thm:threshold}(c) gives \(\langle L_+v,v\rangle\ge0\) for
	\(v\perp P_\mu\). By Lemma \ref{lem:2d}(c),
	\(\langle L_+^{-1}P_\mu,P_\mu\rangle\le0\). Since \(\cE_\mu(P_\mu)=0\),
	Proposition \ref{prop:VKstep} excludes equality, and \(N'(\mu^2)>0\).

	Let
	\[
	\omega^*
	:=
	\sup\big\{\omega_1\ge\mu^2:N'>0\text{ on }[\mu^2,\omega_1]\big\}
	>
	\mu^2,
	\]
	and suppose that \(\omega^*<\infty\). Then \(N'(\omega^*)=0\). By Lemma
	\ref{lem:lin} and Proposition \ref{prop:anchor},
	\[
	\cE_\mu(Q_{\omega^*})
	=
	\cE_\mu(P_\mu)-\int_{\mu^2}^{\omega^*}\frac s2N'(s)\,ds
	<
	0,
	\]
	and Proposition \ref{prop:VKstep} gives \(N'(\omega^*)\ne0\), a contradiction.
	Hence \(N'>0\) on \([\mu^2,\infty)\), and for \(\omega>\mu^2\),
	\[
	\cE_\mu(Q_\omega)
	=
	-\int_{\mu^2}^{\omega}\frac s2N'(s)\,ds
	<
	0 .
	\qedhere
	\]
\end{proof}

\section{Proof of Theorem \ref{thm:main}}\label{sec:proof-main}

\begin{lemma}[Coercivity]\label{lem:coercive}
	Let \(\omega>0\), and let \(Q=Q_\omega\) satisfy: \(L_+\) has exactly one negative
	eigenvalue, \(\ker L_+=\spn\{\partial_jQ\}\), and \(N'(\omega)>0\). Then there is
	\(\gamma>0\) such that \(\langle L_+v,v\rangle\ge\gamma\|v\|_{H^1}^2\) for every
	real \(v\in H^1\) with \(\langle v,Q\rangle=\langle v,\partial_jQ\rangle=0\),
	\(j=1,2,3\).
\end{lemma}

\begin{proof}
	Let \(Z=\spn\{\partial_jQ\}=\ker L_+\), and let \(\mathcal H=Z^\perp\subset L^2\). The
	operator \(L_+\) leaves \(\mathcal H\) invariant, is invertible on \(\mathcal H\),
	and has exactly one negative eigenvalue there. Since \(Q\) is radial,
	\(Q\in\mathcal H\), and by Lemma \ref{lem:lin},
	\[
	\langle L_+^{-1}Q,Q\rangle
	=
	-\frac12N'(\omega)
	<
	0 .
	\]
	Let
	\[
	X
	:=
	\big\{v\in H^1(\mathbb R^3;\mathbb R):\langle v,Q\rangle=\langle v,\partial_jQ\rangle=0,\ j=1,2,3\big\}
	=
	H^1\cap\mathcal H\cap Q^\perp .
	\]
	By Lemma \ref{lem:2d}(b), applied on \(\mathcal H\) with \(f=Q\),
	\(\langle L_+v,v\rangle\ge0\) for \(v\in X\). Suppose that \(v\in X\) and
	\(\langle L_+v,v\rangle=0\). Then \(v\) minimizes the form on \(X\), and, as in the
	proof of Proposition \ref{prop:VKstep}, \(L_+v=aQ+\sum_jb_j\partial_jQ\) for some
	\(a,b_j\in\mathbb R\). Pairing with \(\partial_kQ\in\ker L_+\) and using
	\(\langle Q,\partial_kQ\rangle=0\) and
	\(\langle\partial_jQ,\partial_kQ\rangle=\delta_{jk}\|\partial_1Q\|_2^2\), we obtain
	\(b_k=0\). Hence \(L_+v=aQ\), and \(v\in\mathcal H\) gives \(v=aL_+^{-1}Q\). Then
	\(0=\langle v,Q\rangle=a\langle L_+^{-1}Q,Q\rangle\) gives \(a=0\), and \(v=0\).
	Thus \(\langle L_+v,v\rangle>0\) on \(X\setminus\{0\}\).

	Suppose that there are \(v_j\in X\) with \(\|v_j\|_{H^1}=1\) and
	\(\langle L_+v_j,v_j\rangle\to0\), and let \(v_j\rightharpoonup v\) in \(H^1\). The map
	\(v\mapsto\langle Vv,v\rangle+2\langle\mathcal Kv,v\rangle\) is weakly continuous
	on \(H^1\), since \(V\to0\) at infinity and \(\mathcal K\) is compact. Hence
	\(\langle L_+v,v\rangle\le\liminf_j\langle L_+v_j,v_j\rangle=0\) and \(v\in X\),
	so \(v=0\). But then
	\[
	\langle L_+v_j,v_j\rangle
	=
	\|\nabla v_j\|_2^2+\omega\|v_j\|_2^2+o(1)
	\ge
	\min\{1,\omega\}+o(1),
	\]
	a contradiction.
\end{proof}

By Proposition \ref{prop:branch} and Theorem \ref{thm:mass}, the map
\(N:[\mu^2,\infty)\to[N_c,\infty)\) is real analytic, strictly increasing and
onto. Let \(\omega(\cdot)\) denote its
inverse, which is real analytic.

\emph{Uniqueness.} For \(N=N_c\), the minimizers are \(e^{i\theta}P_\mu(\cdot-y)\)
by Theorem \ref{thm:sharp}(a). Let \(N>N_c\), and let \(u\) be a minimizer. By
Theorem \ref{thm:threshold}(c),(d), \(u=e^{i\theta}Q(\cdot-y)\), where \(Q\) is a
positive radial solution of \eqref{eq:EL} with multiplier
\(\omega_u\ge\mu^2N/N_c>\mu^2\). By Theorem \ref{thm:CW} \cite{CW-2026}, or by
Theorem \ref{thm:freq}, \(Q=Q_{\omega_u}\).
Hence \(N(\omega_u)=N\) with \(\omega_u\ge\mu^2\), and \(\omega_u=\omega(N)\). This
proves uniqueness and \eqref{eq:loc}.

\emph{The function \(e_\mu\).} Since \(e_\mu(N)=\cE_\mu(Q_{\omega(N)})\) for
\(N\ge N_c\), \(e_\mu\) is real analytic on \((N_c,\infty)\), and by Lemma
\ref{lem:lin},
\[
e_\mu'(N)
=
\frac{d\cE_\mu(Q_\omega)/d\omega}{dN/d\omega}\Big|_{\omega=\omega(N)}
=
\frac{-\frac\omega2N'(\omega)}{N'(\omega)}
=
-\frac{\omega(N)}{2}.
\]

\emph{Nondegeneracy.} The kernel of \(L_+\) is given by Theorem \ref{thm:CW}
\cite{CW-2026}, or by Theorem \ref{thm:freq},
and \(\ker L_-=\spn\{Q\}\) by Lemma \ref{lem:operators}.

\emph{Coercivity.} By Theorem \ref{thm:CW}, or Theorem \ref{thm:freq}, and by
Theorem \ref{thm:mass}, Lemma
\ref{lem:coercive} applies to \(Q_N\). This proves Theorem \ref{thm:main}.
\qed

\section{Proof of Theorem \ref{thm:structure}}\label{sec:structure}

\begin{proof}[Proof of Theorem \ref{thm:structure}]
	(a) This is Theorem \ref{thm:CW} together with Proposition \ref{prop:branch}.

	(b) Analyticity of \(N\) follows from (a), and \(N(\mu^2)=\|P_\mu\|_2^2=N_c\). The
	sign of \(N'\) and of \(\cE_\mu(Q_\omega)\) is Theorem \ref{thm:mass}, and the
	lower bound is \eqref{eq:mass-lower}.

	(c) Let \(Q\ne0\) solve \eqref{eq:EL} with \(\omega>0\), and let \(N=\|Q\|_2^2\),
	\(T=\|\nabla Q\|_2^2>0\). By Nehari's identity and \eqref{eq:sharp},
	\[
	T+\omega N
	=
	D_\mu(Q)
	\le
	\frac{2N}{N_c}T,
	\qquad\text{so that}\qquad
	\Big(\frac{2N}{N_c}-1\Big)T
	\ge
	\omega N
	>
	0 .
	\]
	Hence \(N>N_c/2\). If \(N<N_c\), then \eqref{eq:sharp} gives
	\(\cE_\mu(Q)\ge\frac12T-\frac{N}{2N_c}T\).

	(d) By \eqref{eq:mass-lower}, \(N(\omega)\to\infty\) as \(\omega\to0\) and as
	\(\omega\to\infty\). Since \(N\) is continuous on \((0,\infty)\), its infimum
	\(N_b\) is attained. By (b), \(N>N_c\) on \((\mu^2,\infty)\), and since
	\(N(\mu^2)=N_c\) and \(N'(\mu^2)>0\), there is \(\omega<\mu^2\) with
	\(N(\omega)<N_c\). Hence \(N_b<N_c\), and every minimum point lies in
	\((0,\mu^2)\). By (c), \(N_b>N_c/2\).

	(e) By (a), a positive solution with frequency \(\omega\) is a translate of
	\(Q_\omega\), and \(\omega\) is determined by the solution. Hence
	\(\mathcal P_N\) is in bijection with \(\{\omega>0:N(\omega)=N\}\). This set is
	empty for \(N<N_b\) and nonempty for \(N=N_b\). Let \(N>N_b\), and let
	\(\omega_b\) be a minimum point. Since \(N(\omega_b)=N_b<N\) and
	\(N(\omega)\to\infty\) as \(\omega\to0\) and as \(\omega\to\infty\), the
	intermediate value theorem gives \(\omega_1\in(0,\omega_b)\) and
	\(\omega_2\in(\omega_b,\infty)\) with \(N(\omega_1)=N(\omega_2)=N\). Hence
	\(\#\mathcal P_N\ge2\).

	Let \(N\ge N_c\). By (b), \(N\) is strictly increasing on \([\mu^2,\infty)\) and
	maps it onto \([N_c,\infty)\), so exactly one \(\omega\ge\mu^2\) satisfies
	\(N(\omega)=N\). By Theorem \ref{thm:main}, \(Q_N\) is positive, radial, and has a
	frequency \(\omega(N)\ge\mu^2\). Hence this element is \(Q_N\). Every minimizer
	has frequency \(\omega\ge\mu^2N/N_c\ge\mu^2\) by \eqref{eq:loc}, so no element with
	frequency \(\omega<\mu^2\) is a minimizer.
\end{proof}

\section{Orbital stability}\label{sec:stability}

We prove Theorem \ref{thm:branch-stability}(a), which contains Theorem
\ref{thm:stability}: for \(N\ge N_c\), \(Q_N=Q_{\omega(N)}\) and
\(N'(\omega(N))>0\) by Theorem \ref{thm:mass}.

\begin{proof}[Proof of Theorems \ref{thm:stability} and \ref{thm:branch-stability}(a)]
	The Cauchy problem \eqref{eq:Hartree-flow} is globally well posed in
	\(H^1(\mathbb R^3)\), and \(\|u(t)\|_2^2\) and \(\cE_\mu(u(t))\) are conserved
	\cite{GV-1980,Caz-2003}. Let \(\omega>0\) with \(N'(\omega)>0\), \(Q=Q_\omega\),
	\(N=N(\omega)\), and
	\[
	S(u)
	:=
	\cE_\mu(u)+\frac\omega2\|u\|_2^2 .
	\]
	Then \(S'(Q)=0\), \(S\) is invariant under phases and translations, and \(S\) is
	a polynomial of degree four on \(H^1\). For real \(v,w\in H^1\),
	\begin{equation}\label{eq:S-expansion}
		\Big|
		S(Q+v+iw)-S(Q)-\frac12\langle L_+v,v\rangle-\frac12\langle L_-w,w\rangle
		\Big|
		\le
		C\big(\|v+iw\|_{H^1}^3+\|v+iw\|_{H^1}^4\big).
	\end{equation}

	\emph{Step 1: coercivity.} By Theorem \ref{thm:CW} and Lemma
	\ref{lem:coercive}, there is \(\gamma>0\) with
	\(\langle L_+v,v\rangle\ge\gamma\|v\|_{H^1}^2\) for real \(v\perp Q,\partial_jQ\).
	By Lemma \ref{lem:operators}, \(L_-\ge0\), \(\ker L_-=\spn\{Q\}\) and
	\(\inf\sigma_{\rm ess}(L_-)=\omega>0\), so \(\langle L_-w,w\rangle\ge\gamma'\|w\|_2^2\)
	for \(w\perp Q\). Since
	\(\langle L_-w,w\rangle\ge\|\nabla w\|_2^2-\|V\|_\infty\|w\|_2^2\), a convex
	combination of the two bounds gives, after decreasing \(\gamma\),
	\(\langle L_-w,w\rangle\ge\gamma\|w\|_{H^1}^2\) for real \(w\perp Q\).

	\emph{Step 2: modulation.} Consider the map
	\[
	(\theta,y,u)
	\mapsto
	\Big(
	\big\langle\operatorname{Im}\big(e^{-i\theta}u(\cdot+y)\big),Q\big\rangle,\
	\big\langle\operatorname{Re}\big(e^{-i\theta}u(\cdot+y)\big),\partial_jQ\big\rangle_{j=1,2,3}
	\Big).
	\]
	At \((0,0,Q)\) it vanishes, and its derivative with respect to \((\theta,y)\) is
	the diagonal matrix with entries \(-\|Q\|_2^2\) and \(\|\partial_1Q\|_2^2\), since
	\(\langle\partial_jQ,\partial_kQ\rangle=\delta_{jk}\|\partial_1Q\|_2^2\) for radial \(Q\).
	By the implicit function theorem and the symmetries, there are \(\eta_0>0\) and
	\(C\ge1\) such that every \(u\) with
	\(d(u):=\operatorname{dist}_{H^1}(u,\mathcal O(Q))<\eta_0\) can be written as
	\[
	e^{-i\theta}u(\cdot+y)
	=
	Q+v+iw,
	\qquad
	\langle w,Q\rangle=0,
	\qquad
	\langle v,\partial_jQ\rangle=0,
	\qquad
	\|v+iw\|_{H^1}\le C\,d(u),
	\]
	with \(\theta,y\) depending continuously on \(u\).

	\emph{Step 3: the Lyapunov estimate.} Let \(u_0\) with \(d(u_0)=d_0<\eta_0\), and
	let \(u(t)\) be the solution. As long as \(d(u(t))<\eta_0\), write
	\(e^{-i\theta(t)}u(t,\cdot+y(t))=Q+v+iw\) as in Step 2, and
	\(v=aQ/\|Q\|_2+v_\perp\) with \(v_\perp\perp Q\). Then \(v_\perp\perp\partial_jQ\),
	since \(Q\perp\partial_jQ\). Conservation of mass gives
	\[
	2a\|Q\|_2
	=
	2\langle Q,v\rangle
	=
	\|u_0\|_2^2-N-\|v+iw\|_2^2,
	\qquad\text{so that}\qquad
	|a|
	\le
	C\big(d_0+\|v+iw\|_{H^1}^2\big).
	\]
	Conservation of \(S\) and \(S'(Q)=0\) give
	\(S(u(t))-S(Q)=S(u_0)-S(Q)\le Cd_0^2\). By \eqref{eq:S-expansion} and Step 1,
	\[
	\frac\gamma2\big(\|v_\perp\|_{H^1}^2+\|w\|_{H^1}^2\big)
	-
	C|a|\,\|v_\perp\|_{H^1}
	-
	Ca^2
	-
	C\|v+iw\|_{H^1}^3
	\le
	Cd_0^2,
	\]
	for \(\|v+iw\|_{H^1}\le1\). With \(\varphi(t):=\|v+iw\|_{H^1}\) and
	\(\|v+iw\|_{H^1}\le\|v_\perp\|_{H^1}+\|w\|_{H^1}+C|a|\), we obtain
	\[
	\varphi^2
	\le
	C\big(d_0^2+d_0\varphi+\varphi^3\big).
	\]
	Hence there are \(\eta_1\in(0,\eta_0)\) and \(C_7\) such that \(\varphi\le C_7d_0\)
	whenever \(\varphi\le\eta_1\). Since \(\varphi(0)\le Cd_0\) and \(\varphi\) is
	continuous, the set
	\(\{t\ge0:\varphi\le\eta_1\text{ on }[0,t]\}\) is closed, and it is open since
	\(\varphi\le C_7d_0<\eta_1\) on it, provided \(C_7d_0<\eta_1\). Hence
	\(\varphi(t)\le C_7d_0\) for all \(t\ge0\), and similarly for \(t\le0\). Therefore
	\(d(u(t))\le\varphi(t)\le C_7d_0\) for all \(t\in\mathbb R\), which proves the
	theorem with \(\eta=\min\{\eta_1,\ep\}/(2C_7)\), where we take \(C_7\ge C\).
\end{proof}

\begin{proof}[Proof of Theorem \ref{thm:branch-stability}(b)--(d)]
	(b) Since the flow \eqref{eq:Hartree-flow} preserves radial symmetry, we work in
	\(X=H^1_\rad(\mathbb R^3;\mathbb C)\), where the only symmetry is the phase
	\(u\mapsto e^{i\theta}u\), with conserved charge \(\frac12\|u\|_2^2\). By Theorem
	\ref{thm:CW}, the Hessian \(S''(Q_\omega)=L_+\oplus L_-\) restricted to \(X\) has
	exactly one negative eigenvalue, its kernel is \(\spn\{iQ_\omega\}\), and the rest
	of its spectrum is contained in \([\gamma_0,\infty)\) for some \(\gamma_0>0\),
	since \(\sigma_{\rm ess}(L_\pm)=[\omega,\infty)\). The map
	\(\omega\mapsto Q_\omega\in H^2\) is analytic, and
	\[
	d(\omega)
	:=
	\cE_\mu(Q_\omega)+\frac\omega2N(\omega),
	\qquad
	d'(\omega)
	=
	\frac12N(\omega),
	\qquad
	d''(\omega)
	=
	\frac12N'(\omega)
	<
	0,
	\]
	by Lemma \ref{lem:lin}. By the instability theorem of Grillakis, Shatah and
	Strauss \cite{GSS-1987}, \(\{e^{i\theta}Q_\omega\}\) is orbitally unstable in
	\(X\). It remains to pass from \(X\) to \(H^1\). Let \(u\in X\) with
	\(\|u-e^{i\theta}Q_\omega(\cdot-y)\|_{H^1}\le\ep\). Since \(u\) is even, also
	\(\|u-e^{i\theta}Q_\omega(\cdot+y)\|_{H^1}\le\ep\), so
	\(\|Q_\omega(\cdot-y)-Q_\omega(\cdot+y)\|_{H^1}\le2\ep\). As
	\(\|Q_\omega(\cdot-y)-Q_\omega(\cdot+y)\|_{H^1}\ge c_1\min\{|y|,1\}\) with
	\(c_1>0\), we get \(|y|\le C\ep\) for small \(\ep\), and
	\(\|u-e^{i\theta}Q_\omega\|_{H^1}\le\ep+\|\nabla Q_\omega\|_{H^1}|y|\le C\ep\). Hence the
	distance of a radial function to \(\mathcal O(Q_\omega)\) and to
	\(\{e^{i\theta}Q_\omega\}\) are comparable, and instability in \(X\) implies
	instability in \(H^1\).

	(c) By Theorem \ref{thm:mass}, \(N'>0\) on \([\mu^2,\infty)\). Let \(\omega_b\) be a
	minimum point of \(N\). By Theorem \ref{thm:structure}(b), there is
	\(\omega_0\in(0,\omega_b)\) with \(N(\omega_0)>N(\omega_b)\). The mean value
	theorem gives \(\omega\in(\omega_0,\omega_b)\) with \(N'(\omega)<0\).

	(d) Since \(N'\) is continuous and \(N'(\mu^2)>0\), there is \(\delta>0\) with
	\(N'>0\) on \((\mu^2-\delta,\mu^2]\). By (a), \(\mathcal O(Q_\omega)\) is stable for
	\(\omega\in(\mu^2-\delta,\mu^2)\). Moreover \(N(\omega)<N(\mu^2)=N_c\), and by
	Lemma \ref{lem:lin} and \(\cE_\mu(P_\mu)=0\),
	\[
	\cE_\mu(Q_\omega)
	=
	\int_\omega^{\mu^2}\frac s2N'(s)\,ds
	>
	0 .
	\]
	By Theorem \ref{thm:sharp}(a), \(e_\mu(N(\omega))=0\) is not attained.
\end{proof}

\begin{remark}\label{rem:stability}
	For \(N>N_c\), Theorem \ref{thm:stability} also follows from the argument of
	Cazenave and Lions \cite{CL-1982}. Indeed, for \(t>1\),
	\[
	\cE_\mu(\sqrt t\,u)
	=
	t\,\cE_\mu(u)-\frac{t^2-t}{4}D_\mu(u),
	\]
	and \(D_\mu(u)\ge-4\cE_\mu(u)\). Applying this to a minimizing sequence of
	\(e_\mu(M)<0\) gives
	\(e_\mu(tM)\le t\,e_\mu(M)+(t^2-t)e_\mu(M)<t\,e_\mu(M)\). Together with
	\(e_\mu=0\) on \((0,N_c]\), this gives \(e_\mu(N)<e_\mu(M)+e_\mu(N-M)\) for
	\(0<M<N\), and
	by \cite{L-1984} every minimizing sequence of \(e_\mu(N)\) is relatively compact in
	\(H^1\) up to translations. At \(N=N_c\) this argument fails. The functions
	\(u_\la=\la^{3/2}P_\mu(\la\,\cdot)\) satisfy \(\|u_\la\|_2^2=N_c\) and
	\[
	0
	\le
	\cE_\mu(u_\la)
	\le
	\frac{\la^2}{2}\|\nabla P_\mu\|_2^2
	\to
	0
	=
	e_\mu(N_c)
	\qquad(\la\downarrow0),
	\]
	so \((u_\la)\) is a minimizing sequence with \(\|\nabla u_\la\|_2\to0\), which has
	no subsequence converging in \(H^1\) up to translations and phases. The proof
	above uses instead the coercivity in Theorem \ref{thm:main}, as in
	\cite{W-1986,GSS-1987}. Finally, by Theorem \ref{thm:structure}(e), for
	\(\omega\ge\mu^2\) the solution \(Q_\omega\) is the energy minimizer at mass
	\(N(\omega)\), whereas for \(\omega<\mu^2\) it is not an energy minimizer.
\end{remark}

\section{Screened boson stars: the frequency and mass problems}\label{r-sec:results}

\subsection{The frequency problem}

Following \cite{CGZ-2026}, we
use the scaling \(Q(x)=\omega^{3/2}q(\omega x)\), which transforms
\eqref{r-eq:EL} with parameters \((1,\nu,\omega)\) into
\begin{equation}\label{r-eq:freq}
	\big(\sqrt{-\Delta+m^2}-m+1\big)Q
	=
	\big(Y_\mu*Q^2\big)Q,
	\qquad
	m=\frac1\omega,
	\quad
	\mu=\frac\nu\omega ,
\end{equation}
where we have written \(Q\) for \(q\). We consider \(m\ge0\) and \(\mu\ge0\). An
action ground state is a minimizer of
\[
\mathcal I_{m,\mu}(u)
=
\frac12\big\langle u,\big(\sqrt{-\Delta+m^2}-m+1\big)u\big\rangle
-
\frac14D_\mu(u)
\]
on the Nehari manifold
\(\{u\ne0:\langle\mathcal I_{m,\mu}'(u),u\rangle=0\}\). Let \(\cC(m,\mu)\) be the set of
positive radial solutions \(Q\in H^{1/2}(\mathbb R^3)\) of \eqref{r-eq:freq} such that
\(L_+\), restricted to \(L^2_\rad\), has exactly one negative eigenvalue; radial
action ground states belong to \(\cC(m,\mu)\) \cite[Lemma 2.2]{CGZ-2026}. For a
positive radial solution \(Q\) we write \(V:=Y_\mu*Q^2\),
\(E:=e^{-\mu|\cdot|}*Q^2=-\partial_\mu V\) and \(\mathcal R_m:=(-\Delta+m^2)^{-1/2}\), with
\(m^2\mathcal R_mQ:=0\) for \(m=0\).

\begin{theorem}[The frequency problem for weak screening]\label{r-thm:C}
	Let \(m\ge0\) and \(\mu\ge0\).
	\begin{enumerate}[(a)]
	\item For every \(M>0\) there is \(\mu_0(M)>0\) such that, for
	\(0\le m\le M\) and \(0\le\mu\le\mu_0(M)\), the action ground state of
	\eqref{r-eq:freq} is unique up to translations and phase, and nondegenerate.
	\item For every \(K>0\) there is \(M_0(K)>0\) such that, for \(m\ge M_0(K)\) and
	\(0\le\mu\le K\sqrt{2m}\), the action ground state of \eqref{r-eq:freq} is unique up
	to translations and phase, and nondegenerate.
	\end{enumerate}
\end{theorem}

In the variables of \eqref{r-eq:EL}, parts (a) and (b) combine as follows.

\begin{corollary}[Weak screening at fixed frequency]\label{r-cor:small-nu}
	For every \(K>0\) there is \(\nu_1(K)>0\) such that, for \(0<\nu\le\nu_1(K)\) and every
	\(\omega\ge\nu^2/(2K^2)\), the action ground state of \eqref{r-eq:EL} is unique up to
	translations and phase, and nondegenerate.
\end{corollary}

Part (a) extends \cite[Theorem 1.1]{CGZ-2026}, the case \(\mu=0\). In (b), after the
scaling \(x\mapsto\sqrt{2m}\,x\), \eqref{r-eq:freq} converges as \(m\to\infty\) to
\eqref{eq:EL}, whose positive solution is unique and nondegenerate \cite{CW-2026}.

By Lemma \ref{r-lem:action}, minimizers of \(\er_\nu(N)\) are action ground states at
their own frequency. By Theorem \ref{r-thm:A}(f) and Theorem \ref{r-thm:B}(d), for small
\(\nu\) these frequencies satisfy \(\omega\ge\omega_c(\nu)=\frac{\nu^2}2(1+o(1))\), the
counterpart of the bound \(\omega\ge\mu^2N/N_c\) of Theorem \ref{thm:main}. Hence
Corollary \ref{r-cor:small-nu} applies, with any \(K>1\), at the frequencies of all
minimizers. Whether \(\omega_c(\nu)\ge\nu^2/2\), which would allow \(K=1\), is open.

\subsection{The mass problem}

Every minimizer of \(\er_\nu(N)\) is an action ground state at its own frequency
(Lemma \ref{r-lem:action}). Let \(\omega\mapsto Q_\omega\) be a \(C^1\) branch of radial
solutions of \eqref{r-eq:EL}, and \(N(\omega):=\|Q_\omega\|_2^2\). Since
\(L_+\partial_\omega Q_\omega=-Q_\omega\) and \((\Er_\nu)'(Q_\omega)=-\omega Q_\omega\),
\begin{equation}\label{r-eq:branch-id}
	N'(\omega)
	=
	-2\big\langle L_+^{-1}Q_\omega,Q_\omega\big\rangle,
	\qquad
	\frac{d}{d\omega}\Er_\nu(Q_\omega)
	=
	-\frac\omega2N'(\omega).
\end{equation}
Hence, if the action ground state \(Q_\omega\) is unique for every \(\omega>0\),
uniqueness at fixed mass reduces to the injectivity of \(N\) on
\(\{\omega:\Er_\nu(Q_\omega)<0\}\).

In the variables of \eqref{r-eq:freq}, if
\(Q_\omega(x)=\omega^{3/2}Q(\omega x)\), then
\(\omega N'(\omega)=-2\langle L_+^{-1}Q,Q\rangle\) and
\(\Er_\nu(Q_\omega)=\omega\,\mathcal E(Q)\), where the right sides refer to
\eqref{r-eq:freq} and
\[
\mathcal E(Q)
:=
\frac12\big\langle Q,\big(\sqrt{-\Delta+m^2}-m\big)Q\big\rangle-\frac14D_\mu(Q).
\]
The next result describes the relativistic end of the branch. Let \(Q_*\) be the
radial action ground state of \((|p|+1)Q=(|x|^{-1}*Q^2)Q\), which is unique
\cite[Theorem 1.1]{CGZ-2026} and satisfies \(\|Q_*\|_2^2=N_*\), and let
\begin{equation}\label{r-eq:aW}
	a:=\big\langle Q_*,|p|^{-1}Q_*\big\rangle,
	\qquad
	W:=\iint_{\mathbb R^3\times\mathbb R^3}Q_*(x)^2\,|x-y|\,Q_*(y)^2\,dx\,dy,
	\qquad
	\nu_{\rm crit}:=\sqrt{\frac{2a}{W}} .
\end{equation}

\begin{theorem}[The relativistic end]\label{r-thm:E}
	Let \(\bar\nu\ge0\). There is \(\omega_0(\bar\nu)\) such that for \(0\le\nu\le\bar\nu\) and
	\(\omega\ge\omega_0(\bar\nu)\) the radial action ground state \(Q_\omega\) of \eqref{r-eq:EL}
	is unique and nondegenerate, and, as \(\omega\to\infty\), uniformly in
	\(\nu\in[0,\bar\nu]\),
	\[
	N(\omega)\to N_*,
	\qquad
	\Er_\nu(Q_\omega)\to-\frac{N_*}2+\frac{\nu N_*^2}4,
	\qquad
	\omega^3N'(\omega)\to a-\frac{\nu^2W}2 .
	\]
	In particular, if \(\nu<\nu_{\rm crit}\), then \(N'>0\) and \(N<N_*\) for large
	\(\omega\); if \(\nu>\nu_{\rm crit}\), then \(N'<0\) and \(N>N_*\) for large \(\omega\).
\end{theorem}

\subsection{Notation}\label{r-sec:notation}

In Sections \ref{r-sec:results}--\ref{r-sec:remarks} the following notation replaces
that of Section \ref{sec:notation}. We use the unitary Fourier transform and write
\(\langle u,Au\rangle=\int a(\xi)|\hat u(\xi)|^2\,d\xi\) for a Fourier multiplier
with symbol \(a\). We write \(|p|=\sqrt{-\Delta}\) and \(T(\xi)=\sqrt{|\xi|^2+1}-1\).
For \(\Lambda>0\), \(u_{<}:=\mathcal F^{-1}(1_{\{|\xi|\le\Lambda\}}\hat u)\) and
\(u_{>}:=u-u_{<}\). The subscript \(\rad\) denotes radial functions.

\section{Screened boson stars: preliminaries}\label{r-sec:prelim}

\begin{lemma}[Kinetic energy]\label{r-lem:kinetic}
	For \(\xi\in\mathbb R^3\) and \(\Lambda\in(0,1]\),
	\begin{equation}\label{r-eq:T-bounds}
		|\xi|-1
		\le
		T(\xi)
		\le
		\min\Big\{\frac{|\xi|^2}2,\ |\xi|\Big\},
		\qquad
		T(\xi)
		\ge
		\begin{cases}
			\dfrac{|\xi|^2}{\sqrt{\Lambda^2+1}+1},&|\xi|\le\Lambda,\\[2mm]
			\dfrac{\Lambda}{3}\,|\xi|,&|\xi|\ge\Lambda .
		\end{cases}
	\end{equation}
	Moreover \(T(\xi)\ge(1+\sqrt2)^{-1}\min\{|\xi|^2,|\xi|\}\). For
	\(u\in H^{1/2}\) and \(u_\la(x)=\la^{3/2}u(\la x)\),
	\begin{equation}\label{r-eq:T-dilation}
		\big\langle u_\la,Tu_\la\big\rangle
		=
		\la\big\langle u,|p|u\big\rangle-\|u\|_2^2+o(1)
		\qquad(\la\to\infty).
	\end{equation}
\end{lemma}

\begin{proof}
	We have \(T(\xi)=|\xi|^2/(\sqrt{|\xi|^2+1}+1)\), and
	\(\xi\mapsto|\xi|/(\sqrt{|\xi|^2+1}+1)\) is increasing. This gives the lower
	bounds; for \(|\xi|\ge\Lambda\) we use
	\(\Lambda/(\sqrt{\Lambda^2+1}+1)\ge\Lambda/3\). The upper bounds and
	\(T\ge|\xi|-1\) are elementary. For \eqref{r-eq:T-dilation},
	\[
	\big\langle u_\la,Tu_\la\big\rangle
	=
	\int\big(\sqrt{\la^2|\xi|^2+1}-1\big)|\hat u|^2\,d\xi
	=
	\la\big\langle u,|p|u\big\rangle-\|u\|_2^2
	+
	\int\big(\sqrt{\la^2|\xi|^2+1}-\la|\xi|\big)|\hat u|^2\,d\xi,
	\]
	and the last integrand is bounded by \(|\hat u|^2\) and tends to zero for
	\(\xi\ne0\).
\end{proof}

\begin{lemma}[Interaction]\label{r-lem:interaction}
	Let \(\mu,\mu'\ge0\) and \(u\in H^{1/2}\).
	\begin{enumerate}[(a)]
	\item \(0\le D_\mu(u)\le D_0(u)\) and \(0\le D_0(u)-D_\mu(u)\le\mu\|u\|_2^4\). More
	generally, \(\|Y_\mu-Y_{\mu'}\|_\infty\le|\mu-\mu'|\).
	\item \(\mu\mapsto D_\mu(u)\) is nonincreasing.
	\item For \(\eta>0\) and \(\Lambda>0\),
	\[
	D_\mu(u)
	\le
	(1+\eta)^3D_\mu(u_<)
	+
	(1+\eta^{-1})^3D_\mu(u_>).
	\]
	\item \(D_\mu(u_>)\le\frac{2}{N_*}\|u\|_2^2\langle u_>,|p|u_>\rangle\) and, for
	\(\mu>0\), \(D_\mu(u_<)\le\frac{2}{N_c(\mu)}\|u\|_2^2\|\nabla u_<\|_2^2\).
	\end{enumerate}
\end{lemma}

\begin{proof}
	(a) and (b) follow from \(0\le Y_\mu\le Y_0\),
	\(|Y_\mu(x)-Y_{\mu'}(x)|=|e^{-\mu|x|}-e^{-\mu'|x|}|/|x|\le|\mu-\mu'|\), and the
	monotonicity of \(\mu\mapsto Y_\mu\).

	(c) Pointwise, \(|u|^2\le(1+\eta)|u_<|^2+(1+\eta^{-1})|u_>|^2=:a\). Since
	\(Y_\mu\ge0\), \(D_\mu(u)\le\langle a,Y_\mu*a\rangle\). Since \(\widehat{Y_\mu}>0\),
	the Cauchy--Schwarz inequality gives
	\(\langle|u_<|^2,Y_\mu*|u_>|^2\rangle\le\sqrt{D_<D_>}\), with
	\(D_\lessgtr=D_\mu(u_\lessgtr)\). Hence
	\[
	D_\mu(u)
	\le
	(1+\eta)^2D_<
	+
	2(1+\eta)(1+\eta^{-1})\sqrt{D_<D_>}
	+
	(1+\eta^{-1})^2D_>.
	\]
	The middle term is at most
	\(\eta(1+\eta)^2D_<+\eta^{-1}(1+\eta^{-1})^2D_>\), and
	\((1+\eta)^2(1+\eta)=(1+\eta)^3\), \((1+\eta^{-1})^2(1+\eta^{-1})=(1+\eta^{-1})^3\).

	(d) Use (a), \eqref{r-eq:LY}, \eqref{eq:sharp} and
	\(\|u_\lessgtr\|_2\le\|u\|_2\).
\end{proof}

For \(\ep\ge0\) let
\begin{equation}\label{r-eq:tau}
	\tau_\ep(\xi)
	:=
	\frac{|\xi|^2}{\sqrt{1+\ep^2|\xi|^2}+1},
	\qquad
	\tau_0(\xi)=\frac{|\xi|^2}2 .
\end{equation}
Then \(\tau_\ep\) is nonincreasing in \(\ep\), \(\tau_1=T\), and
\(T(\ep\xi)=\ep^2\tau_\ep(\xi)\).

\begin{lemma}[Nonvanishing]\label{r-lem:nonvanishing}
	Let \(n>0\) and \(\mu>0\). There is \(c(n,\mu)>0\) such that, for \(0<\ep\le1\) and every
	\(u\in H^{1/2}(\mathbb R^3)\setminus\{0\}\) with \(\|u\|_2^2\le n\) and
	\(\langle u,\tau_\ep u\rangle\le\frac12D_\mu(u)\),
	\[
	D_\mu(u)
	\ge
	2\langle u,\tau_\ep u\rangle
	\ge
	c(n,\mu).
	\]
\end{lemma}

\begin{proof}
	Split \(u=u_<+u_>\) at \(\Lambda=1\), and let \(a:=\langle u_<,\tau_\ep u_<\rangle\) and
	\(b:=\langle u_>,\tau_\ep u_>\rangle\), so that \(s:=a+b=\langle u,\tau_\ep u\rangle>0\).
	Since \(\tau_\ep\ge\tau_1=T\), Lemma \ref{r-lem:kinetic} gives
	\(\|\nabla u_<\|_2^2\le(1+\sqrt2)a\) and
	\(\|u_>\|_2^2\le\langle u_>,|p|u_>\rangle\le(1+\sqrt2)b\). By Young's inequality,
	\(\|Y_\mu\|_1=4\pi/\mu^2\), and the Gagliardo--Nirenberg inequality
	\(\|f\|_4^4\le C_0\|f\|_2\|\nabla f\|_2^3\),
	\[
	D_\mu(u_<)
	\le
	\frac{4\pi}{\mu^2}\|u_<\|_4^4
	\le
	\frac{4\pi C_0(1+\sqrt2)^{3/2}n^{1/2}}{\mu^2}\,a^{3/2}.
	\]
	By Lemma \ref{r-lem:interaction}(a) and \eqref{r-eq:LY} applied to \(u_>\),
	\[
	D_\mu(u_>)
	\le
	\frac2{N_*}\|u_>\|_2^2\big\langle u_>,|p|u_>\big\rangle
	\le
	\frac{2(1+\sqrt2)^2}{N_*}\,b^2 .
	\]
	By Lemma \ref{r-lem:interaction}(c) with \(\eta=1\),
	\[
	2s
	\le
	D_\mu(u)
	\le
	8D_\mu(u_<)+8D_\mu(u_>)
	\le
	As^{3/2}+Bs^2,
	\]
	where \(A\) and \(B\) depend only on \(n\) and \(\mu\). Hence \(2\le As^{1/2}+Bs\), which
	gives a positive lower bound for \(s\).
\end{proof}

\begin{lemma}[Concavity]\label{r-lem:concave}
	Let \(\nu\ge0\). The function \(\er_\nu\) is concave on every interval on which it is
	finite. If \(Q\) is a minimizer of \(\er_\nu(N)\) with multiplier \(\omega\), then
	\begin{equation}\label{r-eq:supporting}
		\er_\nu(M)
		\le
		\er_\nu(N)-\frac\omega2(M-N),
		\qquad
		M>0 .
	\end{equation}
\end{lemma}

\begin{proof}
	For \(\|v\|_2=1\),
	\(N\mapsto\Er_\nu(\sqrt Nv)=\frac N2\langle v,Tv\rangle-\frac{N^2}4D_\nu(v)\) is
	concave, and \(\er_\nu\) is the infimum of these functions. For the second claim,
	\(f(t):=\Er_\nu(\sqrt tQ)\) is concave, \(f(1)=\er_\nu(N)\), and
	\(f'(1)=\frac12\langle Q,TQ\rangle-\frac12D_\nu(Q)=-\frac\omega2N\) by
	\eqref{r-eq:EL}. Hence \(\er_\nu(tN)\le f(t)\le \er_\nu(N)-\frac\omega2N(t-1)\).
\end{proof}

\begin{lemma}[Minimizers are action ground states]\label{r-lem:action}
	Let \(\nu\ge0\), and let \(Q\) be a minimizer of \(\er_\nu(N)\) with multiplier
	\(\omega>0\). Then \(Q\) minimizes
	\(\mathcal I_\omega(u):=\Er_\nu(u)+\frac\omega2\|u\|_2^2\) on the Nehari manifold
	\(\mathcal N_\omega:=\{u\ne0:\langle\mathcal I_\omega'(u),u\rangle=0\}\).
\end{lemma}

\begin{proof}
	We follow \cite[Section 1, Step 7]{CGZ-2026}. Let \(P\in\mathcal N_\omega\), so that
	\(\langle P,(T+\omega)P\rangle=D_\nu(P)\) and \(\mathcal I_\omega(P)=\frac14D_\nu(P)\),
	and let \(t=\sqrt N/\|P\|_2\). Then \(Q\in\mathcal N_\omega\), and
	\[
	\mathcal I_\omega(Q)
	\le
	\mathcal I_\omega(tP)
	=
	\big(1-(t^2-1)^2\big)\mathcal I_\omega(P)
	\le
	\mathcal I_\omega(P),
	\]
	where the first inequality uses \(\Er_\nu(Q)\le\Er_\nu(tP)\) and
	\(\|tP\|_2^2=N\).
\end{proof}

\section{The binding window}\label{r-sec:window}

\begin{proof}[Proof of Theorem \ref{r-thm:A}(a)]
	Let \(\|u\|_2^2=N\le N_*\). By \eqref{r-eq:T-bounds}, Lemma
	\ref{r-lem:interaction}(a) and \eqref{r-eq:LY},
	\begin{equation}\label{r-eq:lower}
		\Er_\nu(u)
		\ge
		\frac12\Big(1-\frac N{N_*}\Big)\big\langle u,|p|u\big\rangle-\frac N2
		\ge
		-\frac N2 .
	\end{equation}
	For \(u\in H^1\) and \(u_\la=\la^{3/2}u(\la\,\cdot)\),
	\(\langle u_\la,Tu_\la\rangle\le\frac{\la^2}2\|\nabla u\|_2^2\) and \(D_\nu\ge0\), so
	\(\er_\nu(N)\le0\) by letting \(\la\to0\).

	Let \(N>0\), \(u:=\sqrt{N/N_*}\,Q_*\), where \(Q_*\) is an optimizer of
	\eqref{r-eq:LY} with \(\|Q_*\|_2^2=N_*\), and
	\(a:=\langle Q_*,|p|Q_*\rangle\). Then \(D_0(Q_*)=2a\), and
	\[
	\frac12\big\langle u,|p|u\big\rangle-\frac14D_0(u)
	=
	\frac{a}{2}\,\frac N{N_*}\Big(1-\frac N{N_*}\Big).
	\]
	By \eqref{r-eq:T-dilation}, \(D_0(u_\la)=\la D_0(u)\) and Lemma
	\ref{r-lem:interaction}(a),
	\begin{equation}\label{r-eq:upper-dilation}
		\Er_\nu(u_\la)
		\le
		\frac{a\la}{2}\,\frac N{N_*}\Big(1-\frac N{N_*}\Big)
		-
		\frac N2
		+
		\frac{\nu N^2}4
		+
		o(1)
		\qquad(\la\to\infty).
	\end{equation}
	For \(N>N_*\) the right side tends to \(-\infty\).
\end{proof}

\begin{proof}[Proof of Theorem \ref{r-thm:A}(b)]
	By (a) and Lemma \ref{r-lem:concave}, \(\er_\nu\) is concave on \((0,N_*]\) with
	\(-N/2\le \er_\nu(N)\le0\). For \(0<N_1<N_2\le N_*\), concavity and \(\er_\nu(0+)=0\)
	give \(\er_\nu(N_1)\ge\frac{N_1}{N_2}\er_\nu(N_2)\ge \er_\nu(N_2)\). Thus \(\er_\nu\) is
	nonincreasing, and \(\{\er_\nu=0\}\) is an interval with left end \(0\). It is
	closed in \((0,N_*]\), because \(\er_\nu\) is continuous on \((0,N_*)\) and, as an
	infimum of continuous functions, upper semicontinuous at \(N_*\).
\end{proof}

\begin{proof}[Proof of Theorem \ref{r-thm:A}(c)]
	Let \(0<N<\Ncr(\nu)\), and suppose that \(u\) is a minimizer, so that
	\(\Er_\nu(u)=0\) and \(D_\nu(u)>0\). For \(t>1\),
	\[
	\Er_\nu(\sqrt t\,u)
	=
	t\,\Er_\nu(u)-\frac{t^2-t}4D_\nu(u)
	<
	0,
	\]
	so \(\er_\nu(tN)<0\) for every \(t>1\), contradicting \(\er_\nu=0\) on
	\((N,\Ncr(\nu)]\).

	Let \(\Ncr(\nu)<N<N_*\) and let \((u_n)\) be a minimizing sequence. By
	\eqref{r-eq:lower}, \(\langle u_n,|p|u_n\rangle\le(2\Er_\nu(u_n)+N)/(1-N/N_*)\) is
	bounded. The kinetic energy does not increase under symmetric decreasing
	rearrangement \cite[Theorem 7.17]{LL-2001}, and \(D_\nu\) does not decrease
	\cite[Theorem 3.7]{LL-2001}, so we may assume that \(u_n\) is nonnegative, radial
	and nonincreasing. Then \(|u_n(x)|\le C|x|^{-3/2}\|u_n\|_2\), and after passing to a
	subsequence \(u_n\rightharpoonup u\) in \(H^{1/2}\) and \(u_n\to u\) in
	\(L^{12/5}\). By the Hardy--Littlewood--Sobolev inequality,
	\(D_\nu(u_n)\to D_\nu(u)\), and \(\Er_\nu(u)\le \er_\nu(N)<0\). In particular
	\(u\ne0\). Let \(M=\|u\|_2^2\le N\) and \(t=N/M\). If \(t>1\), then
	\[
	\er_\nu(N)
	\le
	\Er_\nu(\sqrt t\,u)
	<
	t\,\Er_\nu(u)
	\le
	t\,\er_\nu(N)
	<
	\er_\nu(N),
	\]
	a contradiction. Hence \(M=N\), and \(u\) is a minimizer.

	Let \(N=\Ncr(\nu)<N_*\). Choose \(N_j\downarrow \Ncr(\nu)\) with \(N_j\le N'<N_*\), and let
	\(Q_j\) be nonnegative, radial and nonincreasing minimizers of \(\er_\nu(N_j)\), which
	exist by the preceding step. By \eqref{r-eq:lower}, \((Q_j)\) is bounded in
	\(H^{1/2}\), and after passing to a subsequence \(Q_j\rightharpoonup Q\) in
	\(H^{1/2}\), \(Q_j\to Q\) in \(L^{12/5}\), and \(D_\nu(Q_j)\to D_\nu(Q)\). Since
	\(\Er_\nu(Q_j)<0\) and \(\tau_1=T\), Lemma \ref{r-lem:nonvanishing} gives
	\(D_\nu(Q_j)\ge c(N',\nu)\), so \(Q\ne0\). Let \(M:=\|Q\|_2^2\in(0,\Ncr(\nu)]\). By weak
	lower semicontinuity and the continuity of \(\er_\nu\) on \((0,N_*)\),
	\(\Er_\nu(Q)\le\lim_je_\nu(N_j)=0=\er_\nu(M)\). Hence \(Q\) is a minimizer of
	\(\er_\nu(M)\), and \(M=\Ncr(\nu)\) by the first step.

	Let \(u\) be any minimizer of \(\er_\nu(N)\), \(\Ncr(\nu)\le N<N_*\), with multiplier
	\(\omega\). If \(N>\Ncr(\nu)\), then \eqref{r-eq:supporting} with \(M=\Ncr(\nu)\), where
	\(\er_\nu(M)=0\), and with \(M=N_*\), where \(\er_\nu(M)\ge-N_*/2\), gives \eqref{r-eq:loc};
	in particular \(\omega>0\). If \(N=\Ncr(\nu)\), then \(\Er_\nu(u)=0\) and
	\(\langle u,Tu\rangle+\omega N=D_\nu(u)\) give \(\omega N=\langle u,Tu\rangle>0\). Since
	\(\langle|u|,T|u|\rangle\le\langle u,Tu\rangle\), \(|u|\) is a minimizer with the
	same multiplier, and \(|u|=(T+\omega)^{-1}[(Y_\nu*|u|^2)|u|]>0\), since
	\((T+\omega)^{-1}\) is positivity improving. The quadratic form of \(T\) is an
	integral of \(|u(x)-u(y)|^2\) against a strictly positive kernel
	\cite[Theorem 7.12]{LL-2001}, so equality
	\(\langle|u|,T|u|\rangle=\langle u,Tu\rangle\) and \(|u|>0\) force \(u=e^{i\theta}|u|\).
	Finally, \(|u|^*\) is also a minimizer, so \(D_\nu(|u|)=D_\nu(|u|^*)\), and the
	strict rearrangement inequality for the strictly decreasing kernel \(Y_\nu\)
	\cite[Theorem 3.9]{LL-2001} gives \(|u|=|u|^*(\cdot-y)\).
\end{proof}

\begin{proof}[Proof of Theorem \ref{r-thm:A}(d)]
	\emph{Monotonicity.} By Lemma \ref{r-lem:interaction}(b), \(\er_\nu(N)\) is
	nondecreasing in \(\nu\), so \(\{\er_\nu=0\}\) increases with \(\nu\).

	\emph{Upper bound.} Let \(N>\nu\|R\|_2^2/(8\pi)=\frac12N_c(\nu)\), and
	\(u=sP_\nu\) with \(s^2N_c(\nu)=N\), so that \(s^2>\frac12\). By
	\eqref{r-eq:T-bounds},
	\[
	\Er_\nu(u)
	\le
	\frac14\|\nabla u\|_2^2-\frac14D_\nu(u)
	=
	\frac{s^2\nu^2N_c(\nu)}{4}\big(1-2s^2\big)
	<
	0 .
	\]
	Hence \(\Ncr(\nu)\le\nu\|R\|_2^2/(8\pi)\).

	\emph{Lower bound.} Let \(\|u\|_2^2=N\) and \(\Lambda=1\). By Lemma
	\ref{r-lem:kinetic}, \(\|\nabla u_<\|_2^2\le(1+\sqrt2)\langle u_<,Tu_<\rangle\) and
	\(\langle u_>,|p|u_>\rangle\le(1+\sqrt2)\langle u_>,Tu_>\rangle\). By Lemma
	\ref{r-lem:interaction}(c) with \(\eta=1\), and (d),
	\[
	D_\nu(u)
	\le
	8(1+\sqrt2)N\max\Big\{\frac{8\pi}{\nu\|R\|_2^2},\frac2{N_*}\Big\}
	\big(\langle u_<,Tu_<\rangle+\langle u_>,Tu_>\rangle\big),
	\]
	and \(\langle u_<,Tu_<\rangle+\langle u_>,Tu_>\rangle=\langle u,Tu\rangle\). If \(N\)
	is smaller than the left side of \eqref{r-eq:Nc-bounds}, then
	\(\frac14D_\nu(u)<\frac12\langle u,Tu\rangle\) for \(u\ne0\), so \(\er_\nu(N)=0\).

	\emph{Asymptotics.} Let \(\ep\in(0,1)\). Choose \(\eta,\Lambda\in(0,1]\) such that
	\((1+\eta)^3(\sqrt{\Lambda^2+1}+1)(1-\ep)\le2\), and let
	\(N\le(1-\ep)\nu\|R\|_2^2/(8\pi)=\frac{1-\ep}2N_c(\nu)\). By Lemmas
	\ref{r-lem:kinetic} and \ref{r-lem:interaction},
	\[
	\frac{(1+\eta)^3}4D_\nu(u_<)
	\le
	\frac{(1+\eta)^3}{2}\,\frac{N}{N_c(\nu)}\,\big(\sqrt{\Lambda^2+1}+1\big)
	\langle u_<,Tu_<\rangle
	\le
	\frac12\langle u_<,Tu_<\rangle,
	\]
	\[
	\frac{(1+\eta^{-1})^3}4D_\nu(u_>)
	\le
	\frac{3(1+\eta^{-1})^3N}{2\Lambda N_*}\langle u_>,Tu_>\rangle
	\le
	\frac12\langle u_>,Tu_>\rangle,
	\]
	where the last inequality holds if \(N\le\Lambda N_*/(3(1+\eta^{-1})^3)\), which is
	true for small \(\nu\). Hence \(\Er_\nu(u)\ge0\), and
	\(\Ncr(\nu)\ge(1-\ep)\nu\|R\|_2^2/(8\pi)\) for small \(\nu\). Together with the upper
	bound this proves \eqref{r-eq:Nc-asymp}.
\end{proof}

\begin{proof}[Proof of Theorem \ref{r-thm:A}(e)]
	Take \(N=N_*\) in \eqref{r-eq:upper-dilation}. Then
	\(\er_\nu(N_*)\le-\frac{N_*}2+\frac{\nu N_*^2}4<0\) for \(\nu<2/N_*\), and
	\(\Ncr(\nu)<N_*\) by (b).
\end{proof}

\begin{proof}[Proof of Theorem \ref{r-thm:A}(f)]
	Write \(\Ncr=\Ncr(\nu)\). Since \(\Er_\nu(P)=0\) and
	\(\langle P,TP\rangle+\omega_P\Ncr=D_\nu(P)\), we have
	\(D_\nu(P)=2\langle P,TP\rangle=2\omega_P\Ncr\). For \(t>0\),
	\[
	\Er_\nu(\sqrt t\,P)
	=
	\frac t2\big\langle P,TP\big\rangle-\frac{t^2}4D_\nu(P)
	=
	-\frac{\omega_P\Ncr}{2}\,t(t-1),
	\]
	and \(t=N/\Ncr\) gives \eqref{r-eq:trial-threshold}. If \(Q\) is a minimizer of \(\er_\nu(N)\)
	with multiplier \(\omega\), then \eqref{r-eq:supporting} with \(M=\Ncr\) and
	\eqref{r-eq:trial-threshold} give
	\[
	0
	\le
	\er_\nu(N)+\frac\omega2(N-\Ncr)
	\le
	\frac{N-\Ncr}2\Big(\omega-\frac{\omega_PN}{\Ncr}\Big).
	\qedhere
	\]
\end{proof}

\section{Weak screening: the lower part of the window}\label{r-sec:B}

\subsection{A uniform implicit function lemma}

Let \(X=H^1_\rad(\mathbb R^3;\mathbb R)\). For a radial Fourier multiplier
\(\tau\ge0\), a radial kernel \(0\le W\le Y_0\), and \(\Omega>0\), set
\begin{equation}\label{r-eq:Phi}
	\Phi_{\tau,W}(\Omega,q)
	:=
	q-(\tau+\Omega)^{-1}\big[(W*q^2)q\big],
	\qquad
	L_+^{\tau,W}(\Omega,q)
	:=
	\tau+\Omega-W*q^2-2q\,W*(q\,\cdot).
\end{equation}
By Hardy's inequality, \(\|Y_0*(fg)\|_\infty\le2\|\nabla f\|_2\|g\|_2\), so
\(q\mapsto(W*q^2)q\) is a bounded cubic map from \(X\) to \(L^2\), uniformly in
\(0\le W\le Y_0\).

\begin{lemma}[Uniform implicit functions]\label{r-lem:IFT}
	Let \(q_0\in X\), \(\Omega_0>0\) and \((\tau_0,W_0)\) satisfy
	\(\Phi_{\tau_0,W_0}(\Omega_0,q_0)=0\). Assume that
	\(L_+^0:=L_+^{\tau_0,W_0}(\Omega_0,q_0)\) is invertible on \(L^2_\rad\) and that
	\(\langle(L_+^0)^{-1}q_0,q_0\rangle\ne0\). Let \((\tau_j,W_j)\) satisfy, for some
	\(\delta_1\in(0,\Omega_0)\), \(\sup_{j,|\Omega-\Omega_0|\le\delta_1}\|(\tau_j+\Omega)^{-1}\|_{L^2\to H^1}<\infty\) and
	\[
	\sup_{|\Omega-\Omega_0|\le\delta_1}
	\big\|(\tau_j+\Omega)^{-1}-(\tau_0+\Omega)^{-1}\big\|_{L^2\to H^1}
	+
	\|W_j-W_0\|_\infty
	\longrightarrow
	0
	\qquad(j\to\infty).
	\]
	Then there are \(\delta,r>0\) and \(j_0\) such that, for \(j\ge j_0\) and
	\(|n-\|q_0\|_2^2|\le\delta\), the system
	\[
	\Phi_{\tau_j,W_j}(\Omega,q)=0,
	\qquad
	\|q\|_2^2=n,
	\]
	has exactly one solution \((\Omega,q)\) with \(|\Omega-\Omega_0|\le r\) and
	\(\|q-q_0\|_X\le r\).
\end{lemma}

\begin{proof}
	Let \(z=(\Omega,q)\), \(z_0=(\Omega_0,q_0)\), and
	\(G_j(z;n):=(\Phi_{\tau_j,W_j}(\Omega,q),\|q\|_2^2-n)\in X\times\mathbb R\), with
	\(G_0\) defined by \((\tau_0,W_0)\). The maps \(G_j\) are \(C^1\) on
	\([\Omega_0-\delta_1,\Omega_0+\delta_1]\times X\), and, by the assumptions and
	\(\|((W_j-W_0)*(fg))h\|_2\le\|W_j-W_0\|_\infty\|f\|_2\|g\|_2\|h\|_2\), \(G_j\to G_0\)
	and \(DG_j\to DG_0\) uniformly on bounded sets. Since
	\(\partial_\Omega(\tau_0+\Omega)^{-1}[(W_0*q_0^2)q_0]=-(\tau_0+\Omega_0)^{-1}q_0\)
	at \(z_0\),
	\[
	A(\dot\Omega,\dot q)
	:=
	DG_0(z_0)(\dot\Omega,\dot q)
	=
	\Big((\tau_0+\Omega_0)^{-1}\big(L_+^0\dot q+\dot\Omega q_0\big),\
	2\langle q_0,\dot q\rangle\Big).
	\]
	Since \(W_0*q_0^2\) is bounded and tends to zero at infinity, and
	\(q_0\,W_0*(q_0\,\cdot)\) is Hilbert--Schmidt,
	\(\dot q\mapsto\dot q-(\tau_0+\Omega_0)^{-1}L_+^0\dot q\) is compact on \(X\). Thus
	\(A\) is Fredholm of index zero from \(\mathbb R\times X\) to \(X\times\mathbb R\). If
	\(A(\dot\Omega,\dot q)=0\), then \(L_+^0\dot q=-\dot\Omega q_0\), so
	\(\dot q=-\dot\Omega(L_+^0)^{-1}q_0\) and
	\(0=\langle q_0,\dot q\rangle=-\dot\Omega\langle(L_+^0)^{-1}q_0,q_0\rangle\). Hence
	\(\dot\Omega=0\), \(\dot q=0\), and \(A\) is an isomorphism. The map
	\(S_{j,n}(z):=z-A^{-1}G_j(z;n)\) satisfies
	\[
	\|DS_{j,n}(z)\|
	\le
	\|A^{-1}\|\big(\|DG_j(z)-DG_0(z)\|+\|DG_0(z)-DG_0(z_0)\|\big),
	\]
	\[
	\|S_{j,n}(z_0)-z_0\|
	\le
	\|A^{-1}\|\big(\|G_j(z_0;n)-G_0(z_0;n)\|+|n-\|q_0\|_2^2|\big).
	\]
	Choose \(r\) such that \(\|A^{-1}\|\|DG_0(z)-DG_0(z_0)\|\le\frac14\) on
	\(\bar B_r(z_0)\), and then \(\delta\) and \(j_0\) such that \(\|DS_{j,n}\|\le\frac12\)
	on \(\bar B_r(z_0)\) and \(\|S_{j,n}(z_0)-z_0\|\le\frac r2\). Then \(S_{j,n}\) is a
	contraction of \(\bar B_r(z_0)\), and its unique fixed point is the unique zero of
	\(G_j(\cdot;n)\) in \(\bar B_r(z_0)\).
\end{proof}

\subsection{The three limiting regimes}

Recall \(\tau_\ep\) from \eqref{r-eq:tau}; in particular \(\tau_\ep\le\tau_0\).

\begin{lemma}[Resolvents]\label{r-lem:resolvent}
	Let \(K\subset(0,\infty)\) be compact. For \(\Omega\in K\) and \(0\le\ep\le1\),
	\(\|(\tau_\ep+\Omega)^{-1}\|_{L^2\to H^1}\le C\) and
	\(\|(\tau_\ep+\Omega)^{-1}-(\tau_0+\Omega)^{-1}\|_{L^2\to H^1}\le C\ep\). Moreover,
	\(\tau_\ep(\xi)\ge(|\xi|-1)/(1+\sqrt2)\), and if \(\ep\Lambda\le1\), then
	\(\tau_\ep(\xi)\ge\Lambda|\xi|/(1+\sqrt2)\) for \(|\xi|\ge\Lambda\) and
	\(\tau_\ep(\xi)\ge|\xi|^2/(\sqrt{1+\ep^2\Lambda^2}+1)\) for \(|\xi|\le\Lambda\).
\end{lemma}

\begin{proof}
	For \(\ep|\xi|\le1\), \(\tau_\ep\ge|\xi|^2/(1+\sqrt2)\); for \(\ep|\xi|\ge1\),
	\(\tau_\ep\ge|\xi|/((1+\sqrt2)\ep)\). This gives the lower bounds and the uniform
	bound. The operator norm of the difference is the supremum of
	\(\langle\xi\rangle(\tau_0-\tau_\ep)/((\tau_\ep+\Omega)(\tau_0+\Omega))\). For
	\(\ep|\xi|\le1\), \(\tau_0-\tau_\ep\le\frac18\ep^2|\xi|^4\), and the quotient is at
	most \(C\ep^2\langle\xi\rangle\le C\ep\). For \(\ep|\xi|\ge1\) it is at most
	\(C\langle\xi\rangle\,\ep|\xi|^{-1}\le C\ep\).
\end{proof}

We rescale a function \(Q\) of mass \(N\) according to its regime.
\begin{enumerate}[(I)]
\item \emph{Nonrelativistic Yukawa regime}, \(N/\nu\to n\in(0,\infty)\):
\(Q(x)=\nu^2q(\nu x)\). Then \(\|q\|_2^2=N/\nu\), and
\begin{equation}\label{r-eq:regime-I}
	\Er_\nu(Q)
	=
	\nu^3\Big(\frac12\langle q,\tau_\nu q\rangle-\frac14D_1(q)\Big).
\end{equation}
\item \emph{Choquard regime}, \(N\to0\) and \(N/\nu\to\infty\):
\(Q(x)=N^2q(Nx)\). Then \(\|q\|_2^2=1\), and
\begin{equation}\label{r-eq:regime-II}
	\Er_\nu(Q)
	=
	N^3\Big(\frac12\langle q,\tau_Nq\rangle-\frac14D_{\nu/N}(q)\Big).
\end{equation}
\item \emph{Newtonian regime}, \(N\to\bar N\in(0,N_*)\): no rescaling.
\end{enumerate}
The identities \eqref{r-eq:regime-I} and \eqref{r-eq:regime-II} follow from
\(T(\ep\xi)=\ep^2\tau_\ep(\xi)\) and \(D_\mu(\la^2q(\la\,\cdot))=\la^3D_{\mu/\la}(q)\).
In regimes (I) and (II), \eqref{r-eq:EL} becomes \(\Phi_{\tau,W}(\Omega,q)=0\) with
\((\tau,W,\Omega)=(\tau_\nu,Y_1,\omega/\nu^2)\) and
\((\tau_N,Y_{\nu/N},\omega/N^2)\), respectively, and the linearized operators are
unitarily equivalent to \(\nu^2L_+^{\tau,W}\) and \(N^2L_+^{\tau,W}\). In regime (III),
\((\tau,W,\Omega)=(T,Y_\nu,\omega)\).

The limiting problems are the following. In each case \(q_0\) is the positive
radial minimizer, \(\Omega_0\) its multiplier, \(L_+^0\) the linearized operator,
and \(N(\Omega)\) the mass along the local branch of positive solutions through
\(q_0\), so that \(\langle(L_+^0)^{-1}q_0,q_0\rangle=-\frac12N'(\Omega_0)\).
\begin{enumerate}[(I)]
\item \(e^{\rm I}(n):=\inf\{\frac14\|\nabla q\|_2^2-\frac14D_1(q):\|q\|_2^2=n\}\) for \(n>0\),
and \(n_c^{\rm I}:=\|R\|_2^2/(8\pi)\). With \(q=w/\sqrt2\) this is \(\frac14\) times the
energy \(\cE_1(w)\) of \eqref{eq:functional} at mass \(2n\), and
the frequency is halved; the threshold mass of Theorem \ref{thm:sharp} for \(\mu=1\) is
\(N_c(1)=2n_c^{\rm I}\). By Theorems \ref{thm:sharp}, \ref{thm:main} and \ref{thm:structure}(b), for
\(n\ge n_c^{\rm I}\) we have \(e^{\rm I}(n)\le0\), \(q_0\) is unique, \(L_+^0\) is invertible
on \(L^2_\rad\), \(\Omega_0\ge n/(2n_c^{\rm I})\), and \(N'(\Omega_0)>0\). For
\(n=n_c^{\rm I}\), \(e^{\rm I}(n)=0\), \(q_0=P_1/\sqrt2=(8\pi)^{-1/2}R\) and
\(\Omega_0=\frac12\).
\item \(e^{\rm II}:=\inf\{\frac14\|\nabla q\|_2^2-\frac14D_0(q):\|q\|_2^2=1\}<0\), the
Choquard problem. Here \(q_0\) is unique \cite{L-1977}, \(L_+^0\) is invertible on
\(L^2_\rad\) \cite{L-2009}, and \(N(\Omega)=N(1)\Omega^{1/2}\).
\item \(\er_0(\bar N)<0\), the Newtonian boson star with \(0<\bar N<N_*\). Here \(q_0\) is
unique and \(L_+^0\) is invertible on \(L^2_\rad\) \cite[Theorem 1.2]{CGZ-2026}. By
Lemma \ref{r-lem:action} and \cite[Propositions 3.1 and 3.2]{CGZ-2026}, \(L_+^0\) is
coercive on \(\{h:\langle h,q_0\rangle=0\}\). If
\(\langle(L_+^0)^{-1}q_0,q_0\rangle=0\), then \(h_0:=(L_+^0)^{-1}q_0\) would satisfy
\(\langle h_0,q_0\rangle=0\) and \(\langle L_+^0h_0,h_0\rangle=0\), which is impossible.
Hence \(N'(\Omega_0)\ne0\).
\end{enumerate}

\begin{lemma}[Convergence of minimizers]\label{r-lem:limits}
	Let \(0<N_2<N_*\), \(\nu_j\to0\) and \(N_j\in[\Ncr(\nu_j),N_2]\), and let \(Q_j\) be
	minimizers of \(\er_{\nu_j}(N_j)\), positive, radial and nonincreasing, with
	multipliers \(\omega_j\). After passing to a subsequence, one of the regimes
	(I)--(III) occurs, with \(n\ge n_c^{\rm I}\) in (I), the rescaled functions \(q_j\)
	converge in \(H^1\) to \(q_0\), and the rescaled multipliers converge to
	\(\Omega_0\).
\end{lemma}

\begin{proof}
	Since \(\Ncr(\nu_j)/\nu_j\to n_c^{\rm I}\) by \eqref{r-eq:Nc-asymp}, every sequence has a
	subsequence in one of the three regimes: either \(N_j\to\bar N\in(0,N_2]\), or
	\(N_j\to0\) and \(N_j/\nu_j\) has a limit \(n\in[n_c^{\rm I},\infty]\).

	\emph{Regime (I).} Let \(n_j:=N_j/\nu_j\to n\ge n_c^{\rm I}\). The rescaled \(q_j\) minimize
	\(\cE^{(j)}(q):=\frac12\langle q,\tau_{\nu_j}q\rangle-\frac14D_1(q)\) at mass \(n_j\).
	Since \(\tau_{\nu_j}\le\tau_0\), \(e^{(j)}(n_j)\le e^{\rm I}(n_j)\to e^{\rm I}(n)\); here
	\(e^{\rm I}\) is concave, hence continuous. Conversely, fix \(\eta\in(0,1]\) and
	\(\Lambda\ge1\), split \(q=q_<+q_>\) at \(|\xi|=\Lambda\), and let \(j\) be so large
	that \(\nu_j\Lambda\le1\). By Lemmas \ref{r-lem:resolvent} and
	\ref{r-lem:interaction},
	\[
	\frac{(1+\eta^{-1})^3}4D_1(q_>)
	\le
	\frac{(1+\eta^{-1})^3(1+\sqrt2)n_j}{2N_*\Lambda}\langle q_>,\tau_{\nu_j}q_>\rangle
	\le
	\frac14\langle q_>,\tau_{\nu_j}q_>\rangle
	\]
	for \(\Lambda\ge\Lambda_0(\eta,n)\), and
	\(\tau_{\nu_j}\ge|\xi|^2/(2(1+\gamma_j))\) on \(\{|\xi|\le\Lambda\}\), with
	\(\gamma_j:=\frac12(\sqrt{1+\nu_j^2\Lambda^2}-1)\to0\). Hence
	\begin{equation}\label{r-eq:split-I}
		\cE^{(j)}(q)
		\ge
		(1+\eta)^3\Big(\frac{\kappa_j}{4}\|\nabla q_<\|_2^2-\frac14D_1(q_<)\Big)
		+
		\frac14\langle q_>,\tau_{\nu_j}q_>\rangle,
		\qquad
		\kappa_j:=\frac{1}{(1+\gamma_j)(1+\eta)^3}.
	\end{equation}
	If \(\frac\kappa4\|\nabla q\|_2^2\le\frac14D_1(q)\), \(\kappa\ge\frac12\) and
	\(\|q\|_2^2\le2n\), then \(\|\nabla q\|_2\le C(n)\), since
	\(D_1(q)\le C\|q\|_2^3\|\nabla q\|_2\). As \(e^{\rm I}\) is nonincreasing, the
	bracket in \eqref{r-eq:split-I} is at least
	\(e^{\rm I}(n_j)-C(n)(1-\kappa_j)\). Letting \(j\to\infty\) and then \(\eta\to0\), we
	get \(e^{(j)}(n_j)\to e^{\rm I}(n)\).

	By \eqref{r-eq:split-I} and \(e^{(j)}(n_j)\le0\), \(\|\nabla q_{j,<}\|_2\) and
	\(\langle q_{j,>},\tau_{\nu_j}q_{j,>}\rangle\) are bounded, so \((q_j)\) is bounded in
	\(H^{1/2}\) by Lemma \ref{r-lem:resolvent}. The \(q_j\) are radial and
	nonincreasing; after passing to a subsequence, \(q_j\rightharpoonup q\) in
	\(H^{1/2}\) and \(q_j\to q\) in \(L^{12/5}\). For fixed \(\Lambda\),
	\(\frac12\langle q_j,\tau_{\nu_j}q_j\rangle\ge\frac{1}{4(1+\gamma_j)}\|\nabla q_{j,<}\|_2^2\)
	and \(q_{j,<}\rightharpoonup q_<\) in \(H^1\). Letting \(j\to\infty\) and then
	\(\Lambda\to\infty\), we get \(q\in H^1\) and
	\[
	\cE^{\rm I}(q)
	:=
	\frac14\|\nabla q\|_2^2-\frac14D_1(q)
	\le
	\liminf_{j\to\infty}\cE^{(j)}(q_j)
	=
	e^{\rm I}(n)
	\le
	0 .
	\]
	Since \(\cE^{(j)}(q_j)\le0\), Lemma \ref{r-lem:nonvanishing} with \(\ep=\nu_j\) and \(\mu=1\)
	gives \(D_1(q_j)\ge c(2n,1)\), so \(D_1(q)>0\) and \(q\ne0\). Let
	\(M:=\|q\|_2^2\le n\). Since \(e^{\rm I}\) is nonincreasing,
	\(\cE^{\rm I}(q)\le e^{\rm I}(n)\le e^{\rm I}(M)\le\cE^{\rm I}(q)\), so \(q\) is a minimizer
	of \(e^{\rm I}(M)\) and \(e^{\rm I}(M)=e^{\rm I}(n)\). If \(M<n\), then for \(t=n/M\),
	\[
	e^{\rm I}(n)
	\le
	\cE^{\rm I}(\sqrt t\,q)
	=
	t\,\cE^{\rm I}(q)-\frac{t^2-t}4D_1(q)
	<
	t\,e^{\rm I}(n)
	\le
	e^{\rm I}(n),
	\]
	a contradiction. Hence \(\|q\|_2^2=n\), \(q=q_0\), \(q_j\to q_0\) in
	\(L^2\cap L^{12/5}\), and
	\(\frac12\langle q_j,\tau_{\nu_j}q_j\rangle\to\frac14\|\nabla q_0\|_2^2\). From
	\(\Omega_jn_j=D_1(q_j)-\langle q_j,\tau_{\nu_j}q_j\rangle\) we get
	\(\Omega_j\to\Omega_0\). By the Hardy--Littlewood--Sobolev inequality,
	\(\|(Y_1*(q_j^2-q_0^2))q_j\|_2\le\|Y_0*|q_j^2-q_0^2|\|_6\|q_j\|_3\to0\), so
	\((Y_1*q_j^2)q_j\to(Y_1*q_0^2)q_0\) in \(L^2\). Writing
	\(q_j=(\tau_{\nu_j}+\Omega_j)^{-1}[(Y_1*q_j^2)q_j]\) and using Lemma
	\ref{r-lem:resolvent}, we obtain \(q_j\to q_0\) in \(H^1\).

	\emph{Regime (II).} The same argument applies to \eqref{r-eq:regime-II}, with
	\(\tau_{N_j}\) in place of \(\tau_{\nu_j}\), mass \(1\), and
	\(D_{\nu_j/N_j}\le D_0\le D_{\nu_j/N_j}+\nu_j/N_j\) at mass one, by Lemma
	\ref{r-lem:interaction}(a).

	\emph{Regime (III).} By Lemma \ref{r-lem:interaction}(a),
	\(|\Er_{\nu}(u)-\Er_0(u)|\le\nu\|u\|_2^4/4\), so
	\(\er_{\nu_j}(N_j)\to \er_0(\bar N)\). The functions \(\sqrt{\bar N/N_j}\,Q_j\) form a
	radial nonincreasing minimizing sequence for \(\er_0(\bar N)<0\), and, as in the
	proof of Theorem \ref{r-thm:A}(c), they converge in \(L^2\cap L^{12/5}\) to a radial
	minimizer, which is \(q_0\) by \cite[Theorem 1.2]{CGZ-2026}. The convergence of
	\(\omega_j\) and the \(H^1\) convergence follow as in regime (I), with
	\((T+\omega)^{-1}:L^2\to H^1\).
\end{proof}

\subsection{The lower part of the window}

\begin{proposition}[The lower part of the window]\label{r-prop:lower}
	Let \(0<N_2<N_*\). There is \(\nu_0(N_2)>0\) such that, for every
	\(\nu\in(0,\nu_0(N_2))\), \(\Ncr(\nu)<N_2\) and the following assertions hold for every
	\(N\in[\Ncr(\nu),N_2]\).
	\begin{enumerate}[(a)]
	\item Up to translations and multiplication by a constant phase, \(\er_\nu(N)\) has
	exactly one minimizer \(Q_{\nu,N}\). It is positive, radial and nonincreasing.
	\item \(\ker L_+=\spn\{\partial_1Q_{\nu,N},\partial_2Q_{\nu,N},\partial_3Q_{\nu,N}\}\) and
	\(\ker L_-=\spn\{Q_{\nu,N}\}\).
	\end{enumerate}
	Moreover, if \(\omega_c(\nu)\) denotes the multiplier of \(Q_{\nu,\Ncr(\nu)}\), then, as
	\(\nu\to0\), \(\nu^{-2}\omega_c(\nu)\to\frac12\) and
	\(\nu^{-2}Q_{\nu,\Ncr(\nu)}(\nu^{-1}\,\cdot)\to(8\pi)^{-1/2}R\) in \(H^1\).
\end{proposition}

\begin{proof}[Proof of Proposition \ref{r-prop:lower}(a)]
	By \eqref{r-eq:Nc-bounds}, \(\Ncr(\nu)<N_2\) for small \(\nu\), and minimizers exist by
	Theorem \ref{r-thm:A}(c). Suppose that uniqueness fails. Then there are
	\(\nu_j\to0\), \(N_j\in[\Ncr(\nu_j),N_2]\), and two distinct minimizers
	\(Q_j^1,Q_j^2\) of \(\er_{\nu_j}(N_j)\), positive, radial about the origin and
	nonincreasing. Both sequences are rescaled in the same way. By Lemma
	\ref{r-lem:limits}, after passing to a subsequence, both rescaled sequences
	converge in \(H^1\) to the same \(q_0\), with multipliers converging to
	\(\Omega_0\). The hypotheses of Lemma \ref{r-lem:IFT} hold: the properties of
	\(L_+^0\) were listed above, and the convergence of resolvents and kernels follows
	from Lemmas \ref{r-lem:resolvent} and \ref{r-lem:interaction}(a), with
	\(W_j=W_0=Y_1\) in (I), \(\|Y_{\nu_j/N_j}-Y_0\|_\infty\le\nu_j/N_j\) in (II), and
	\(\|Y_{\nu_j}-Y_0\|_\infty\le\nu_j\) in (III). The rescaled masses are \(n_j\to n\),
	\(1\), and \(N_j\to\bar N\). For large \(j\), both rescaled minimizers solve the
	constrained system in the neighborhood given by Lemma \ref{r-lem:IFT}. Hence they
	coincide, a contradiction.
\end{proof}

\begin{proof}[Proof of Proposition \ref{r-prop:lower}(b)]
	\(Q=Q_{\nu,N}\) is a positive radial nonincreasing solution of \eqref{r-eq:EL}, and
	after the scaling leading to \eqref{r-eq:freq} it is a solution of the type
	considered in Section \ref{r-sec:C}. By Proposition \ref{r-prop:nonradial},
	\(\ker L_+=\spn\{\partial_jQ\}\oplus\ker(L_+|_{L^2_\rad})\). Suppose that the radial
	kernel is nontrivial for a sequence \(\nu_j\to0\), \(N_j\in[\Ncr(\nu_j),N_2]\). Along
	a subsequence as in Lemma \ref{r-lem:limits}, the rescaled radial operators
	\(L_+^{(j)}\) converge to \(L_+^0\) in the norm resolvent sense: the kinetic parts
	by Lemma \ref{r-lem:resolvent}, the potentials \(W_j*q_j^2\) in \(L^\infty\), and the
	operators \(q_j\,W_j*(q_j\,\cdot)\) in operator norm, by
	\(\|f\,W*(gh)\|_2\le2\|f\|_2\|\nabla g\|_2\|h\|_2\). Since \(L_+^0\) is invertible on
	\(L^2_\rad\), so is \(L_+^{(j)}\) for large \(j\), a contradiction. Finally,
	\(L_-\ge0\) has the positive eigenfunction \(Q\) at the bottom of its spectrum,
	which is therefore a simple eigenvalue, so \(\ker L_-=\spn\{Q\}\).
\end{proof}

\begin{proof}[Proof of the asymptotics in Proposition \ref{r-prop:lower}]
	Let \(\nu_j\to0\) and \(N_j:=\Ncr(\nu_j)\). By \eqref{r-eq:Nc-bounds} and
	\eqref{r-eq:Nc-asymp}, \(N_j\to0\) and \(N_j/\nu_j\to n_c^{\rm I}\), so every subsequence
	has a further subsequence in regime (I) with \(n=n_c^{\rm I}\). Along it, Lemma
	\ref{r-lem:limits} gives
	\(\nu_j^{-2}Q_{\nu_j,N_j}(\nu_j^{-1}\,\cdot)\to(8\pi)^{-1/2}R\) in \(H^1\) and
	\(\nu_j^{-2}\omega_c(\nu_j)\to\Omega_0=\frac12\).
\end{proof}

\section{The frequency problem for screened boson stars}\label{r-sec:C}

Throughout this section \(Q>0\) is a radial nonincreasing solution of
\eqref{r-eq:freq}, \(f(r):=rQ(r)\), \(V=Y_\mu*Q^2\) and \(E=e^{-\mu|\cdot|}*Q^2\). The
operators
\[
L_-:=\sqrt{-\Delta+m^2}-m+1-V,
\qquad
L_+:=L_--2\mathcal K,
\qquad
\mathcal Kh:=Q\,\big(Y_\mu*(Qh)\big),
\]
are self-adjoint on \(L^2(\mathbb R^3;\mathbb R)\) with form domain \(H^{1/2}\), and
\(\sigma_{\rm ess}(L_\pm)=[1,\infty)\), \(L_-\ge0\), \(\ker L_-=\spn\{Q\}\). The proof
of \cite[Lemma 2.2]{CGZ-2026}, and the regularity and decay properties listed in
\cite[Section 2.1]{CGZ-2026}, carry over because \(0\le Y_\mu\le Y_0\). Since \(Q\)
is nonincreasing and \(Y_\mu\) and \(e^{-\mu|x|}\) are radially decreasing, \(V\) is
strictly decreasing and \(E\) is nonincreasing.

\subsection{The screened dilation identity}

\begin{lemma}[Dilation identity]\label{r-lem:dilation}
	Let \(\Lambda Q:=\frac32Q+x\cdot\nabla Q\). Then
	\begin{equation}\label{r-eq:dilation}
		L_+\Lambda Q
		=
		(m-1)Q-m^2\mathcal R_mQ-\mu EQ .
	\end{equation}
\end{lemma}

\begin{proof}
	For \(Q_t(x):=t^{3/2}Q(tx)\), functional calculus gives
	\(\sqrt{-\Delta+t^2m^2}\,Q_t=t^{5/2}\big(\sqrt{-\Delta+m^2}\,Q\big)(t\,\cdot)\), and
	\(Y_{t\mu}*Q_t^2=t\,(Y_\mu*Q^2)(t\,\cdot)\). Hence
	\[
	\Big(\sqrt{-\Delta+t^2m^2}+t(1-m)\Big)Q_t
	=
	\big(Y_{t\mu}*Q_t^2\big)Q_t .
	\]
	We differentiate at \(t=1\). Since
	\(\partial_t\sqrt{-\Delta+t^2m^2}|_{t=1}=m^2\mathcal R_m\),
	\(\partial_tQ_t|_{t=1}=\Lambda Q\) and \(\partial_tY_{t\mu}|_{t=1}=-\mu e^{-\mu|x|}\),
	\[
	m^2\mathcal R_mQ+(1-m)Q+\Big(\sqrt{-\Delta+m^2}-m+1\Big)\Lambda Q
	=
	V\Lambda Q+2\mathcal K\Lambda Q-\mu EQ,
	\]
	which is \eqref{r-eq:dilation}. The differentiation is justified in \(L^2\) as in
	\cite[Lemma 2.3]{CGZ-2026}.
\end{proof}

For \(\mu=0\), \eqref{r-eq:dilation} is \cite[(2.9)]{CGZ-2026}.

\subsection{The nonradial sectors}

In the half-line variable, radial functions \(h(r)/r\) correspond to
\(h\in L^2(0,\infty)\). Let
\[
\kappa_\mu(r,t)
:=
\frac{\sinh(\mu\min\{r,t\})\,e^{-\mu\max\{r,t\}}}{\mu\,rt},
\qquad
\kappa_0(r,t)=\frac1{\max\{r,t\}}.
\]
Newton's theorem for the Yukawa kernel gives
\[
V(r)
=
4\pi\int_0^\infty\kappa_\mu(r,t)f(t)^2\,dt,
\qquad
(\mathcal Kh)(r)
=
4\pi f(r)\int_0^\infty\kappa_\mu(r,t)f(t)h(t)\,dt,
\]
and \(rt\,\kappa_\mu(r,t)\) is the Green function of \(-\partial_r^2+\mu^2\) on
\((0,\infty)\) with Dirichlet condition at \(0\).

For \(\ell\ge0\), let \(L_{+,\ell}\) be the restriction of \(L_+\) to functions
\(\frac{h(r)}rY(\frac x{|x|})\), where \(Y\) is a spherical harmonic of degree \(\ell\).
Then
\[
L_{+,\ell}
=
\sqrt{B_\ell+m^2}-m+1-V-2\mathcal K_\ell,
\qquad
B_\ell:=-\partial_r^2+\frac{\ell(\ell+1)}{r^2},
\]
where \(\mathcal K_\ell\) has the kernel \(4\pi f(r)\kappa_{\mu,\ell}(r,t)f(t)\), and
\(rt\,\kappa_{\mu,\ell}(r,t)=G_\ell(r,t)\) is the Green function of \(B_\ell+\mu^2\) on
\((0,\infty)\) with Dirichlet condition at \(0\); \(\kappa_{\mu,0}=\kappa_\mu\).

\begin{lemma}[Sectors]\label{r-lem:sectors}
	For \(\ell\ge0\), \(0<\kappa_{\mu,\ell+1}<\kappa_{\mu,\ell}\) on \((0,\infty)^2\),
	\(\mathcal K_{\ell+1}\le\mathcal K_\ell\) and
	\(\sqrt{B_{\ell+1}+m^2}\ge\sqrt{B_\ell+m^2}\) in the sense of forms. Consequently
	\(L_{+,\ell+1}\ge L_{+,\ell}\). The semigroup generated by \(-L_{+,\ell}\) is
	positivity improving.
\end{lemma}

\begin{proof}
	The resolvent identity gives
	\(G_\ell-G_{\ell+1}=G_{\ell+1}\,\frac{2(\ell+1)}{r^2}\,G_\ell\), which has a strictly
	positive kernel since the \(G_\ell\) do; as operators, \(G_\ell\ge G_{\ell+1}\),
	because \(B_\ell\le B_{\ell+1}\) and inversion is operator monotone decreasing.
	Since \(\mathcal K_\ell=4\pi MG_\ell M\), with \(M\) the multiplication by \(f/r\), the
	first claims follow; the square root is operator monotone. The heat kernel of
	\(B_\ell\) is strictly positive, \(e^{-t\sqrt{B_\ell+m^2}}\) is subordinate to it,
	and \(V+2\mathcal K_\ell\) is bounded with nonnegative kernel. This gives the last
	claim, as in \cite[Lemma 2.21]{CGZ-2026}.
\end{proof}

\begin{proposition}[Nonradial sectors]\label{r-prop:nonradial}
	Let \(Q>0\) be a radial nonincreasing solution of \eqref{r-eq:freq}. Then
	\(L_{+,1}\ge0\), \(\ker L_{+,1}=\spn\{f/r-f'\}\), and \(L_{+,\ell}>0\) for
	\(\ell\ge2\). Hence
	\(\ker L_+=\spn\{\partial_1Q,\partial_2Q,\partial_3Q\}\oplus\ker(L_+|_{L^2_\rad})\).
\end{proposition}

\begin{proof}
	Since \(\partial_jQ=Q'(r)\frac{x_j}r\), the function \(q_1:=-rQ'=f/r-f'\) lies in
	\(\ker L_{+,1}\), and \(q_1\ge0\), \(q_1\ne0\). By Lemma \ref{r-lem:sectors} and
	\(\sigma_{\rm ess}(L_{+,\ell})=[1,\infty)\), if \(\inf\sigma(L_{+,\ell})<1\), it is a
	simple eigenvalue with a positive eigenfunction. For \(\ell=1\), a negative
	lowest eigenvalue would have a positive eigenfunction orthogonal to \(q_1\), which
	is impossible. Hence \(L_{+,1}\ge0\) and \(\ker L_{+,1}=\spn\{q_1\}\). For \(\ell\ge2\),
	if \(\inf\sigma(L_{+,\ell})\le0\), let \(h_\ell>0\) be the corresponding eigenfunction.
	By Lemma \ref{r-lem:sectors},
	\[
	0
	\ge
	\langle L_{+,\ell}h_\ell,h_\ell\rangle
	\ge
	\langle L_{+,1}h_\ell,h_\ell\rangle
	+
	8\pi\iint\big(\kappa_{\mu,1}-\kappa_{\mu,\ell}\big)(r,t)f(r)h_\ell(r)f(t)h_\ell(t)\,dr\,dt
	>
	0,
	\]
	a contradiction.
\end{proof}

\subsection{Compactness and continuation}

\begin{lemma}[Compactness]\label{r-lem:compact-C}
	Let \((m_j,\mu_j)\to(m_*,\mu_*)\) in \([0,\infty)^2\), and let \(Q_j\) be positive
	radial solutions of \eqref{r-eq:freq} with parameters \((m_j,\mu_j)\) and
	\(\sup_j\mathcal I_{m_j,\mu_j}(Q_j)<\infty\). After passing to a subsequence,
	\(Q_j\to Q_*\) in \(H^1\), where \(Q_*>0\) is a radial solution with parameters
	\((m_*,\mu_*)\). If \(Q_j\in\cC(m_j,\mu_j)\), then \(Q_*\in\cC(m_*,\mu_*)\); if the \(Q_j\)
	are nonincreasing, so is \(Q_*\); if the \(Q_j\) are action ground states, so is
	\(Q_*\).
\end{lemma}

\begin{proof}
	The proof of \cite[Lemma 2.7]{CGZ-2026} applies, using \(Y_{\mu}\le Y_0\) in Kato's
	inequality and \(Y_{\mu_j}*Q_j^2\to Y_{\mu_*}*Q_*^2\) in \(L^6\), which follows from
	the Hardy--Littlewood--Sobolev inequality and dominated convergence. Pointwise
	limits of nonincreasing functions are nonincreasing. For the last claim, let
	\(c(m,\mu)\) be the ground state level. For fixed \(u\ne0\),
	\(c(m,\mu)\le\max_{t>0}\mathcal I_{m,\mu}(tu)
	=\langle u,(\sqrt{-\Delta+m^2}-m+1)u\rangle^2/(4D_\mu(u))\), which is continuous in
	\((m,\mu)\); hence \(\limsup c(m_j,\mu_j)\le c(m_*,\mu_*)\). On the other hand,
	\(c(m_j,\mu_j)=\frac14D_{\mu_j}(Q_j)\to\frac14D_{\mu_*}(Q_*)=\mathcal I_{m_*,\mu_*}(Q_*)\ge c(m_*,\mu_*)\).
\end{proof}

\begin{lemma}[Local continuation]\label{r-lem:continuation}
	Let \(Q\in\cC(m_0,\mu_0)\) have trivial radial kernel. There are \(\delta>0\) and a
	neighborhood \(U\) of \(Q\) in \(H^{1/2}_\rad\) such that, for \((m,\mu)\in[0,\infty)^2\)
	with \(|(m,\mu)-(m_0,\mu_0)|<\delta\), \eqref{r-eq:freq} has exactly one solution
	\(Q_{m,\mu}\in U\). The map \((m,\mu)\mapsto Q_{m,\mu}\) is continuous into \(H^1\),
	\(C^1\) in \(m\) for \(m>0\) and in \(\mu\) for \(\mu>0\), and
	\(Q_{m,\mu}\in\cC(m,\mu)\) has trivial radial kernel.
\end{lemma}

\begin{proof}
	The proof of \cite[Lemma 2.6]{CGZ-2026} applies to
	\(F(m,\mu,u)=u-(\sqrt{-\Delta+m^2}-m+1)^{-1}[(Y_\mu*u^2)u]\). Continuity in \(m\) is
	\cite[(2.22)]{CGZ-2026}. In \(\mu\), \(\|((Y_\mu-Y_{\mu'})*u^2)u\|_2\le|\mu-\mu'|\|u\|_2^3\),
	and \(\partial_\mu[(Y_\mu*u^2)u]=-(e^{-\mu|\cdot|}*u^2)u\) is continuous in \(\mu>0\),
	since \(\sup_{s>0}|e^{-\mu s}-e^{-\mu's}|\le|\mu-\mu'|/(e\min\{\mu,\mu'\})\).
\end{proof}

\begin{proof}[Proof of Theorem \ref{r-thm:C}(a)]
	At \(\mu=0\), the action ground state \(Q^{(m)}\) is unique and nondegenerate for
	every \(m\ge0\) \cite[Theorem 1.1]{CGZ-2026}. Suppose that the claim fails for some
	\(M\). Then there are \(m_j\in[0,M]\), \(\mu_j\to0\), and two distinct radial action
	ground states at \((m_j,\mu_j)\). Their actions are bounded, by the upper bound
	for \(c(m,\mu)\) in the proof of Lemma \ref{r-lem:compact-C}. After passing to a
	subsequence, \(m_j\to m_*\), and both sequences converge in \(H^1\) to the radial
	action ground state at \((m_*,0)\), which is \(Q^{(m_*)}\). This contradicts the local
	uniqueness in Lemma \ref{r-lem:continuation} at \(Q^{(m_*)}\). The same lemma gives
	radial nondegeneracy for small \(\mu\), and Proposition \ref{r-prop:nonradial} gives
	full nondegeneracy.
\end{proof}

\subsection{The nonrelativistic limit}

For \(m>0\) let \(\lambda_m:=\sqrt{2m}\), \(\ep_m:=\sqrt{2/m}\), and
\[
\sigma_m(\xi)
:=
\sqrt{m^2+2m|\xi|^2}-m
=
2\tau_{\ep_m}(\xi),
\]
with \(\tau_\ep\) as in \eqref{r-eq:tau}. For a radial function \(Q\) define \(q\) by
\(Q(x)=\lambda_mq(\lambda_mx)\), and let \(\tilde\mu:=\mu/\lambda_m\). Since
\((S_m-m)[h(\lambda_m\,\cdot)]=(\sigma_m(D)h)(\lambda_m\,\cdot)\) and
\(Y_\mu*Q^2=(Y_{\tilde\mu}*q^2)(\lambda_m\,\cdot)\), the function \(Q\) solves \eqref{r-eq:freq}
if and only if
\begin{equation}\label{r-eq:nr}
	\big(\sigma_m(D)+1\big)q
	=
	\big(Y_{\tilde\mu}*q^2\big)q .
\end{equation}
Moreover \(\mathcal I_{m,\mu}(Q)=\lambda_m^{-1}\mathcal J_{m,\tilde\mu}(q)\), where
\(\mathcal J_{m,\tilde\mu}(q):=\frac12\langle q,(\sigma_m+1)q\rangle-\frac14D_{\tilde\mu}(q)\), so that
action ground states correspond to each other, and \(L_+\) is unitarily equivalent to
\(\tilde L_+:=\sigma_m(D)+1-Y_{\tilde\mu}*q^2-2q\,Y_{\tilde\mu}*(q\,\cdot)\). As \(m\to\infty\),
\(\sigma_m(\xi)\to|\xi|^2\), and \eqref{r-eq:nr} becomes
\begin{equation}\label{r-eq:nr-limit}
	-\Delta q+q
	=
	\big(Y_{\mu_*}*q^2\big)q,
\end{equation}
the Euler--Lagrange equation \eqref{eq:EL} with frequency \(1\) and screening parameter \(\mu_*\), with action
\(\mathcal J_\infty(q):=\frac12(\|\nabla q\|_2^2+\|q\|_2^2)-\frac14D_{\mu_*}(q)\).

\begin{lemma}[Nonrelativistic limit]\label{r-lem:nr-limit}
	Let \(K>0\), let \(m_j\to\infty\) and \(\tilde\mu_j\in[0,K]\) with \(\tilde\mu_j\to\mu_*\), and let
	\(q_j\) be positive, radial and nonincreasing action ground states of \eqref{r-eq:nr}
	with parameters \((m_j,\tilde\mu_j)\). After passing to a subsequence, \(q_j\to q_*\) in
	\(H^1\), where \(q_*\) is a radial action ground state of \eqref{r-eq:nr-limit}.
\end{lemma}

\begin{proof}
	Write \(\sigma_j:=\sigma_{m_j}\) and \(\mathcal J_j:=\mathcal J_{m_j,\tilde\mu_j}\), and let \(c_j\) and
	\(c_\infty\) be the ground state levels of \(\mathcal J_j\) and \(\mathcal J_\infty\). By
	Lemma \ref{r-lem:resolvent}, for \(m_j\ge2\),
	\[
	\frac{2(|\xi|-1)}{1+\sqrt2}
	\le
	\sigma_j(\xi)
	\le
	|\xi|^2,
	\]
	and \(\sigma_j\to|\xi|^2\) locally uniformly.

	\emph{Bounds.} On the Nehari manifold,
	\(\mathcal J_j(q)=\frac14D_{\tilde\mu_j}(q)=\frac14\langle q,(\sigma_j+1)q\rangle\). For fixed
	\(u\in H^1\setminus\{0\}\),
	\[
	c_j
	\le
	\max_{t>0}\mathcal J_j(tu)
	=
	\frac{\langle u,(\sigma_j+1)u\rangle^2}{4D_{\tilde\mu_j}(u)}
	\le
	\frac{\langle u,(-\Delta+1)u\rangle^2}{4D_K(u)},
	\]
	and \(D_{\tilde\mu_j}(q)\le D_0(q)\le C\langle q,(\sigma_j+1)q\rangle^2\) by the
	Hardy--Littlewood--Sobolev and Sobolev inequalities. Hence
	\(\langle q_j,(\sigma_j+1)q_j\rangle=4c_j\) is bounded from above and from below by
	positive constants, and \((q_j)\) is bounded in \(H^{1/2}\). After passing to a
	subsequence, \(q_j\rightharpoonup q_*\) in \(H^{1/2}\) and \(q_j\to q_*\) in \(L^{12/5}\), and
	\(D_{\tilde\mu_j}(q_j)\to D_{\mu_*}(q_*)\) by Lemma \ref{r-lem:interaction}(a).

	\emph{Identification of the limit.} For \(\Lambda>0\), since \(\sigma_j\to|\xi|^2\) uniformly
	on \(\{|\xi|\le\Lambda\}\),
	\[
	\int_{|\xi|\le\Lambda}\big(|\xi|^2+1\big)|\hat q_*|^2\,d\xi
	\le
	\liminf_{j\to\infty}\big\langle q_j,(\sigma_j+1)q_j\big\rangle .
	\]
	Hence \(q_*\in H^1\) and
	\(\langle q_*,(-\Delta+1)q_*\rangle\le\lim_jD_{\tilde\mu_j}(q_j)=D_{\mu_*}(q_*)\). In particular
	\(q_*\ne0\), and \(t^2:=\langle q_*,(-\Delta+1)q_*\rangle/D_{\mu_*}(q_*)\le1\). Testing \(c_j\)
	with a ground state of \(\mathcal J_\infty\) and using dominated convergence, we get
	\(\limsup_jc_j\le c_\infty\). Since \(tq_*\) lies on the Nehari manifold of \(\mathcal J_\infty\),
	\[
	c_\infty
	\le
	\mathcal J_\infty(tq_*)
	=
	\frac{t^4}4D_{\mu_*}(q_*)
	\le
	\frac14D_{\mu_*}(q_*)
	=
	\lim_{j\to\infty}c_j
	\le
	c_\infty .
	\]
	Thus \(t=1\), \(q_*\) is a radial action ground state of \(\mathcal J_\infty\), and
	\(\langle q_j,(\sigma_j+1)q_j\rangle\to\langle q_*,(-\Delta+1)q_*\rangle\). Both
	\(\langle q_j,\sigma_jq_j\rangle\) and \(\|q_j\|_2^2\) are lower semicontinuous in the above
	sense, so each of them converges, and \(q_j\to q_*\) in \(L^2\).

	\emph{Convergence in \(H^1\).} By the Hardy--Littlewood--Sobolev inequality and Lemma
	\ref{r-lem:interaction}(a), \((Y_{\tilde\mu_j}*q_j^2)q_j\to(Y_{\mu_*}*q_*^2)q_*\) in \(L^2\). By
	Lemma \ref{r-lem:resolvent}, \((\sigma_j+1)^{-1}=\frac12(\tau_{\ep_{m_j}}+\frac12)^{-1}\) converges to
	\((-\Delta+1)^{-1}\) in the norm of bounded operators from \(L^2\) to \(H^1\). Writing
	\(q_j=(\sigma_j+1)^{-1}[(Y_{\tilde\mu_j}*q_j^2)q_j]\), we obtain \(q_j\to q_*\) in \(H^1\).
\end{proof}

\begin{proof}[Proof of Theorem \ref{r-thm:C}(b)]
	For \(\mu_*\ge0\) let \(q^{(\mu_*)}\) be a radial action ground state of \eqref{r-eq:nr-limit}.
	For \(\mu_*>0\), \eqref{r-eq:nr-limit} has, up to translations, exactly one positive
	solution, and it is nondegenerate \cite{CW-2026} (Theorem \ref{thm:CW}). For
	\(0<\mu_*\le1\), the same conclusion within positive radial solutions of radial Morse
	index one, which suffices here, is Theorem \ref{thm:freq}, whose proof does not
	use \cite{CW-2026}. For \(\mu_*=0\), \eqref{r-eq:nr-limit} is the Choquard equation, whose
	radial action ground state is unique \cite{L-1977} and nondegenerate \cite{L-2009}. In
	each case \(q^{(\mu_*)}\) is unique, and
	\[
	L_+^*
	:=
	-\Delta+1-Y_{\mu_*}*\big(q^{(\mu_*)}\big)^2-2q^{(\mu_*)}\,Y_{\mu_*}*\big(q^{(\mu_*)}\,\cdot\big)
	\]
	is invertible on \(L^2_\rad\).

	By the argument in the proof of Theorem \ref{r-thm:A}(c), every action ground state is,
	up to translations and phase, positive, radial and nonincreasing. Suppose that the
	uniqueness assertion fails. Then there are \(m_j\to\infty\),
	\(\tilde\mu_j\in[0,K]\), and two distinct positive radial nonincreasing action ground
	states \(q_j^1,q_j^2\) of \eqref{r-eq:nr} with parameters \((m_j,\tilde\mu_j)\). After passing
	to a subsequence, \(\tilde\mu_j\to\mu_*\), and by Lemma \ref{r-lem:nr-limit} both sequences
	converge in \(H^1\) to \(q^{(\mu_*)}\). The maps
	\[
	F_j(q)
	:=
	q-(\sigma_j+1)^{-1}\big[(Y_{\tilde\mu_j}*q^2)q\big],
	\qquad
	F_\infty(q)
	:=
	q-(-\Delta+1)^{-1}\big[(Y_{\mu_*}*q^2)q\big],
	\]
	on \(H^1_\rad\) satisfy \(F_j\to F_\infty\) and \(DF_j\to DF_\infty\) uniformly on bounded sets,
	by Lemma \ref{r-lem:resolvent} and \(\|Y_{\tilde\mu_j}-Y_{\mu_*}\|_\infty\le|\tilde\mu_j-\mu_*|\),
	and \(DF_\infty(q^{(\mu_*)})=(-\Delta+1)^{-1}L_+^*\) is an isomorphism of \(H^1_\rad\). The
	contraction argument in the proof of Lemma \ref{r-lem:IFT}, without the constraint,
	shows that for large \(j\) the map \(F_j\) has exactly one zero in a fixed neighborhood of
	\(q^{(\mu_*)}\). This is a contradiction.

	For the nondegeneracy, the operators \(\tilde L_+\) at \(q_j\) converge to \(L_+^*\) in the norm
	resolvent sense on \(L^2_\rad\), as in the proof of Proposition \ref{r-prop:lower}(b), so the radial
	kernel is trivial for large \(m\). Proposition \ref{r-prop:nonradial} gives the
	nonradial sectors.
\end{proof}

\begin{proof}[Proof of Corollary \ref{r-cor:small-nu}]
	By the scaling \(Q(x)=\omega^{3/2}q(\omega x)\), action ground states of \eqref{r-eq:EL} correspond
	to action ground states of \eqref{r-eq:freq} with \(m=1/\omega\) and \(\mu=\nu/\omega\), and the
	linearized operators are unitarily equivalent up to the factor \(\omega\). The condition
	\(\mu\le K\sqrt{2m}\) is equivalent to \(\omega\ge\nu^2/(2K^2)\). Let \(M_0:=M_0(K)\) be as in
	Theorem \ref{r-thm:C}(b), and \(\nu_1(K):=\mu_0(M_0)/M_0\), with \(\mu_0\) as in Theorem
	\ref{r-thm:C}(a). If \(\nu^2/(2K^2)\le\omega\le1/M_0\), then \(m\ge M_0\), and Theorem
	\ref{r-thm:C}(b) applies. If \(\omega\ge1/M_0\), then \(m\le M_0\) and
	\(\mu=\nu/\omega\le\nu M_0\le\mu_0(M_0)\), and Theorem \ref{r-thm:C}(a) applies.
\end{proof}

\section{The mass derivative for screened boson stars}\label{r-sec:mass}

In this section \(Q>0\) is a radial nonincreasing solution of \eqref{r-eq:freq}, and
we use the notation of Section \ref{r-sec:C}. We write \(S_m:=\sqrt{-\Delta+m^2}\),
\(N:=\|Q\|_2^2\) and \(D:=\int VQ^2\,dx\).

\subsection{Integral identities}

\begin{lemma}[Nehari and Pohozaev identities]\label{r-lem:pohozaev}
	Let \(K:=\langle Q,(S_m-m)Q\rangle\), \(\varrho:=\langle Q,\mathcal R_mQ\rangle\) and
	\(F:=\int EQ^2\,dx\). Then
	\[
	K+N=D,
	\qquad
	\big\langle Q,\big(S_m-m^2\mathcal R_m\big)Q\big\rangle
	=
	\frac{D+\mu F}2,
	\]
	and consequently
	\begin{equation}\label{r-eq:energy-id}
		\mathcal E(Q)
		=
		-\frac m2\big(N-m\varrho\big)+\frac{\mu F}4 .
	\end{equation}
	In the variables of \eqref{r-eq:EL},
	\begin{equation}\label{r-eq:energy-EL}
		\Er_\nu(Q_\omega)
		=
		-\frac12\Big(N-\big\langle Q_\omega,(-\Delta+1)^{-1/2}Q_\omega\big\rangle\Big)
		+
		\frac\nu4\iint e^{-\nu|x-y|}Q_\omega(x)^2Q_\omega(y)^2\,dx\,dy .
	\end{equation}
\end{lemma}

\begin{proof}
	The first identity is \eqref{r-eq:freq} tested with \(Q\). For the second we test
	\eqref{r-eq:freq} with \(\Lambda Q\), which is admissible by the regularity of \(Q\).
	With \(Q_t=t^{3/2}Q(t\,\cdot)\), we have \(\langle Q,\Lambda Q\rangle=0\),
	\[
	\langle S_mQ,\Lambda Q\rangle
	=
	\frac12\frac{d}{dt}\Big|_{t=1}\int\sqrt{t^2|\xi|^2+m^2}\,|\hat Q|^2\,d\xi
	=
	\frac12\big\langle Q,(S_m-m^2\mathcal R_m)Q\big\rangle,
	\]
	and, since \(D_\mu(Q_t)=tD_{\mu/t}(Q)\) and \(\partial_\mu D_\mu(Q)=-F\),
	\(\langle VQ,\Lambda Q\rangle=\frac14\frac{d}{dt}|_{t=1}D_\mu(Q_t)=\frac14(D+\mu F)\).
	The two identities give \(K=(1-2m)N+2m^2\varrho+\mu F\), and
	\(\mathcal E=\frac K2-\frac D4=\frac{K-N}4\) gives \eqref{r-eq:energy-id}.
	Finally, \eqref{r-eq:energy-EL} follows from \eqref{r-eq:energy-id} by scaling, with
	\(m=1/\omega\) and \(\mu=\nu/\omega\).
\end{proof}

\subsection{The relativistic end}

\begin{lemma}[Uniform decay]\label{r-lem:decay}
	Let \(Q>0\) be a radial nonincreasing solution of \eqref{r-eq:freq} with
	\(m,\mu\in[0,1]\) and \(\mathcal I_{m,\mu}(Q)\le I_0\). Then
	\(\|Q\|_1\le C\) and \(Q(x)\le C|x|^{-3}\), with \(C=C(I_0)\).
\end{lemma}

\begin{proof}
	The kernel \(G_m\) of \((S_m-m+1)^{-1}=\int_0^\infty e^{-t}e^{-t(S_m-m)}\,dt\) is
	positive, and \(\int G_m=1\). Hence \(\|Q\|_p\le\|VQ\|_p\) for \(1\le p\le\infty\). As
	in \cite[proof of Lemma 2.7]{CGZ-2026}, \(\|Q\|_{H^{1/2}}+\|V\|_\infty\le C\), and
	\(V(x)\le Y_0*Q^2(x)\le N/|x|\) by Newton's theorem. Since \(Q\) is radial and
	nonincreasing, \(Q(x)\le C_p\|Q\|_p|x|^{-3/p}\). With \(p=2\) we get
	\(VQ\le C|x|^{-5/2}\) for \(|x|\ge1\), so \(VQ\in L^{4/3}\), \(Q\in L^{4/3}\),
	\(Q(x)\le C|x|^{-9/4}\), \(VQ\le C|x|^{-13/4}\) for \(|x|\ge1\), \(VQ\in L^1\),
	\(Q\in L^1\), and \(Q(x)\le C|x|^{-3}\).
\end{proof}

\begin{proof}[Proof of Theorem \ref{r-thm:E}]
	Let \(\omega_0(\bar\nu):=\max\{1,\bar\nu/\mu_0(1)\}\). For \(0\le\nu\le\bar\nu\) and
	\(\omega\ge\omega_0(\bar\nu)\) let \(m=1/\omega\) and \(\mu=\nu/\omega\le\mu_0(1)\), and let \(q\) be the
	radial action ground state of \eqref{r-eq:freq}, so that
	\(Q_\omega=\omega^{3/2}q(\omega\,\cdot)\). By Theorem \ref{r-thm:C}(a) with \(M=1\), \(q\) is
	unique and nondegenerate, and by Lemma \ref{r-lem:continuation} the branch is
	\(C^1\) in \(\omega\). It suffices to prove the three limits along every sequence
	\(\omega_j\to\infty\), \(\nu_j\in[0,\bar\nu]\). Passing to a subsequence, we may assume
	that either \(\nu_j=0\) for all \(j\) or \(\nu_j>0\) for all \(j\). Let \(m_j=1/\omega_j\),
	\(\mu_j=\nu_j/\omega_j\), let \(q_j\) be the corresponding ground states, and write
	\(N_j\), \(E_j\), \(\varrho_j\), \(F_j\) and \(L_{+,j}\) for the corresponding quantities. By
	Lemma \ref{r-lem:compact-C}, \(q_j\to Q_*\) in \(H^1\); hence \(N_j\to N_*\). By Lemma
	\ref{r-lem:decay}, \(\|q_j\|_1\le C\) and \(q_j(x)\le C|x|^{-3}\), so that \(q_j\to Q_*\) in
	\(L^p\) for \(1<p\le2\), and \(\int|y|^2q_j^2\,dy\le C\).

	\emph{Energy.} By \eqref{r-eq:energy-EL},
	\(\Er_{\nu_j}(Q_{\omega_j})=-\frac12(N_j-m_j\varrho_j)+\frac{\nu_j}4F_j\). By the
	Hardy--Littlewood--Sobolev inequality,
	\(m_j\varrho_j\le m_j\||p|^{-1/2}q_j\|_2^2\le Cm_j\|q_j\|_{3/2}^2\to0\), and
	\(0\le N_j^2-F_j\le\mu_j\iint|x-y|q_j(x)^2q_j(y)^2\le C\mu_j\). Since \(\nu_j\le\bar\nu\),
	\(\Er_{\nu_j}(Q_{\omega_j})+\frac{N_*}2-\frac{\nu_jN_*^2}4\to0\).

	\emph{Mass derivative.} By Lemma \ref{r-lem:dilation},
	\(0=\langle\Lambda q,q\rangle=\langle L_+\Lambda q,L_+^{-1}q\rangle\) reads
	\begin{equation}\label{r-eq:exact-Nprime}
		\big(1-m+\mu N\big)\Big(-2\big\langle L_+^{-1}q,q\big\rangle\Big)
		=
		2m^2\Big\langle L_+^{-1}q,\ \mathcal R_mq-\nu^2\,\frac{N-E}{\mu}\,q\Big\rangle,
	\end{equation}
	where for \(\nu=0\) the last term is absent. We pass to the limit on the right
	side. First, the operators \(L_{+,j}\) converge in the norm resolvent sense on
	\(L^2_\rad\) to the operator \(L_+^*\) at \(Q_*\), as in the proof of Proposition
	\ref{r-prop:lower}(b), and \(L_+^*\) is invertible on \(L^2_\rad\)
	\cite[Theorem 1.1]{CGZ-2026}. Since \(L_+^*\Lambda Q_*=-Q_*\) by Lemma
	\ref{r-lem:dilation} with \(m=\mu=0\), we get \(L_{+,j}^{-1}q_j\to-\Lambda Q_*\) in \(L^2\).
	Second, \(0\le\mathcal R_m\le|p|^{-1}\) and the Hardy--Littlewood--Sobolev
	inequality give
	\[
	\big\|\mathcal R_{m_j}q_j-|p|^{-1}Q_*\big\|_2
	\le
	C\|q_j-Q_*\|_{6/5}+\big\|(\mathcal R_{m_j}-|p|^{-1})Q_*\big\|_2
	\to
	0 .
	\]
	Third, if \(\nu_j>0\), then
	\[
	\frac{N_j-E_j(x)}{\mu_j}
	=
	\int\frac{1-e^{-\mu_j|x-y|}}{\mu_j}\,q_j(y)^2\,dy
	\longrightarrow
	\big(|\cdot|*Q_*^2\big)(x)
	\]
	locally uniformly, since \(0\le s-(1-e^{-\mu s})/\mu\le\mu s^2/2\), and
	\(0\le(N_j-E_j)/\mu_j\le N_j|x|+C\). Together with \(q_j(x)\le C|x|^{-3}\) and
	\(q_j\to Q_*\) in \(L^2\), dominated convergence gives
	\(\mu_j^{-1}(N_j-E_j)q_j\to(|\cdot|*Q_*^2)Q_*\) in \(L^2\). Multiplying
	\eqref{r-eq:exact-Nprime} by \(\omega_j^2=m_j^{-2}\), we obtain
	\[
	\omega_j^2\Big(-2\big\langle L_{+,j}^{-1}q_j,q_j\big\rangle\Big)
	+
	2\big\langle\Lambda Q_*,|p|^{-1}Q_*\big\rangle
	-
	2\nu_j^2\big\langle\Lambda Q_*,(|\cdot|*Q_*^2)Q_*\big\rangle
	\longrightarrow
	0 .
	\]
	Here \(\langle\Lambda Q_*,|p|^{-1}Q_*\rangle=\frac12\frac{d}{dt}|_{t=1}(a/t)=-\frac a2\) and
	\(\langle\Lambda Q_*,(|\cdot|*Q_*^2)Q_*\rangle=\frac14\frac{d}{dt}|_{t=1}(W/t)=-\frac W4\).
	Since \(\omega N'(\omega)=-2\langle L_+^{-1}q,q\rangle\), we get
	\(\omega_j^3N'(\omega_j)-a+\frac{\nu_j^2W}2\to0\), which is the claim. If
	\(\nu>\nu_{\rm crit}\), then \(N\) is decreasing for large \(\omega\) and tends to
	\(N_*\), so \(N>N_*\); similarly \(N<N_*\) if \(\nu<\nu_{\rm crit}\).
\end{proof}

\section{Proof of Theorem \ref{r-thm:B}}\label{r-sec:proofB}

Let \(N_2:=N_*/2\) and \(c_0:=|\er_0(N_2)|/N_*\); here \(\er_0(N_2)<0\)
\cite{LY-1987,L-2009}. Let \(\mu_0(\cdot)\), \(\nu_1(\cdot)\) and \(\nu_0(N_2)\) be as in
Theorem \ref{r-thm:C}(a), Corollary \ref{r-cor:small-nu} and Proposition
\ref{r-prop:lower}, and let \(a,W\) be as in \eqref{r-eq:aW}.

\begin{lemma}[Frequencies of minimizers]\label{r-lem:freq-min}
	There is \(\nu_2>0\) such that, for \(0<\nu<\nu_2\), every \(N\in[\Ncr(\nu),N_*)\) and
	every minimizer \(Q\) of \(\er_\nu(N)\) with multiplier \(\omega\), we have
	\(\omega\ge\nu^2/4\), and \(\omega\ge c_0\) if \(N\ge N_2\). Moreover, \(Q\) is, up to
	translations and phase, the unique action ground state of \eqref{r-eq:EL} at
	frequency \(\omega\), and it is nondegenerate.
\end{lemma}

\begin{proof}
	Let \(\nu<\min\{\nu_0(N_2),\nu_1(\sqrt2)\}\), so that the minimizer of
	\(\er_\nu(\Ncr(\nu))\) is unique, with multiplier \(\omega_c(\nu)\), and let \(\nu\) be so
	small that \(\omega_c(\nu)\ge\nu^2/4\), by Proposition \ref{r-prop:lower}, and
	\(\nu N_2^2\le2|\er_0(N_2)|\). By Theorem \ref{r-thm:A}(c) and (f),
	\(\omega\ge\omega_c(\nu)N/\Ncr(\nu)\ge\nu^2/4\). If \(N\ge N_2\), then by \eqref{r-eq:loc}, the
	monotonicity of \(\er_\nu\), and \(\er_\nu\le \er_0+\frac\nu4N^2\), which follows from Lemma
	\ref{r-lem:interaction}(a),
	\[
	\omega
	\ge
	\frac{2|\er_\nu(N)|}{N-\Ncr(\nu)}
	\ge
	\frac{2|\er_\nu(N_2)|}{N_*}
	\ge
	\frac{2|\er_0(N_2)|-\nu N_2^2/2}{N_*}
	\ge
	c_0 .
	\]
	By Lemma \ref{r-lem:action}, \(Q\) is an action ground state at the frequency
	\(\omega\ge\nu^2/4=\nu^2/(2K^2)\) with \(K=\sqrt2\), and Corollary \ref{r-cor:small-nu}
	gives the last assertion.
\end{proof}

\begin{lemma}[The upper part of the branch]\label{r-lem:upper}
	There is \(\nu_3>0\) such that, for \(0\le\nu\le\nu_3\), the radial action ground state
	\(Q_\omega\) of \eqref{r-eq:EL} is unique and nondegenerate for every \(\omega\ge c_0/2\), the
	map \(\omega\mapsto Q_\omega\in H^1\) is real analytic on \((c_0/2,\infty)\), and
	\(N'(\omega)>0\) for every \(\omega\ge c_0\).
\end{lemma}

\begin{proof}
	Let \(M:=2/c_0\) and \(0\le\nu\le\mu_0(M)/M\). For \(\omega\ge c_0/2\), the parameters
	\(m=1/\omega\le M\) and \(\mu=\nu/\omega\le\mu_0(M)\) of \eqref{r-eq:freq} satisfy the
	hypothesis of Theorem \ref{r-thm:C}(a), which gives uniqueness and nondegeneracy,
	and the analytic implicit function theorem, applied to
	\((\omega,u)\mapsto u-(T+\omega)^{-1}[(Y_\nu*u^2)u]\) on \(H^1_\rad\), together with
	local uniqueness, gives analyticity. Let
	\(G(\nu,\omega):=\omega N'(\omega)=-2\langle L_+^{-1}q,q\rangle\), computed in the variables
	of \eqref{r-eq:freq}.

	\emph{Large frequencies.} Let \(\bar\nu:=\sqrt{a/W}\), so that
	\(a-\frac{\nu^2W}2\ge\frac a2\) for \(\nu\le\bar\nu\). By Theorem \ref{r-thm:E}, there is
	\(\Omega_1\ge c_0\) such that \(\omega^3N'(\omega)\ge\frac a4\) for \(\omega\ge\Omega_1\) and
	\(0\le\nu\le\min\{\bar\nu,\mu_0(M)/M\}\).

	\emph{Continuity.} Let \((\nu_j,\omega_j)\to(\nu,\omega)\) in
	\(\mathcal K:=[0,\mu_0(M)/M]\times[c_0,\Omega_1]\). Then
	\((m_j,\mu_j):=(1/\omega_j,\nu_j/\omega_j)\to(m,\mu):=(1/\omega,\nu/\omega)\), and the actions
	of the ground states \(q_j\) at \((m_j,\mu_j)\) are bounded, by the upper bound for the
	ground state level in the proof of Lemma \ref{r-lem:compact-C}. By Lemma
	\ref{r-lem:compact-C} and uniqueness, \(q_j\to q\) in \(H^1\), where \(q\) is the ground
	state at \((m,\mu)\). Since
	\(\|(\sqrt{-\Delta+m_j^2}-m_j)-(\sqrt{-\Delta+m^2}-m)\|_{L^2\to L^2}\le2|m_j-m|\), the
	argument in the proof of Proposition \ref{r-prop:lower}(b) shows that the radial
	operators \(L_+\) at \(q_j\) converge to \(L_+\) at \(q\) in the norm resolvent sense, and
	the latter is invertible on \(L^2_\rad\). Hence \(G\) is continuous on \(\mathcal K\).

	\emph{Small screening.} For \(\nu=0\), \(N'(\omega)\ne0\) for every \(\omega>0\)
	\cite[Section 3.2]{CGZ-2026}. By continuity and compactness, there is
	\(\nu_3\in(0,\min\{\bar\nu,\mu_0(M)/M\}]\) such that \(G\ne0\) on
	\([0,\nu_3]\times[c_0,\Omega_1]\). For \(0\le\nu\le\nu_3\), \(N'\) is continuous and
	does not vanish on \([c_0,\infty)\), and it is positive on \([\Omega_1,\infty)\). Hence
	\(N'>0\) on \([c_0,\infty)\).
\end{proof}

\begin{proof}[Proof of Theorem \ref{r-thm:B}]
	Let \(\nu_0:=\min\{\nu_0(N_2),\nu_2,\nu_3\}\) and \(0<\nu<\nu_0\).

	(a) and (b). For \(N\in[\Ncr(\nu),N_2]\) this is Proposition \ref{r-prop:lower}. Let
	\(N\in[N_2,N_*)\), and let \(Q^1,Q^2\) be minimizers of \(\er_\nu(N)\) with multipliers
	\(\omega^1,\omega^2\). By Lemmas \ref{r-lem:freq-min} and \ref{r-lem:action}, \(\omega^i\ge c_0\),
	and \(Q^i\) is an action ground state at \(\omega^i\), hence equal to \(Q_{\omega^i}\) of
	Lemma \ref{r-lem:upper} up to translations and phase. Thus
	\(N(\omega^1)=N(\omega^2)=N\), and \(\omega^1=\omega^2\), since \(N\) is strictly increasing on
	\([c_0,\infty)\). Hence \(Q^1\) and \(Q^2\) coincide up to translations and phase, and they are
	nondegenerate by Lemma \ref{r-lem:upper}.

	(c) The first assertion is Lemma \ref{r-lem:freq-min}. Let \(N\in(\Ncr(\nu),N_*)\). By Lemma
	\ref{r-lem:concave}, \(-\omega/2\) is a supergradient of \(\er_\nu\) at \(N\) for every
	multiplier \(\omega\) of a minimizer at mass \(N\). Taking minimizers at masses
	\(N_j\uparrow N\) and \(N_j\downarrow N\), and using the compactness argument in the
	proof of Theorem \ref{r-thm:A}(c), we see that \(-2(\er_\nu)'(N-)\) and
	\(-2(\er_\nu)'(N+)\) are multipliers of minimizers at mass \(N\). By (a) they coincide, so \(\er_\nu\) is
	differentiable at \(N\) with \((\er_\nu)'(N)=-\omega_\nu(N)/2\). A concave function which is
	differentiable on an open interval is continuously differentiable there, so
	\(\omega_\nu\) is continuous on \((\Ncr(\nu),N_*)\). Let \(N_j\downarrow \Ncr(\nu)\). By the
	proof of Theorem \ref{r-thm:A}(c) and by (a), after passing to a subsequence,
	\(Q_{\nu,N_j}\to Q_{\nu,\Ncr(\nu)}\) in \(L^{12/5}\), so that
	\(D_\nu(Q_{\nu,N_j})\to D_\nu(Q_{\nu,\Ncr(\nu)})\). For a minimizer \(Q\) of \(\er_\nu(N)\) with
	multiplier \(\omega\),
	\[
	\big\langle Q,TQ\big\rangle
	=
	2\er_\nu(N)+\frac12D_\nu(Q),
	\qquad
	\omega N
	=
	D_\nu(Q)-\big\langle Q,TQ\big\rangle,
	\]
	and \(\er_\nu(N_j)\to0=\er_\nu(\Ncr(\nu))\). Hence \(\omega_\nu(N_j)\to\omega_c(\nu)\), so \(\omega_\nu\) is
	continuous on \([\Ncr(\nu),N_*)\) and \((\er_\nu)'(\Ncr(\nu)+)=-\omega_c(\nu)/2\). By Lemma
	\ref{r-lem:concave}, \(\omega_\nu\) is nondecreasing. If \(\omega_\nu(N)=\omega_\nu(N')\) with
	\(N\ne N'\), then by Lemma \ref{r-lem:freq-min} both \(Q_{\nu,N}\) and \(Q_{\nu,N'}\) are the
	unique action ground state at this frequency, which is impossible since their
	masses differ. Thus \(\omega_\nu\) is strictly increasing. Finally, for
	\(N\in[N_2,N_*)\), \(\omega_\nu(N)\ge c_0\) and \(N(\omega_\nu(N))=N\). Since \(N\) is strictly
	increasing on \([c_0,\infty)\) and tends to \(N_*\) by Theorem \ref{r-thm:E}, the bound
	\(\omega_\nu(N)\le\Omega\) would give \(N\le N(\Omega)<N_*\). Hence \(\omega_\nu(N)\to\infty\) as
	\(N\to N_*\).

	(d) The inequality is Theorem \ref{r-thm:A}(f), and the limits are Proposition
	\ref{r-prop:lower}.
\end{proof}

\section{Concluding remarks}\label{r-sec:remarks}

The following questions remain open.
\begin{enumerate}[(1)]
\item Prove uniqueness and nondegeneracy of action ground states of
\eqref{r-eq:freq} for all \((m,\mu)\). For \(\mu=0\) this is \cite[Theorem 1.1]{CGZ-2026}.
Its radial part rests on the dilation identity and a monotonicity property of the
corresponding weight; for \(\mu>0\) the identity acquires the term \(-\mu EQ\)
(Lemma \ref{r-lem:dilation}). In the nonrelativistic problem the analogous
difficulty is resolved by the comparison principle of Section
\ref{sec:comparison}, which does not extend directly because
\(\sqrt{-\Delta+m^2}\) is nonlocal.
\item Prove \(\omega_c(\nu)\ge\nu^2/2\) for \(\nu\in(0,\nu_c)\), where \(\omega_c(\nu)\) is the supremum of
the multipliers of minimizers at the threshold; this is the counterpart of
\(\omega(N_c)=\mu^2\) in Theorem \ref{thm:main}, and it holds up to a factor \(1+o(1)\) as
\(\nu\to0\) by Theorem \ref{r-thm:B}(d). The action ground states with \(\omega<\omega_c(\nu)\) are not minimizers;
whether their energy is positive is open, also in the nonrelativistic problem,
where it is known only for \(\omega\) close to \(\mu^2\) (Theorem \ref{thm:branch-stability}(d)).
\item Extend Theorem \ref{r-thm:B} to all \(\nu<\nu_c\). If action ground states are
unique and nondegenerate at all frequencies, minimizers lie on one analytic branch,
and uniqueness at fixed mass follows from \(N'(\omega)\ne0\) whenever
\(\Er_\nu(Q_\omega)\le0\). As in the nonrelativistic
problem (Section \ref{sec:mass}), the energy has to enter: by Theorem \ref{r-thm:E},
\(N'<0\) for large \(\omega\) if \(\nu>\nu_{\rm crit}\).
\item Determine \(\nu_c\), in particular whether \(\nu_c=2/N_*\) and whether
\(\nu_c<\infty\), and decide whether \(\er_\nu(N_*)\) is attained.
\end{enumerate}

\appendix

\section{Radial monotonicity by moving planes}\label{app:moving-plane}

\begin{proposition}[Moving planes]\label{prop:moving-plane}
	Let \(\mu,\omega>0\), and let \(Q>0\) be a radial solution of \eqref{eq:EL}. Then
	\(Q\) and \(V=Y_\mu*Q^2\) are radially nonincreasing.
\end{proposition}

\begin{proof}
	Let \(G(x)=(4\pi|x|)^{-1}e^{-\sqrt\omega|x|}\) be the kernel of
	\((-\Delta+\omega)^{-1}\). By Lemma \ref{lem:basic}, \(Q\in L^2\cap L^\infty\),
	\(V\in L^3\cap L^\infty\), and
	\[
	Q=G*(VQ),
	\qquad
	V=Y_\mu*Q^2 .
	\]
	Both kernels are positive and radially strictly decreasing, and
	\(G,Y_\mu\in L^1\cap L^{3/2}\), with \(\|G\|_{L^1}=\omega^{-1}\). For \(\la<0\),
	let
	\[
	\Sigma_\la=\{x\in\mathbb R^3:x_1<\la\},
	\qquad
	x^\la=(2\la-x_1,x_2,x_3),
	\qquad
	Q_\la(x)=Q(x^\la),
	\qquad
	V_\la(x)=V(x^\la),
	\]
	and \(w_\la=Q-Q_\la\), \(z_\la=V-V_\la\) on \(\Sigma_\la\). For
	\(x\in\Sigma_\la\), we have \(|x|^2-|x^\la|^2=4\la(x_1-\la)>0\). Hence \(Q\) is
	radially nonincreasing if and only if \(w_\la\le0\) on \(\Sigma_\la\) for every
	\(\la<0\).

	\emph{Step 1: integral identities.} Splitting \(\mathbb R^3=\Sigma_\la\cup\Sigma_\la^c\),
	and using \(|x^\la-y^\la|=|x-y|\) and \(|x-y^\la|=|x^\la-y|\), we obtain for
	\(x\in\Sigma_\la\)
	\[
	w_\la(x)
	=
	\int_{\Sigma_\la}K^G_\la(x,y)\big[(VQ)(y)-(VQ)(y^\la)\big]\,dy,
	\qquad
	z_\la(x)
	=
	\int_{\Sigma_\la}K^Y_\la(x,y)\big[Q^2(y)-Q_\la^2(y)\big]\,dy,
	\]
	where \(K^G_\la(x,y)=G(x-y)-G(x^\la-y)\) and
	\(K^Y_\la(x,y)=Y_\mu(x-y)-Y_\mu(x^\la-y)\). For \(x,y\in\Sigma_\la\) we have
	\(|x-y|<|x^\la-y|\), so
	\[
	0<K^G_\la(x,y)\le G(x-y),
	\qquad
	0<K^Y_\la(x,y)\le Y_\mu(x-y).
	\]

	\emph{Step 2: a basic estimate.} Let \(\Sigma_\la^+=\{x\in\Sigma_\la:w_\la(x)>0\}\).
	Since \(VQ-V_\la Q_\la=Vw_\la+Q_\la z_\la\), and since \(Q_\la<Q\) on
	\(\Sigma_\la^+\), Step 1 gives, for \(x\in\Sigma_\la\),
	\[
	w_\la^+(x)
	\le
	\int_{\Sigma_\la}G(x-y)\big[Vw_\la^++Q_\la z_\la^+\big](y)\,dy,
	\qquad
	z_\la^+(x)
	\le
	2\int_{\Sigma_\la}Y_\mu(x-y)\,Q(y)\,w_\la^+(y)\,dy .
	\]
	By Young's and H\"older's inequalities, with all norms taken over
	\(\Sigma_\la\),
	\[
	\|z_\la^+\|_2
	\le
	2\|Y_\mu\|_{3/2}\,\|Qw_\la^+\|_{6/5}
	\le
	2\|Y_\mu\|_{3/2}\,\|Q\|_{L^3(\Sigma_\la^+)}\,\|w_\la^+\|_2,
	\]
	and
	\[
	\|w_\la^+\|_2
	\le
	\|G\|_{3/2}\,\|V\|_{L^3(\Sigma_\la^+)}\,\|w_\la^+\|_2
	+
	\frac{\|Q\|_\infty}{\omega}\,\|z_\la^+\|_2 .
	\]
	Hence
	\begin{equation}\label{eq:mp-basic}
		\|w_\la^+\|_{L^2(\Sigma_\la)}
		\le
		C_*\Big(\|V\|_{L^3(\Sigma_\la^+)}+\|Q\|_{L^3(\Sigma_\la^+)}\Big)
		\|w_\la^+\|_{L^2(\Sigma_\la)},
	\end{equation}
	with \(C_*=\max\{\|G\|_{3/2},2\omega^{-1}\|Q\|_\infty\|Y_\mu\|_{3/2}\}\). Note
	that \(w_\la^+\le Q\in L^2\).

	\emph{Step 3: start.} For \(\la<0\), \(\Sigma_\la\subset\{|x|\ge|\la|\}\). Choose
	\(\la_1<0\) such that
	\(C_*\big(\|V\|_{L^3(\{|x|\ge|\la_1|\})}+\|Q\|_{L^3(\{|x|\ge|\la_1|\})}\big)\le\frac12\).
	By \eqref{eq:mp-basic}, \(w_\la^+=0\), that is, \(w_\la\le0\) on \(\Sigma_\la\), for
	every \(\la\le\la_1\).

	\emph{Step 4: moving the plane.} Let
	\[
	\la_0
	:=
	\sup\big\{\la<0:w_\nu\le0\text{ on }\Sigma_\nu\text{ for every }\nu\le\la\big\}
	\ge
	\la_1,
	\]
	and suppose that \(\la_0<0\). By continuity, \(w_{\la_0}\le0\) on \(\Sigma_{\la_0}\),
	and hence \(z_{\la_0}\le0\) on \(\Sigma_{\la_0}\) by Step 1. We claim that
	\(w_{\la_0}<0\) on \(\Sigma_{\la_0}\). Indeed, if \(w_{\la_0}(x_0)=0\) for some
	\(x_0\in\Sigma_{\la_0}\), then
	\[
	0
	=
	\int_{\Sigma_{\la_0}}K^G_{\la_0}(x_0,y)\big[Vw_{\la_0}+Q_{\la_0}z_{\la_0}\big](y)\,dy,
	\]
	with a nonpositive integrand and a positive kernel. Hence \(w_{\la_0}\equiv0\) on
	\(\Sigma_{\la_0}\), and \(Q\) is symmetric with respect to \(\{x_1=\la_0\}\). Since
	\(Q\) is also symmetric with respect to \(\{x_1=0\}\), it is invariant under the
	translation \(x\mapsto x+2\la_0e_1\), which is impossible for \(0<Q\in L^2\).

	Choose \(R>0\) such that
	\(C_*\big(\|V\|_{L^3(B_R^c)}+\|Q\|_{L^3(B_R^c)}\big)\le\frac14\), and then
	\(\delta>0\) such that \(C_*(\|V\|_\infty+\|Q\|_\infty)(4\pi\delta R^2)^{1/3}\le\frac14\).
	The set \(K=\overline{\Sigma_{\la_0-\delta}}\cap\overline{B_R}\) is compact, and
	\(w_{\la_0}<0\) on \(K\). Since \((\la,x)\mapsto w_\la(x)\) is continuous, there
	is \(\ep\in(0,\delta)\) such that \(w_\la<0\) on \(K\) for
	\(\la\in[\la_0,\la_0+\ep)\). For such \(\la\),
	\[
	\Sigma_\la^+
	\subset
	B_R^c\cup\{x\in B_R:\la_0-\delta<x_1<\la_0+\delta\},
	\]
	and the second set has measure at most \(4\pi\delta R^2\). Hence the coefficient in
	\eqref{eq:mp-basic} is at most \(\frac12\), and \(w_\la\le0\) on \(\Sigma_\la\) for
	\(\la\in[\la_0,\la_0+\ep)\). This contradicts the definition of \(\la_0\).
	Therefore \(\la_0=0\), and \(Q\) is radially nonincreasing.

	\emph{Step 5: monotonicity of \(V\).} Since \(w_\la\le0\) on \(\Sigma_\la\) for
	every \(\la<0\), Step 1 gives \(z_\la\le0\) on \(\Sigma_\la\) for every \(\la<0\),
	that is, \(V\) is radially nonincreasing.
\end{proof}

\section{An independent proof for \texorpdfstring{\(\omega\ge\mu^2\)}{omega>=mu2}}\label{app:independent}

We prove the following result without using \cite{CW-2026}; it was obtained
independently. In Sections \ref{sec:mass}, \ref{sec:proof-main} and
\ref{sec:stability}, Theorem \ref{thm:CW} is used for \(\omega\ge\mu^2\) only through
three facts: a positive radial solution with radial Morse index one is a
translate of \(Q_\omega\), and minimizers have this property by Theorem
\ref{thm:threshold}(c); \(L_+\) has exactly one negative eigenvalue and
\(\ker L_+=\spn\{\partial_jQ_\omega\}\); \(\omega\mapsto Q_\omega\) is analytic on
\([\mu^2,\infty)\). The bound \(N(\omega)\ge C^{-1}\sqrt\omega\) of Proposition
\ref{prop:branch} holds for every positive solution. Hence Theorem \ref{thm:freq}
may replace Theorem \ref{thm:CW} in the proofs of Theorems \ref{thm:main} and
\ref{thm:stability}, and of Theorem \ref{thm:branch-stability}(a) for
\(\omega\ge\mu^2\).

\begin{theorem}\label{thm:freq}
	Let \(0<\mu\le\sqrt\omega\). Up to translations, \eqref{eq:EL} has exactly one
	positive radial solution with radial Morse index one. It is the solution
	\(Q_\omega\) of Theorem \ref{thm:CW}, \(L_+\) has exactly one negative eigenvalue,
	and \(\ker L_+=\spn\{\partial_1Q_\omega,\partial_2Q_\omega,\partial_3Q_\omega\}\). The map
	\(\omega\mapsto Q_\omega\in H^2(\mathbb R^3)\) is real analytic on \([\mu^2,\infty)\), and
	it extends analytically, through positive radial solutions, to a neighborhood
	of \(\mu^2\).
\end{theorem}

The identification with the solution of Theorem \ref{thm:CW} only fixes the
notation; without \cite{CW-2026}, \(Q_\omega\) is defined by Theorem \ref{thm:freq}.

\subsection{Nondegeneracy}

Let \(\mathfrak h:=L^2((0,\infty),r^2dr)\), and for \(\ell\ge0\) let \(b_\ell\) be the
operator on \(\mathfrak h\) associated with the closure of
\(\mathfrak b_\ell[u]=\int_0^\infty\big(|u'|^2+(\ell(\ell+1)r^{-2}+\mu^2)|u|^2\big)r^2\,dr\) on
\(C_c^\infty([0,\infty))\), and on \(C_c^\infty((0,\infty))\) if \(\ell\ge1\). If \(Y\) is a
spherical harmonic of degree \(\ell\) and \(f\in\mathfrak h\), then
\(B^{-1}(fY)=(b_\ell^{-1}f)Y\) and \(L_+(fY)=(L_{+,\ell}f)Y\), where
\[
L_{+,\ell}
=
-\partial_r^2-\frac2r\partial_r+\frac{\ell(\ell+1)}{r^2}+\omega-V-2c^2Q\,b_\ell^{-1}Q .
\]
For \(0\le f\in\mathfrak h\) and \(u=b_\ell^{-1}f\), testing with \(u^-\) gives
\(-\mathfrak b_\ell[u^-]=\langle f,u^-\rangle_{\mathfrak h}\ge0\), so \(u\ge0\). For \(\ell\ge1\),
\(\mathfrak b_{\ell+1}(u,v)=\mathfrak b_\ell(u,v)+2(\ell+1)\int_0^\infty uv\,dr\), so
\(W:=b_\ell^{-1}f-b_{\ell+1}^{-1}f\) satisfies
\(\mathfrak b_{\ell+1}(W,v)=2(\ell+1)\int_0^\infty(b_\ell^{-1}f)v\,dr\); testing with \(v=W^-\)
gives
\begin{equation}\label{eq:b-monotone}
	0
	\le
	b_{\ell+1}^{-1}f
	\le
	b_\ell^{-1}f,
	\qquad
	0\le f\in\mathfrak h,
	\quad
	\ell\ge1 .
\end{equation}

\begin{lemma}[A variant of the rearrangement]\label{lem:rearr-V}
	Let \(w\in\mathcal W\) with \(\int wV\rho=0\), and let
	\(\phi_s:=\chi_s-\mathcal G(s,\infty)/\mathcal G_\infty\). Then
	\[
	w
	=
	-\int_0^\infty w'(s)\phi_s\,ds,
	\qquad
	\kk[w]
	=
	\int_0^\infty\!\!\int_0^\infty w'(s)w'(t)\Gamma(s,t)\,ds\,dt .
	\]
	The function \(\tilde w:=\int_0^\infty|w'(s)|\phi_s\,ds\) belongs to \(\mathcal W\), is
	radially nonincreasing, \(\tilde w'=-|w'|\) a.e., \(\int\tilde wV\rho=0\), and
	\(\langle L_+(Q\tilde w),Q\tilde w\rangle\le\langle L_+(Qw),Qw\rangle\).
\end{lemma}

\begin{proof}
	The proofs of Lemma \ref{lem:repr} and Proposition \ref{prop:rearr} apply, with
	\(\rho\) replaced by \(V\rho\) in the normalization and \(m_s/N\) by
	\(\mathcal G(s,\infty)/\mathcal G_\infty\). We use \(\int V\rho\,\phi_s=0\),
	\(\kk(\phi_s,\phi_t)=\Gamma(s,t)\), and \(\Gamma\ge0\) from \eqref{eq:Gamma}.
\end{proof}

\begin{theorem}[Nondegeneracy]\label{thm:nondeg}
	Let \(0<\mu\le\sqrt\omega\), and let \(Q>0\) be a radial solution of \eqref{eq:EL}
	with radial Morse index one. Then \(\ker L_+=\spn\{\partial_1Q,\partial_2Q,\partial_3Q\}\),
	\(L_{+,1}\ge0\) with \(\ker L_{+,1}=\spn\{Q'\}\), and \(L_{+,\ell}>0\) for \(\ell\ge2\).
\end{theorem}

\begin{proof}
	\emph{Radial sector.} By Lemma \ref{lem:2d}(a), applied on \(L^2_\rad\) with \(g=Q\)
	and \(L_+Q=-2VQ\), \(\langle L_+u,u\rangle\ge0\) on
	\(X:=\{u\in H^1_\rad:\langle u,VQ\rangle=0\}\). Let \(v\in\ker L_+\cap L^2_\rad\). Then
	\(w:=v/Q\in\mathcal W\) by Lemma \ref{lem:admissible}, and
	\(\int wV\rho=\langle v,VQ\rangle=-\frac12\langle L_+v,Q\rangle=0\). With \(\tilde w\) from
	Lemma \ref{lem:rearr-V} and \(u_0:=Q\tilde w\in X\),
	\(\langle L_+u_0,u_0\rangle\le\langle L_+v,v\rangle=0\), so \(u_0\) minimizes the form on
	\(X\). Hence \(\mathfrak l_+(u_0,h)=0\) for \(h\in X\), where \(\mathfrak l_+\) is the form of
	\(L_+\), and for general \(h\in H^1_\rad\), writing \(h=(h-tQ)+tQ\) with
	\(t=\langle h,VQ\rangle/D\), \(\mathfrak l_+(u_0,Q)=-2\langle u_0,VQ\rangle=0\). Thus
	\(L_+u_0=0\), \(u_0\in H^2\) by elliptic regularity, and pairing with \(\Lambda Q\) and using \eqref{eq:Lplus},
	\[
	0
	=
	\int\beta V\rho\,\tilde w\,dx
	=
	\int_0^\infty|w'(s)|\,\mathcal G(s,\infty)
	\Big(\frac{\int_{B_s}\beta V\rho}{\int_{B_s}V\rho}-\frac{\int\beta V\rho}{\int V\rho}\Big)ds,
	\]
	by Fubini's theorem, since \(\beta V\rho=(2\omega+\mu E)\rho\) decays exponentially. By
	Proposition \ref{prop:psi}, \(\beta\) is strictly increasing, so the bracket is
	negative for every \(s>0\). Hence \(w'=0\) a.e., \(w\) is constant, and \(w=0\).

	\emph{Sectors \(\ell\ge1\).} Since \(\partial_jQ=Q'x_j/r\), \(q_1:=-Q'>0\) satisfies
	\(L_{+,1}q_1=0\). For real \(f\), \(|(|f|)'|=|f'|\) and
	\(|b_\ell^{-1}(Qf)|\le b_\ell^{-1}(Q|f|)\), so
	\(\langle L_{+,\ell}f,f\rangle\ge\langle L_{+,\ell}|f|,|f|\rangle\). Hence the lowest eigenvalue
	\(\la_0\le0\) of \(L_{+,1}\), which lies below \(\sigma_{\rm ess}\subset[\omega,\infty)\),
	has an eigenfunction \(|f_0|\ge0\), and the strong maximum principle applied to
	\(-|f_0|''-\frac2r|f_0|'+(2r^{-2}+\omega-V-\la_0)|f_0|=2c^2Q\,b_1^{-1}(Q|f_0|)\ge0\) gives
	\(|f_0|>0\). If \(\la_0<0\), then \(\langle|f_0|,q_1\rangle_{\mathfrak h}=0\), which is
	impossible. Thus \(L_{+,1}\ge0\); every \(f\in\ker L_{+,1}\) satisfies
	\(|f|\in\ker L_{+,1}\), so \(f\) has a sign and is not orthogonal to \(q_1\); hence
	\(\ker L_{+,1}=\spn\{q_1\}\). For \(\ell\ge2\) and \(f\ne0\), by \eqref{eq:b-monotone},
	\(\langle L_{+,\ell}f,f\rangle\ge\langle L_{+,1}|f|,|f|\rangle+(\ell(\ell+1)-2)\int_0^\infty|f|^2dr>0\).
\end{proof}

\subsection{A priori bounds}

For a positive solution \(q\) of \eqref{eq:scaled} let \(n=\|q\|_2^2\) and
\(V=Y_\kappa*q^2\). Lemma \ref{lem:identities} with \(\omega=1\) and \(\mu=\kappa\) gives
\begin{equation}\label{eq:scaled-identities}
	c^2n
	=
	\kappa^2\int_{\mathbb R^3}V\,dx,
	\qquad
	3\|\nabla V\|_2^2
	=
	\kappa^2\int_{\mathbb R^3}V(4-V)\,dx .
\end{equation}

\begin{lemma}[Allegretto--Piepenbrink principle]\label{lem:AP}
	Let \(q>0\) be a \(C^2\) solution of \(-\Delta q+q=\mathcal Vq\) in \(\mathbb R^3\), where
	\(\mathcal V\ge0\) is continuous. Then
	\(\int|\nabla f|^2+\int f^2\ge\int\mathcal Vf^2\) for \(f\in C_c^\infty(\mathbb R^3)\). If
	\(\mathcal V\) is radial and nonincreasing, then \(\mathcal V(r)\le1+\pi^2r^{-2}\).
\end{lemma}

\begin{proof}
	For \(f\in C_c^\infty\) and \(h:=f/q\in C_c^2\), the left side minus the right side equals
	\(\int q^2|\nabla h|^2\ge0\), as in Lemma \ref{lem:gsr}; see also
	\cite{A-1974,MP-1978}. By density the inequality holds on \(H^1_0(B_r)\), and the second claim follows by testing with the first
	Dirichlet eigenfunction of \(B_r\), whose eigenvalue is \(\pi^2r^{-2}\).
\end{proof}

\begin{proposition}[A priori bounds]\label{prop:bounds}
	Let \(0<\kappa_1\le\kappa_2<\infty\). There are \(C,c_0>0\) such that every positive
	radial solution \(q\) of \eqref{eq:scaled} with \(\kappa\in[\kappa_1,\kappa_2]\) satisfies
	\(\|q\|_{H^2}\le C\), \(q(0)\ge c_0\) and \(q(x)\le Ce^{-|x|/2}\).
\end{proposition}

\begin{proof}
	By Proposition \ref{prop:radial}, \(q\) and \(V\) are radially strictly decreasing.

	\emph{Step 1: \(q(0)\le C\).} Suppose that \(M_k:=q_k(0)\to\infty\) for solutions with
	\(\kappa_k\in[\kappa_1,\kappa_2]\). Then \(U_k(x):=M_k^{-1}q_k(M_k^{-1/2}x)\) and
	\(V_k:=Y_{\kappa_kM_k^{-1/2}}*U_k^2\) satisfy \(-\Delta U_k+M_k^{-1}U_k=V_kU_k\),
	\(-\Delta V_k+\kappa_k^2M_k^{-1}V_k=c^2U_k^2\) and \(0<U_k\le U_k(0)=1\). From
	\(-\Delta V_k\le c^2\), \(V_k(r)\ge V_k(0)-c^2r^2/6\), so \(V_k\ge V_k(0)/2\) on \(B_{r_k}\),
	\(r_k^2=3V_k(0)/c^2\). Lemma \ref{lem:AP} gives
	\(\pi^2c^2/(3V_k(0))+1\ge V_k(0)/2\), so \(V_k(0)\le C\). By elliptic estimates,
	\(U_k\to U\) and \(V_k\to V_\infty\) in \(C^2_{\rm loc}\), with \(-\Delta U=V_\infty U\),
	\(-\Delta V_\infty=c^2U^2\), \(U(0)=1\), \(0<U\le1\), and, passing to the limit in Lemma
	\ref{lem:AP} for \(U_k\), \(\int|\nabla f|^2\ge\int V_\infty f^2\) for \(f\in C_c^\infty\). Since
	\(V_\infty-\int_{B_1}U(y)^2|x-y|^{-1}dy\) is superharmonic, bounded below and
	nonnegative at infinity, \(V_\infty\ge m_1(1+|x|)^{-1}\) with \(m_1=\int_{B_1}U^2>0\).
	For \(f_R=f(\cdot/R)\), \(f\ne0\), this gives
	\(R\|\nabla f\|_2^2\ge m_1R^2\int f^2(1+|y|)^{-1}dy\), which fails as \(R\to\infty\).

	\emph{Step 2: \(n\le C\).} Let \(q(0)\le C_1\). Then
	\(V\le4\pi C_1^2\kappa_1^{-2}=:C_2\), \(|\Delta V|\le C\), and \(|V'|\le C_3\) by
	\cite[Theorem 3.9]{GT-2001}. By Lemma \ref{lem:AP}, \(V\le3\) for
	\(r\ge r_0=\pi/\sqrt2\). By \eqref{eq:scaled-identities},
	\(3\|\nabla V\|_2^2\ge\kappa^2\int V-C_4\). Since \(V'\le0\) and \(r^2V\to0\), for \(L>0\),
	\[
	\|\nabla V\|_2^2
	\le
	4\pi C_3\int_0^\infty(-V')r^2\,dr
	=
	8\pi C_3\int_0^\infty Vr\,dr
	\le
	4\pi C_3C_2L^2+\frac{2C_3}{L}\int V\,dx .
	\]
	With \(L=12C_3\kappa_1^{-2}\) this gives \(\kappa^2\int V\le C\), and \(n\le C_5\) by
	\eqref{eq:scaled-identities}.

	\emph{Step 3: decay and lower bound.} Since \(q\) is decreasing,
	\(q(s)^2\le3n/(4\pi s^3)\). Splitting at \(|y|=|x|/2\) and using
	\eqref{eq:Newton-interpolation}, \(V(x)\le\frac12\) for \(|x|\ge R_0(C_5)\). Comparison
	with \(C_1R_0|x|^{-1}e^{-(|x|-R_0)/\sqrt2}\) gives \(q\le Ce^{-|x|/2}\), and the
	equation gives \(\|q\|_{H^2}\le C\). Finally \(1<V(0)\le2\pi r^2q(0)^2+n/r\) by
	Proposition \ref{prop:radial}, and \(r=2C_5\) gives \(q(0)^2\ge(16\pi C_5^2)^{-1}\).
\end{proof}

\begin{lemma}[Compactness]\label{lem:compactness}
	Let \(\kappa_j\to\kappa\) in \([\kappa_1,\kappa_2]\subset(0,\infty)\), and let \(q_j\) be
	positive radial solutions of \eqref{eq:scaled} with \(\kappa=\kappa_j\). After passing
	to a subsequence, \(q_j\to q\) in \(H^1\), where \(q\) is a positive radial solution
	with parameter \(\kappa\). If each \(q_j\) has radial Morse index one, so does \(q\).
\end{lemma}

\begin{proof}
	By Proposition \ref{prop:bounds}, \(\|q_j\|_{H^2}\le C\) and \(q_j\le Ce^{-|x|/2}\), so the
	tails are uniformly small in \(H^1\) by interpolation, and by Rellich's theorem
	\(q_j\to q\) in \(H^1\) and locally uniformly along a subsequence. Since
	\(|Y_{\kappa_j}-Y_\kappa|\le|\kappa_j-\kappa|e^{-\kappa_1|x|}\) and by \eqref{eq:V-Linfty},
	\(Y_{\kappa_j}*q_j^2\to Y_\kappa*q^2\) in \(L^\infty\). Hence \(q\) is a solution, and
	\(q>0\) by \(q(0)\ge c_0\) and Lemma \ref{lem:basic}(b). The operators \(L_+\)
	converge in norm, so \(L_+(\kappa,q)\) has at most one negative radial eigenvalue,
	and at least one since \(\langle L_+q,q\rangle=-2D_\kappa(q)<0\).
\end{proof}

\subsection{Uniqueness}

\begin{theorem}[Uniqueness for \(\kappa\le1\)]\label{thm:uniq}
	For \(\kappa\in(0,1]\), \eqref{eq:scaled} has exactly one positive radial solution
	\(q_\kappa\) with radial Morse index one. It is nondegenerate, and
	\(\kappa\mapsto q_\kappa\in H^1\) is real analytic on \((0,1]\) and extends analytically
	to \((0,1+\ep)\).
\end{theorem}

\begin{proof}
	Let \(\mathcal M_\kappa\) be the set of positive radial solutions of
	\eqref{eq:scaled} with radial Morse index one. Then \(\mathcal M_\kappa\ne\emptyset\)
	by Lemma \ref{lem:action-gs}, and \(\mathcal M_1=\{R/c\}\) by Proposition
	\ref{prop:anchor}.

	\emph{Step 1.} The map
	\(F(\kappa,q):=q-(-\Delta+1)^{-1}[(Y_\kappa*q^2)q]\) is real analytic on
	\((0,\infty)\times H^1_\rad\), by the expansion
	\(Y_\kappa=\sum_j\frac{(\kappa_0-\kappa)^j}{j!}|x|^{j-1}e^{-\kappa_0|x|}\), with
	\(\||x|^{j-1}e^{-\kappa_0|x|}\|_1=4\pi(j+1)!\kappa_0^{-j-2}\), and
	\(\|(h*q^2)q\|_2\le\|h\|_1\|q\|_6^3\). Moreover
	\(\partial_qF=(-\Delta+1)^{-1}L_+\), which is an isomorphism of \(H^1_\rad\) at every
	\(q\in\mathcal M_\kappa\), \(\kappa\le1\), by Theorem \ref{thm:nondeg} and Proposition
	\ref{prop:anchor}. The analytic implicit function theorem \cite{BT-2003} gives,
	near every such \((\kappa_0,q_0)\), an analytic branch \(q(\kappa)\) which is the whole
	zero set of \(F\) in a neighborhood.

	\emph{Step 2.} Along such a branch, \(q(\kappa)\in\mathcal M_\kappa\) for \(\kappa\) near
	\(\kappa_0\). Indeed, \(q(\kappa)\in\ker L_-(\kappa)\), and \(0\) is the simple lowest
	eigenvalue of \(L_-(\kappa_0)\), with a gap; by continuity of the potential in
	\(L^\infty\), \(0\) remains the lowest eigenvalue of \(L_-(\kappa)\), so \(q(\kappa)\) has a
	sign and is positive. The radial eigenvalues of \(L_+(\kappa)\) below \(1\) depend
	continuously on \(\kappa\), so the radial Morse index stays one.

	\emph{Step 3.} Let \(q_0\in\mathcal M_{\kappa_0}\), \(\kappa_0<1\). Let \(\bar\kappa\) be
	maximal such that a continuous branch \(q(\kappa)\in\mathcal M_\kappa\) of zeros of \(F\)
	exists on \([\kappa_0,\bar\kappa)\) with \(q(\kappa_0)=q_0\). By Lemma
	\ref{lem:compactness}, its limit set as \(\kappa\uparrow\bar\kappa\) is a nonempty compact
	connected subset of \(\mathcal M_{\bar\kappa}\), whose points are isolated by Step 1;
	hence \(q(\kappa)\to\bar q\in\mathcal M_{\bar\kappa}\), and Steps 1 and 2 at \(\bar q\) show
	\(\bar\kappa=1\) and \(q(\kappa)\to R/c\).

	\emph{Step 4.} If \(q_0,\tilde q_0\in\mathcal M_{\kappa_0}\), their branches coincide near
	\(\kappa=1\) by local uniqueness at \((1,R/c)\), and the set where they coincide is
	closed, and open by local uniqueness. Hence \(q_0=\tilde q_0\). Analyticity follows
	from Step 1.
\end{proof}

\begin{proof}[Proof of Theorem \ref{thm:freq}]
	For \(\omega\ge\mu^2\) let \(Q_\omega(x)=\omega\,q_{\mu/\sqrt\omega}(\sqrt\omega x)\). By Theorems
	\ref{thm:uniq} and \ref{thm:nondeg}, \(Q_\omega\) is the unique positive radial
	solution with radial Morse index one, and it is nondegenerate. Since the dilation
	does not act differentiably on \(H^1\), we prove analyticity at fixed \(\mu\). The map
	\(\Phi(\omega,Q):=-\Delta Q+\omega Q-(Y_\mu*Q^2)Q\) from \((0,\infty)\times H^2_\rad\) to
	\(L^2_\rad\) is real analytic, because
	\(\|(Y_\mu*(fg))h\|_2\le\|Y_\mu\|_1\|fg\|_3\|h\|_6\le C\|f\|_{H^2}\|g\|_{H^2}\|h\|_{H^2}\),
	and \(\partial_Q\Phi=L_+\) is an isomorphism \(H^2_\rad\to L^2_\rad\) at \(Q_{\omega_0}\) by
	Theorem \ref{thm:nondeg} and Lemma \ref{lem:operators}. The analytic implicit
	function theorem \cite{BT-2003} gives a local analytic branch \(\tilde Q(\omega)\),
	which consists of positive solutions with radial Morse index one, as in Step 2 of
	the proof of Theorem \ref{thm:uniq}, and hence equals \(Q_\omega\) for \(\omega\ge\mu^2\).
	For \(\omega_0=\mu^2\) it gives the extension; in particular, Lemma \ref{lem:lin}
	applies. Finally, by Theorem \ref{thm:nondeg}, \(L_+\) has no negative eigenvalue in
	the sectors \(\ell\ge1\).
\end{proof}

\bigskip
\noindent\textbf{Data availability} Data sharing is not applicable to this
article as no datasets were generated or analyzed during the current study.

\medskip
\noindent\textbf{Declarations} Conflict of interest: The authors declare that
there is no conflict of interest. Use of AI: The independent proof of the
frequency uniqueness for \(\omega\ge\mu^2\) given in Appendix
\ref{app:independent}, which covers the part of \cite[Theorem 1.1]{CW-2026}
used in the proof of Theorem \ref{thm:main}, and the results and proofs of
Sections \ref{r-sec:results}--\ref{r-sec:remarks} were developed through repeated
discussions with  OpenAI; these discussions contributed mathematical
ideas, technical calculations and refinements of the proofs. OpenAI was also
used to assist in checking calculations, identifying possible gaps and improving
the exposition. All mathematical arguments retained in the final manuscript have
been independently checked and rewritten by the authors, who take full
responsibility for the correctness and content of the paper.


\end{document}